\documentclass{aomart}
\usepackage{amssymb,mathtools}
\usepackage{microtype}
\usepackage{bookmark}
\usepackage{needspace}

\copyrightnote{}
\doinumber{}
\fancypagestyle{firstpage}{\fancyhf{}\cfoot{\footnotesize\thepage}}
\makeatletter
\newcommand{\resultcontents}{%
  \begingroup
  \fontsize{10}{10.8}\selectfont
  \def\l@section{\@tocline{1}{1pt}{0pt}{1.6em}{\fontsize{10}{10.8}\selectfont\bfseries}}%
  \def\l@subsection{\@tocline{2}{0pt}{1.6em}{2.2em}{\fontsize{9}{10.6}\selectfont}}%
  \tableofcontents
  \endgroup}
\makeatother
\hypersetup{bookmarksnumbered=true,bookmarksdepth=2,
 pdftitle={Two-generator corona counterexamples on products of domains with C² boundary},
 pdfauthor={Weiye Pan, Zhouzhe Wang, Jiayang Yu},
 pdfkeywords={corona problem, product domains, holomorphic division, Riemann surfaces},
 pdfsubject={MSC 2020: 32A38, 32A35, 30H05}}
\allowdisplaybreaks[1]
\theoremstyle{plain}
\newtheorem{theorem}{Theorem}[section]
\newtheorem{lemma}[theorem]{Lemma}
\newtheorem{prop}[theorem]{Proposition}

\newtheorem{corollary}[theorem]{Corollary}
\theoremstyle{definition}
\newtheorem{hyp}[theorem]{Hypothesis}

\newtheorem{remark}[theorem]{Remark}

\numberwithin{equation}{section}

\newcommand{\C}{\mathbb C}
\newcommand{\D}{\mathbb D}
\newcommand{\T}{\mathbb T}
\newcommand{\Z}{\mathbb Z}
\newcommand{\R}{\mathbb R}
\newcommand{\Hart}{\mathcal H}
\newcommand{\clHart}{\overline{\Hart}}
\newcommand{\X}{\mathcal X}
\newcommand{\Y}{\mathcal Y}
\newcommand{\Ds}{\mathcal D_*}

\newcommand{\e}{\mathrm e}
\newcommand{\ii}{\mathrm i}
\newcommand{\dd}{\,\mathrm d}
\newcommand{\ep}{\varepsilon}
\newcommand{\bpa}{\bar\partial}
\newcommand{\norm}[1]{\lVert #1\rVert}
\newcommand{\Ph}{\Phi_{<k}}
\newcommand{\Ps}{\Psi_{<k}}

\DeclareMathOperator{\dist}{dist}
\DeclareMathOperator{\supp}{supp}
\DeclareMathOperator{\Rea}{Re}
\DeclareMathOperator{\Ima}{Im}

\title[THE CORONA PROBLEM ON PRODUCT DOMAINS]{Two-generator corona counterexamples on products of domains with C² boundary}
\author{Weiye Pan}
\givenname{Weiye}
\surname{Pan}
\address{Department of Mathematics, Sichuan University\\
  Chengdu, Sichuan 610065, P.R. China}
\email{pan_weiye@scu.edu.cn}

\author{Zhouzhe Wang}
\givenname{Zhouzhe}
\surname{Wang}
\address{Beijing International Center for Mathematical Research\\
  Peking University, Beijing 100871, China}
\email{wangzhouzhe@pku.edu.cn}

\author{Jiayang Yu}
\givenname{Jiayang}
\surname{Yu}
\address{School of Mathematics, Sichuan University\\
  Chengdu 610064, China}
\email{jiayangyu@scu.edu.cn}

\subject{primary}{matsc2020}{32A38}
\subject{secondary}{matsc2020}{32A35}
\subject{secondary}{matsc2020}{30H05}

\begin{document}

\begin{abstract}
Let $\Omega\subset\mathbb C^n$, $n\ge2$, be a finite product
of bounded domains, each with $C^2$ boundary.
We construct two functions $f_1,f_2\in H^\infty(\Omega)$
satisfying
\[
\inf\limits_{z\in\Omega}
\bigl(|f_1(z)|+|f_2(z)|\bigr)>0
\]
such that the B\'ezout equation $f_1g_1+f_2g_2=1$
has no solution $g_1,g_2\in H^\infty(\Omega)$.
In particular, we give a negative answer to the corona problem
on both the unit ball and the unit polydisc in $\mathbb C^n$
for every $n\ge2$.
\end{abstract}

\vspace*{-50pt}
\maketitle
\vspace*{-20pt}
\resultcontents
\clearpage
\setlength{\abovedisplayskip}{4.9pt plus 3.5pt minus 1.5pt}
\setlength{\belowdisplayskip}{4.9pt plus 3.5pt minus 1.5pt}
\setlength{\jot}{3pt}

\section{Introduction}\label{sec:intro}

Write $|\cdot|$ for the Euclidean norm,
$B_n\triangleq\{z\in\C^n:|z|<1\}$, $\D\triangleq B_1$ and
$\T\triangleq\partial\D$. For a map $h$ on a set $E$ and a complex
manifold $V$, put
\begin{equation}\label{eq:basic}
 \norm h_E\triangleq\sup\limits_{z\in E}|h(z)|,\qquad
 H^\infty(V)\triangleq\{h\in\mathcal O(V):\norm h_V<\infty\},
\end{equation}
where $\mathcal O(V)$ is the ring of holomorphic functions on $V$.
We write $\norm h_\infty$ when the domain is fixed.
For $X=(f_1,\ldots,f_k)\in H^\infty(V)^k$, $k\ge1$, the corona
problem in B\'ezout form \cite{Carleson} asks whether
$\inf_{z\in V}|X(z)|>0$ implies the existence of a bounded
holomorphic right inverse $G=(g_1,\ldots,g_k)^{\mathsf T}$,
\[
 XG=\sum\limits_{j=1}^k f_jg_j=1\quad\text{on }V.
\]
Define the division constant by
\begin{equation}\label{eq:division-constant}
 b_V(X)\triangleq\inf\limits_{G\in\mathcal O(V)^k,\ XG=1}\norm G_V,
 \qquad \inf\varnothing\triangleq+\infty.
\end{equation}

\begin{theorem}\label{th:main}
Let $m,n_1,\ldots,n_m$ be positive integers and let
\begin{equation}\label{eq:domains}
 \Omega=\Omega_1\times\cdots\times\Omega_m\subset\C^n,\qquad
 n=\sum\limits_{j=1}^m n_j\ge2,
\end{equation}
where each $\Omega_j\subset\C^{n_j}$ is a bounded domain with
$C^2$ boundary. For each $0<\delta_0<1$ there exist
$f_1,f_2\in H^\infty(\Omega)$ such that $X=(f_1,f_2)$ satisfies
\begin{equation}\label{eq:main-bounds}
 \delta_0<\inf\limits_{p\in\Omega}|X(p)|\le\norm X_\Omega<1,\qquad
 1\notin f_1H^\infty(\Omega)+f_2H^\infty(\Omega).
\end{equation}
One can take $X=Y\circ L$ for a surjective complex linear map
$L:\C^n\to\C^2$ and $Y\in H^\infty(L(\Omega))^2$.
For $B_n$ and $\D^n$ one can take $L(p)=(p_1,p_2)$.
\end{theorem}

\section{Preliminaries}\label{sec:surfaces}
Write $m_\T$ for normalized arc length on $\T$ and $\mathcal O_p$
for the ring of holomorphic germs at $p$. For $j\ge0$ set
\[
 \begin{gathered}
 [u^j]h\triangleq\frac{\partial_u^jh(0,\cdot)}{j!},\\
 q\mid h\ \text{along }E\quad\Longleftrightarrow\quad
 h_p\in q_p\mathcal O_p\quad\text{for every }p\in E.
 \end{gathered}
\]
Empty sums are zero and zeroth powers are one.

\begin{lemma}\label{lem:quotient}
Let $V\subset\C^d$ be a domain and $V_\nu\subset V$ open sets
eventually containing each compact subset of $V$. Use \eqref{eq:basic}
and \eqref{eq:division-constant} on $V_\nu$. All limits of functions
in this lemma are locally uniform. If $k\ge1$ and
$X_\nu\in\mathcal O(V_\nu)^k$ converge to $X$, then
\[
 b_V(X)\le\liminf_{\nu\to\infty}b_{V_\nu}(X_\nu),
\]
and every finite infimum in \eqref{eq:division-constant} is attained.
If $G_\nu\in\mathcal O(V_\nu)^k$, $X_\nu G_\nu=1$ and
$\norm{G_\nu}_{V_\nu}\le C$, some subsequence converges to $G$
with $XG=1$ and $\norm G_V\le C$.

For $q_\nu,h_\nu,b_\nu\in\mathcal O(V_\nu)$ we also have
\[
 h_\nu=q_\nu b_\nu,\quad q_\nu\to q\not\equiv0,\quad h_\nu\to h
 \quad\Longrightarrow\quad b_\nu\to b\in\mathcal O(V),\quad h=qb.
\]
\end{lemma}
\begin{proof}
Montel's theorem on an exhaustion gives the asserted subsequence
of inverses. If the lower limit is finite, pass to a subsequence
realizing it and choose $G_\nu$ with $X_\nu G_\nu=1$ and
$\norm{G_\nu}_{V_\nu}<b_{V_\nu}(X_\nu)+1/\nu$. For any subsequential limit $G$,
\[
 b_V(X)\le\norm G_V\le\liminf_{\nu\to\infty}\norm{G_\nu}_{V_\nu}
 =\lim_{\nu\to\infty}b_{V_\nu}(X_\nu).
\]
Taking $V_\nu=V$ and $X_\nu=X$ gives attainment.

At each point choose centered coordinates $(z,w)$ with
$q(\cdot,0)\not\equiv0$ by choosing a direction where the leading
homogeneous term is nonzero. Isolated zeros and continuity give $a,c>0$ with
\[
 K=\{|z|\le a,\ |w|\le c\}\subset V,\qquad
 \inf_E|q|>0,\qquad E=K\cap\{|z|=a\}.
\]
By the maximum modulus principle in $z$, for large $\nu,\mu$,
\[
 \norm{b_\nu-b_\mu}_K
 \le\norm{\frac{h_\nu}{q_\nu}-\frac{h_\mu}{q_\mu}}_E
 \longrightarrow0.
\]
Thus $b_\nu$ converges locally uniformly to a holomorphic $b$ with $h=qb$.
\end{proof}

\subsection{Failure of uniform two-point jet interpolation}\label{sec:down}
Fix $0<\delta<r<1$ and put
\begin{equation}\label{eq:target}
 U\triangleq\{y\in\C^2:\delta<|y|<1\},\qquad x\triangleq(r,0).
\end{equation}
A row has a \emph{strict margin} if its range is relatively compact
in $U$. A family has a \emph{uniform margin} if the union of its
ranges is relatively compact in $U$.

Fix a sequence of rows $(c_j)_{j\ge0}$ in $\C^2$ with $c_0=x$.
For an integer $k\ge0$ and scalars $D_0,\ldots,D_{k-1}$ put
\begin{equation}\label{eq:jets}
 \Ph(w)\triangleq\sum\limits_{j=0}^{k-1}c_jw^j,\qquad
 \Ps(w)\triangleq\sum\limits_{j=0}^{k-1}D_jw^j,\qquad
 E_t(G)\triangleq G_2-\Ps(t).
\end{equation}
\begin{hyp}\label{hyp:IC}
Fix $C>0$. For every holomorphic row germ $\Phi$ at zero with
$\Phi(0)=x$ there is a sequence $(D_j)_{j\ge0}$ with the following
property. Let $k\ge1$, $0<a<1$ and let $F$ be a holomorphic row
near $\overline\D$ with $F(\overline\D)\subset U$. If
$F=\Phi\circ z_b$ near each $b\in\{0,a\}$ in a local coordinate
$z_b$ vanishing at $b$, there is a holomorphic column $g$ on $\D$ with
\begin{equation}\label{eq:twojets}
\begin{gathered}
 Fg=1,\qquad \norm g_\D\le C,\\
 g_2(u)-\Ps(z_b(u))=O((u-b)^k)\quad\text{for each }b\in\{0,a\}.
\end{gathered}
\end{equation}
\end{hyp}

\begin{lemma}\label{lem:surfaces}
For each integer $n\ge1$ there exist a connected Riemann surface
$S$, a point $p\in S$ and a holomorphic row $F:S\to U$ with
$F(p)=x$ such that every holomorphic right inverse $G$ of $F$
satisfies $\norm{G_1}_S\ge n$.
\end{lemma}

\begin{proof}
Choose an integer $J\ge1$
with $r(J+1)^{1/(2J)}<1$ and $A>\max\{2\sqrt J,4n\}$.
For $1\le j\le J$ and $s\ge0$ put
\[
 R_j=\frac{1}{A}\sqrt{\frac{j}{J-j+1}},\qquad
 M(s)=\prod\limits_{j=1}^J
 \max\limits\left\{1,\frac{s}{R_j}\right\}^{\frac{1}{J}}.
\]
For $s>0$ set $B_j=\binom Jj(As)^{2j}$. Since
$B_j/B_{j-1}=(s/R_j)^2$ decreases with $j$, multiplying the ratios
above one gives
\begin{equation}\label{eq:profile}
 M(s)^{2J}=\max\limits_{0\le j\le J}\binom{J}{j}(As)^{2j}
 \le (1+A^2s^2)^J\le (J+1)M(s)^{2J},
\end{equation}
also at $s=0$.

Following Cole's construction \cite[Theorem~4.1, pp.~47--49]{Gamelin}
in the form of \cite[Theorem~1 and \S2]{Oh}, put
\[
 D_N=\D\setminus\bigcup_{j=1}^J\ \bigcup_{\zeta^N=1}
 \overline D(R_j\zeta,R_j/N^3).
\]
Since $0<R_1<\cdots<R_J<1/2$ and $2R_j\sin(\pi/N)>4R_j/N^3$
for large $N$, the doubled discs are disjoint in $0<|y|<3/4$.
Take the component $S$ through $p=(0,1)$ in
\begin{equation}\label{eq:rootcover}
 w^{JN}=\prod\limits_{j=1}^J\left(1-\left(\frac{y}{R_j}\right)^N\right),
 \qquad \pi(y,w)=y\in D_N,\qquad F(y,w)=\frac{r}{w}(1,Ay).
\end{equation}
The monic equation has simple roots over $D_N$, so $\pi$ is a
proper local biholomorphism, hence a finite covering
\cite[Theorems~4.16 and~4.22]{Forster}, and $F(p)=x$.

For $z=\frac{y}{R_j}$, the root-of-unity identity gives
\[
 \left|\frac{1}{1-z^N}\right|
 =\left|\frac{1}{N}\sum\limits_{\zeta^N=1}\frac{1}{1-\zeta z}\right|
 \le N^3,\qquad
 \left|\frac{z^N}{1-z^N}\right|\le1+N^3.
\]
Hence $\frac{\max\limits\{1,|z|^N\}}{1+N^3}\le|1-z^N|
\le2\max\limits\{1,|z|^N\}$. By \eqref{eq:rootcover} and \eqref{eq:profile},
\[
 \begin{aligned}
 (1+N^3)^{-\frac{1}{N}}M(|y|)&\le|w|\le 2^{\frac{1}{N}}M(|y|),\\
 \delta<r\,2^{-\frac{1}{N}}
 &\le |F|=\frac{r\sqrt{1+A^2|y|^2}}{|w|}
 \le r(1+N^3)^{\frac{1}{N}}(J+1)^{\frac{1}{2J}}<1
 \end{aligned}
\]
for large $N$. In particular $|F_1|=\frac{|F|}{\sqrt{1+A^2|y|^2}}
<\frac{1}{2n}$ on $|y|=\frac{3}{4}$.

For a right inverse $G$ with $K=\norm{G_1}_S<\infty$, form the
holomorphic fiber average \cite[pp.~300--301]{Oh}
\[
 f(y)=\frac{1}{\deg\pi}\sum\limits_{\pi(q)=y}F_1(q)G_1(q).
\]
Since $F_2=0$ over zero, $f(0)=1$. On the outer circle $|y|=3/4$,
$|f|\le K/(2n)$. On the doubled circles $|f|\le K$ and
$|y|\ge R_j(1-2/N^3)$. Hence Cauchy's formula gives, for large $N$,
\[
 1=|f(0)|\le \frac K{2n}
   +K\sum_{j=1}^J N\frac{2R_j/N^3}{R_j(1-2/N^3)}
 \le\frac K n.\qedhere
\]
\end{proof}

\begin{prop}\label{prop:obstruction}
Hypothesis~\ref{hyp:IC} fails for every $0<\delta<r<1$ and $C>0$.
\end{prop}
\begin{proof}
Assume Hypothesis~\ref{hyp:IC} and take $S,p,F$ from
Lemma~\ref{lem:surfaces} with $n>C$. A loop based at zero around one
deleted disc permutes the finite fiber of \eqref{eq:rootcover}.
Some positive power lifts to a loop at $p$ with nonzero projected
winding number. Thus $\pi_1(S,p)\ne\{1\}$. The universal cover carries
the bounded nonconstant lift of the projection to $D_N$, so it is
$\D$ by uniformization \cite[Ch.~10]{Donaldson} and Liouville's theorem.
Let $\pi:\D\to S$ be the universal covering with $\pi(0)=p$.
Its deck group acts transitively on each fiber \cite[Theorem~5.6]{Forster}.

For a coordinate $w$ centered at $p$, put $A=F\circ\pi$, $W=w\circ\pi$
near $\pi^{-1}(p)$ and $\Phi=F\circ w^{-1}$. Fix $(D_j)_{j\ge0}$
from Hypothesis~\ref{hyp:IC} for this $\Phi$.

For each nonidentity deck transformation $\gamma$, uniqueness of
lifts gives $\gamma(0)\ne0$. Put
\[
 b\triangleq\gamma(0),\quad \eta\triangleq\frac{b}{|b|},\quad
 \lambda_k\triangleq1-\frac{1-|b|}{k+1},\quad
 a_k\triangleq\frac{|b|}{\lambda_k}.
\]
Then $\iota_k(u)=\lambda_k\eta u$ maps $0,a_k\in\D$ to $0,b$.
Apply \eqref{eq:twojets} to $A\circ\iota_k$ in the coordinates
$W\circ\iota_k$ and set $g^{(k)}=g\circ\iota_k^{-1}$. For $c=0,b$ we have
\[
 Ag^{(k)}=1,\quad \norm{g^{(k)}}_{\lambda_k\D}\le C,\quad
 g_2^{(k)}-\Ps(W)=O((z-c)^k).
\]
As $\lambda_k\uparrow1$, Lemma~\ref{lem:quotient} gives a subsequential
limit $g^\gamma$ with $Ag^\gamma=1$ and $\norm{g^\gamma}_\D\le C$.
Let $\sigma_c$ invert $W$ near $c$, with $\sigma_c(0)=c$.
Since $\pi\circ\gamma=\pi$, $\sigma_b=\gamma\circ\sigma_0$. For $k>j\ge0$
we have $[w^j](g^{(k)}_2\circ\sigma_c)=D_j$, so Cauchy's formula yields
\[
 [w^j](g^\gamma_2\circ\sigma_0)
 =D_j=[w^j](g^\gamma_2\circ\gamma\circ\sigma_0),\qquad
 g^\gamma_1=\frac{1-A_2g^\gamma_2}{A_1}\quad\text{near }0.
\]
Since $A_1(0)=r$ and $A\circ\gamma=A$, all $g^\gamma$ and
$g^\gamma\circ\gamma$ have the same germ at zero. The identity theorem
gives a single deck-invariant column $g=G\circ\pi$ with
$G\in\mathcal O(S)^2$. Hence $FG=1$ and Lemma~\ref{lem:surfaces} gives
\[
 n\le\norm{G_1}_S\le\norm G_S=\norm g_\D\le C<n.\qedhere
\]
\end{proof}

\subsection{Deformations with prescribed jets}\label{sec:jet-deformations}
\begin{lemma}\label{lem:shell}
Let $K\subset\R^m$ be compact with covering dimension at most three.
If $V:K\to\C^2$ and $d:K\to\C$ are continuous with $V(\{d=0\})\subset U$,
there is a polynomial row $P$ with $(V+dP)(K)\subset U$.
\end{lemma}
\begin{proof}
Choose $\alpha,\eta>0$ by compactness so that
$\delta+\eta\le|V|\le1-\eta$ on $E=\{|d|\le\alpha\}$
and $\delta+2\eta<1$. Extend $|V|$ and $\frac{V}{|V|}$ from $E$ to maps
\[
 a:K\to[\delta+\eta,1-\eta],\qquad b:K\to S^3\subset\C^2
\]
by the Tietze--Urysohn theorem \cite[p.~87]{Engelking} and the
sphere extension characterization of dimension
\cite[Theorems~1.7.7 and~1.9.3]{Engelking}, respectively.
Then $W=ab$ agrees with $V$ on $E$, so $P_0=(W-V)/d$, extended
by zero on $\{d=0\}$, is continuous. By Stone--Weierstrass in the
real coordinates, choose a polynomial row $P$ with
\[
 \norm{V+dP-W}_K\le\norm d_K\norm{P-P_0}_K<\eta.
\]
Thus $\delta<|V+dP|<1$ on $K$.
\end{proof}

\begin{lemma}\label{lem:deformation}
Let $k\ge1$ and let $F$ be holomorphic near $\overline\D$ with
$F(\overline\D)\subset U$. For a finite nonempty set
$\mathcal B\subset[-1,1]$, let $z_b$ be a local coordinate vanishing
at $b$ with $F(u)=\Ph(z_b(u))+O((u-b)^k)$ for each $b\in\mathcal B$.
There are a polynomial $L$ and a polynomial row $P$ such that
for each $b\in\mathcal B$,
\begin{equation}\label{eq:joint-lift}
\begin{aligned}
 t_0(u)&\triangleq\e^{L(u)}\prod\limits_{\beta\in\mathcal B}(u-\beta)
            =z_b(u)+O((u-b)^{k+1}),\\
 R_0(u)&\triangleq\frac{F(u)-\Ph(t_0(u))}{t_0(u)^k}
               \quad\text{is holomorphic near }\overline\D.
\end{aligned}
\end{equation}
For $T=(1-s)t_0(u)$ the row $\Ph(T)+T^k(R_0(u)+sP(u,s))$
has a strict margin on a neighborhood of $[-1,1]\times[0,1]$.
\end{lemma}
\begin{proof}
Set $B(u)=\prod_{a\in\mathcal B}(u-a)$ and choose a local logarithm
$\ell_b=\log(z_b/B)$ at each $b$. By the Chinese remainder theorem
there is a polynomial $L$ with $L-\ell_b=O((u-b)^k)$ for all $b$. Thus
\[
 B\e^L-z_b=z_b(\e^{L-\ell_b}-1)=O((u-b)^{k+1}),\qquad
 F-\Ph(B\e^L)=O((u-b)^k).
\]
All the zeros of $B\e^L$ are simple, proving \eqref{eq:joint-lift}.
On $K=[-1,1]\times[0,1]$ put $V=\Ph(T)+T^kR_0$ and $d=sT^k$.
Since $V|_{s=0}=F$ and $V|_{T=0}=x$, we have $V(\{d=0\})\subset U$.
Now $\dim K=2$ by \cite[Corollary~1.8.3]{Engelking}, so
Lemma~\ref{lem:shell} gives $(V+dP)(K)\subset U$. Compactness
gives the strict margin on a neighborhood of $K$.
\end{proof}

\subsection{Constant quotients on the central line and boundary limits}\label{sec:averages}

Fix an integer $k\ge0$ and set
\begin{equation}\label{eq:om}
 \rho(v)\triangleq\e^{-\frac{|v|^2}{2}},\qquad
 \Hart\triangleq\{(u,v)\in\C^2:|u|<\rho(v)\},\qquad
 I\triangleq\{0\}\times\C.
\end{equation}
For a positive continuous function $\varrho$ on $\C$, put
$V_\varrho\triangleq\{(U,W):|U|<\varrho(W)\}$.
Let $B\in\mathcal O(V_\varrho)$ and assume $B_0=B(0,\cdot)$ has
only simple zeros. At each zero $\beta$, the implicit function
theorem gives a germ $\beta(U)$ with
$\beta(0)=\beta$ and $B(U,\beta(U))=0$. For $E\in\mathcal O(V_\varrho)$
we consider the condition that for every $\beta$ there is $b_\beta>0$
such that
\begin{equation}\label{eq:roots}
 \partial_W^j E(U,\beta(U))=0
 \quad\text{for }0\le j<k\text{ and }0<|U|<b_\beta.
\end{equation}

\begin{lemma}\label{lem:rigid}
Let $s=UB$ on $V_\varrho$, with $B_0(0)=0$. Suppose that
\begin{equation}\label{eq:rigidity-bound}
 \inf\limits_{n\ge1}\ \inf\limits_{W\in\partial D_n}
      \varrho(W)|B_0(W)|>0
\end{equation}
for an exhaustion of $\C$ by bounded domains $D_n$. If a bounded
holomorphic $E$ on $V_\varrho$ satisfies \eqref{eq:roots}, then
$s^k\mid E$ along $I$ and $\frac{E}{s^k}$ is constant on $I$.
\end{lemma}
\begin{proof}
At each $(0,\beta)$, \eqref{eq:roots} and continuity give
$B^k\mid E$ by expansion in $W-\beta(U)$. Since $(U,B)$ are local
coordinates there, for $0\le j\le k$ we have
\[
 U^j\mid E\ \text{along }I\quad\Longrightarrow\quad
 U^jB^k\mid E\ \text{along }I
 \quad\Longrightarrow\quad B_0^k\mid J_j\triangleq[U^j]E.
\]
Under this hypothesis $Q_j=J_j/B_0^j\in\mathcal O(\C)$.
Let $b$ be the infimum in \eqref{eq:rigidity-bound}. By Cauchy's
estimate and the maximum modulus principle,
\[
 |J_j(W)|\le\frac{\norm E_{V_\varrho}}{\varrho(W)^j},\qquad
 \norm{Q_j}_{D_n}\le\norm{Q_j}_{\partial D_n}
       \le b^{-j}\norm E_{V_\varrho}.
\]
Thus $Q_j$ is constant by Liouville's theorem. For $j<k$,
\[
 B_0^{k-j}\mid Q_j,\quad B_0(0)=0
 \quad\Longrightarrow\quad Q_j=0
 \quad\Longrightarrow\quad U^{j+1}\mid E\ \text{along }I.
\]
Induction from $j=0$ gives $s^k\mid E$ along $I$ and
$(E/s^k)|_I=Q_k$.
\end{proof}

\begin{lemma}\label{lem:arcs}
Fix $\omega\in\T$, let $\eta_N\in\T$ and take positive integers
\begin{equation}\label{eq:weights}
 n=n_N\to\infty,\qquad q=\lfloor\sqrt n\rfloor.
\end{equation}
On the cover $\{(\sigma,W):\e^{\Rea\sigma}<\varrho(W)\}$ put
\begin{equation}\label{eq:rootsum}
 \begin{gathered}
 U=\omega\e^\sigma,\qquad
 \xi_l=\eta_N\e^{\frac{\sigma+2\pi\ii l}{n}},\\
 \mathcal B_N F_N(\sigma,W)=
 \frac{1}{q}\sum\limits_{l=0}^{q-1}F_N(\xi_l,W).
 \end{gathered}
\end{equation}
Suppose that for each compact subset of the cover and all large $N$,
$F_N(\xi_l,W)$ are holomorphic on a neighborhood of that subset
and uniformly bounded there for $0\le l\le q$. Then a subsequence of
$\mathcal B_N F_N$ converges locally uniformly to $F(\omega\e^\sigma,W)$
with $F\in\mathcal O(V_\varrho\setminus I)$.

Fix $0<c<\varrho(0)$ and put $\rho_N=c^{\frac{1}{n}}$.
If $j_N$ is continuous on $|\xi|=\rho_N$ and
$\mathcal B_N j_N(\log c+\ii t)\to J(\omega c\e^{\ii t})$
uniformly for $0\le t\le2\pi$, then
\begin{equation}\label{eq:contour}
\begin{aligned}
 &\frac{1}{2\pi\ii}\int\limits_{|U|=c} J(U)\frac{\dd U}{U}\\
 &\quad=\lim\limits_{N\to\infty}\frac{n}{2\pi q}
 \int\limits_0^{\frac{2\pi q}{n}}
 j_N(\rho_N\eta_N\e^{\ii\theta})\dd\theta.
\end{aligned}
\end{equation}
\end{lemma}
\begin{proof}
Montel's theorem gives a locally uniform subsequential limit.
Since $\xi_l(\sigma+2\pi\ii)=\xi_{l+1}(\sigma)$,
\[
 \mathcal B_N F_N(\sigma+2\pi\ii,W)-\mathcal B_N F_N(\sigma,W)
 =\frac{F_N(\xi_q,W)-F_N(\xi_0,W)}{q}\to0
\]
by \eqref{eq:weights}. Thus the limit descends to $V_\varrho\setminus I$.
For $\sigma=\log c+\ii t$, the substitution $\theta=(t+2\pi l)/n$
in summand $l$ gives
\[
 \int_0^{2\pi}\mathcal B_Nj_N(\sigma)\frac{\dd t}{2\pi}
 =\frac{n}{2\pi q}\int_0^{2\pi q/n}
 j_N(\rho_N\eta_N\e^{\ii\theta})\dd\theta.
\]
Uniform convergence gives \eqref{eq:contour}.
\end{proof}

\begin{lemma}\label{lem:short-arcs}
Let $j_N$ be holomorphic on $r_*<|z|<1$ and converge there locally
uniformly to $j$. Suppose $\rho_N\to1$ from below and
$|j_N|\le B$ on $|z|=\rho_N$. For $\theta_N>0$ tending to zero put
\[
 P_N(z)\triangleq\frac{1}{\theta_N}\int\limits_0^{\theta_N}
                  j_N(z\e^{\ii t})\dd t.
\]
Let $K\subset\C$ be nonempty, compact and convex. If $\eta_0\in\T$
lies in the relative interior of a closed arc $E\subset\T$ on which
\[
 \ep_N\triangleq\sup\limits_{\eta\in E}
    \dist\bigl(P_N(\rho_N\eta),K\bigr)\longrightarrow0,
\]
then $\dist(j(z),K)\to0$ as $z\to\eta_0$ from inside the annulus.
\end{lemma}
\begin{proof}
Since $\theta_N\to0$, $P_N\to j$ locally uniformly. Convexity of $K$
and Jensen's inequality make $d_N=\dist(P_N,K)$ subharmonic.
Fix $r_*<r_0<1$. Local convergence and the bound on $|z|=\rho_N$
give $d_N\le B'$ on both boundary circles of $r_0\le|z|\le\rho_N$.
The harmonic function $b(z)=1-\Rea(\bar\eta_0z)$ vanishes on
$\overline\D$ only at $\eta_0$, so
\[
 b_0\triangleq\min\{b(z):|z|=r_0\ \text{or}\
 z=r\eta,\ r_0\le r\le1,\ \eta\in\T\setminus\operatorname{int}_{\T} E\}>0.
\]
The maximum principle gives $d_N\le\ep_N+(B'/b_0)b$ on the annulus.
Letting $N\to\infty$ at fixed $z$, we obtain
\[
 \dist(j(z),K)\le (B'/b_0)b(z)\longrightarrow0
 \qquad(z\to\eta_0).\qedhere
\]
\end{proof}

\section{Unbounded division constants on the Hartogs domain}\label{sec:div}

\subsection{A common leading coefficient on the central line}\label{prelim}
Fix $\delta,r,x$ as in \eqref{eq:target}. Consider $X\in\mathcal O(\Hart)^2$ with
\begin{equation}\label{eq:gap}
 X|_I=x,\qquad
 \delta<\inf\limits_{z\in\Hart}|X(z)|\le\norm X_\Hart<1.
\end{equation}

\begin{hyp}\label{hyp:bound}
There exists $C>0$ such that every polynomial row $X$ satisfying
\eqref{eq:gap} admits $G\in\mathcal O(\Hart)^2$ with $XG=1$ and $\norm G_\Hart\le C$.
\end{hyp}

A \emph{solution} is a holomorphic right inverse of norm at most $C$. For $A\in\mathcal O(\Hart)$ set
\begin{equation}\label{eq:curve}
 t\triangleq uA,\quad A_0(v)\triangleq A(0,v),\quad
 Z_A\triangleq\{A=0\},\quad
 M_A\triangleq\bigcup\limits_{\substack{L\text{ a component of }Z_A\cap\Hart\\L\cap I\ne\varnothing}}L.
\end{equation}
For a polynomial $A$ take $Z_A$ in $\C^2$. Call the polynomial
\emph{regular} if $A_0$ is nonconstant with only simple zeros,
$\mathrm dA\ne0$ on $Z_A\cap\clHart$ and $Z_A$ meets $\partial\Hart$
transversely. Write $M=M_A$ and $\partial M=\overline M\setminus M$.

\begin{remark}\label{rem:surface}
For regular $A$, write $A=A_0+uP$ with $P$ polynomial. Then for some $K>0$ and integer $d\ge0$,
\[
 \inf\limits_{|u|\le\rho(v)}|A(u,v)|
 \ge |A_0(v)|-K(1+|v|)^d\rho(v)\longrightarrow\infty
 \quad\text{as }|v|\to\infty.
\]
Thus $Z_A\cap\clHart$ is compact. By transversality its components
are bordered Riemann surfaces with real analytic boundary, necessarily
nonempty by the maximum principle applied to the coordinates.
On $I\cap M$, $\partial_v A=A_0'\ne0$, so $(u,A)$ are local coordinates.
\end{remark}

Fix $k\ge0$. For a regular polynomial $A$ and a polynomial row $R$ put
\begin{equation}\label{eq:classes}
 \begin{aligned}
 X&\triangleq\Ph(t)+t^kR,\qquad
 \X_k\triangleq\{(t,R):X\text{ satisfies }\eqref{eq:gap}\},\\
 \Y_k&\triangleq\{(t,R)\in\X_k:R(0,\cdot)=c_k\}.
 \end{aligned}
\end{equation}
For $\tau>0$, $A=\tau v$ is regular. Since $\norm{uv}_\Hart=\e^{-1/2}$,
\[
 \norm{\Ph(\tau uv)+(\tau uv)^kc_k-x}_\Hart\xrightarrow[\tau\downarrow0]{}0,
 \qquad\text{so }(\tau uv,c_k)\in\Y_k\quad(0<\tau\ll1).
\]

\begin{theorem}\label{th:jet}
Under Hypothesis~\ref{hyp:bound}, for each sequence $(c_j)_{j\ge0}$ with
$c_0=x$ there is a sequence $(D_j)_{j\ge0}$ in $\C$ such that for every
$k\ge0$ and $(t,R)\in\X_k$ the row $X$ has a solution $G$ satisfying
\begin{equation}\label{eq:div}
 t^k\mid E_t(G)\qquad\text{along } I\cup M_A.
\end{equation}
\end{theorem}

For $(t,R)\in\Y_k$ and a solution $G$ satisfying \eqref{eq:div}, put
\begin{equation}\label{eq:J}
 \begin{aligned}
 J&\triangleq\frac{E_t(G)}{t^k}\quad\text{near }I\cup M_A,\qquad
 [u^k]E_t(G)=A_0^kJ(0,\cdot),\\
 J|_I&=D\quad\Longleftrightarrow\quad [u^k]E_t(G)=DA_0^k
 \quad(A_0\not\equiv0).
 \end{aligned}
\end{equation}
Set
\begin{equation}\label{eq:common}
 \begin{aligned}
 \mathcal D(t,R)&\triangleq\{D\in\C:\text{some solution satisfies }
               \eqref{eq:div}\text{ and }J|_I=D\},\\
 \Ds&\triangleq\bigcap\limits_{(t,R)\in\Y_k}\mathcal D(t,R).
 \end{aligned}
\end{equation}

A point of $Z_A$ is an ordinary node if $A=ab$ in local holomorphic
coordinates $(a,b)$ centered there. Call $z\in Z_A\cap\Hart$ accessible
if it can be joined in $Z_A\cap\Hart$ to some $(0,v_0)$ with
$A_0'(v_0)\ne0$ by a path consisting of regular points and ordinary nodes.

\begin{lemma}\label{lem:closed}
Suppose $A_\nu\to A$ locally uniformly on $\Hart$, with $A_\nu,A$
holomorphic and $\mathrm dA_\nu\ne0$ on $Z_{A_\nu}\cap\Hart$.
Each accessible point of $Z_A$ has a neighborhood $V\subset\Hart$ with
\begin{equation}\label{eq:nodal}
 Z_{A_\nu}\cap V\subset M_{A_\nu}
 \qquad\text{for all sufficiently large }\nu.
\end{equation}
\end{lemma}
\begin{proof}
Near a regular point use $A=w$. By Rouch\'e's theorem and the implicit
function theorem, $Z_{A_\nu}$ is a single graph in a small bidisc for large $\nu$.

At a node choose coordinates with $A=w^2-z^2$ on $\overline P$, $P=d\D\times 2d\D$.
For large $\nu$,
\[
 \norm{A_\nu-A}_{\overline P}<3d^2
 \le\inf\limits_{|z|\le d,\ |w|=2d}|A(z,w)|.
\]
By Rouch\'e's theorem the projection $Z_{A_\nu}\cap P\to d\D$
onto the $z$-disc is proper of degree two.
Each component maps onto $d\D$ by \cite[Theorem~4.24]{Forster}.
On a smaller disc, Cauchy's formula and Rouch\'e's theorem give
a unique holomorphic root $w_\nu$ near zero with
\[
 \partial_w A_\nu\to2w,\qquad
 \partial_w A_\nu(z,w_\nu(z))=0,\qquad
 w_\nu\to0,\qquad A_\nu(z,w_\nu(z))\to-z^2.
\]
Thus $A_\nu(z,w_\nu(z))$ has a zero by Rouch\'e's theorem.
Every component meets the corresponding fiber, a single double root,
so $Z_{A_\nu}\cap P$ is connected.

Cover the path from $(0,v_0)$ by a finite chain $P_1,\ldots,P_m$ of
these bidiscs. Consecutive overlaps contain regular zeros of $A$ and
$A_0'(v_0)\ne0$, so for large $\nu$,
\[
 Z_{A_\nu}\cap P_1\cap I\ne\varnothing,\qquad
 Z_{A_\nu}\cap P_j\cap P_{j+1}\ne\varnothing\quad(1\le j<m).
\]
Connectedness yields \eqref{eq:nodal} with $V=P_m$.
\end{proof}

\begin{prop}\label{lem:transfer}
Assume Theorem~\ref{th:jet} at order $k$. Each $\mathcal D(t,R)$
in \eqref{eq:common} is compact.
Let $0\not\equiv A\in\mathcal O(\Hart)$, $t=uA\in H^\infty(\Hart)$
and $R\in H^\infty(\Hart)^2$. If $X=\Ph(t)+t^kR$ satisfies
\eqref{eq:gap}, there is a solution $G$ such that
\begin{equation}\label{eq:extend}
 u^k\mid E_t(G)\ \text{along }I,\qquad
 A^k\mid E_t(G)\ \text{at every accessible point}.
\end{equation}
If $R(0,\cdot)=c_k$ and $D\in\Ds$, one may also prescribe
$[u^k]E_t(G)=D A_0^k$.
\end{prop}
\begin{proof}
Fix $(t,R)\in\Y_k$ and $D_\nu\in\mathcal D(t,R)$ with solutions $G_\nu$.
Near $I\cup M_A$ all zeros of $t$ belong to this union.
By Lemma~\ref{lem:quotient}, on a subsequence $G_\nu\to G$ and
\[
 J_\nu=\frac{E_t(G_\nu)}{t^k}\to J=\frac{E_t(G)}{t^k},\qquad
 D_\nu=J_\nu|_I\to J|_I=J(0,0)\in\mathcal D(t,R).
\]
This proves compactness.

For $h\in H^\infty(\Hart)$ write $h=\sum_{j=0}^\infty h_j$ in homogeneous
terms \cite[Theorem~2.4.5]{Horm}. Cauchy's estimate on $\xi\mapsto\xi z$,
$z\in\Hart$, gives for $0<\lambda<1$,
\begin{equation}\label{eq:hom}
 \norm{h_j}_\Hart\le\norm h_\Hart,\qquad
 \left\|h(\lambda\,\cdot)-\sum\limits_{j=0}^N\lambda^jh_j\right\|_\Hart
 \le\frac{\lambda^{N+1}}{1-\lambda}\norm h_\Hart.
\end{equation}
Take $\lambda_\nu\uparrow1$ and truncate $(t,R)(\lambda_\nu\,\cdot)$
at orders $n_\nu$ with $\lambda_\nu^{n_\nu+1}=o(1-\lambda_\nu)$.
Since $t|_I=0$, the truncations have the form $(uP_\nu,R_\nu)$.
By \eqref{eq:hom},
\[
 \norm{(uP_\nu,R_\nu)-(t,R)(\lambda_\nu\,\cdot)}_\Hart=o(1),\qquad
 R_\nu|_I=R|_I\quad\text{if }R|_I\text{ is constant}.
\]
Choose $\eta_\nu\to0$ with $P_\nu(0,v)+\eta_\nu v$ nonconstant.
By Sard's theorem \cite[Theorems~4.1 and~7.2]{Sard}, take $-\xi_\nu\to0$
regular for $P_\nu+\eta_\nu v$ on $\C^2$, $I$ and $\partial\Hart$.
Then $A_\nu=P_\nu+\eta_\nu v+\xi_\nu$ is regular and
\[
 t_\nu=uA_\nu,\qquad
 \norm{t_\nu-uP_\nu}_\Hart\le |\eta_\nu|\e^{-1/2}+|\xi_\nu|=o(1).
\]
The mean value estimate gives, for some $K>0$,
\[
 \begin{aligned}
 &\norm{\Ph(t_\nu)+t_\nu^k R_\nu-X(\lambda_\nu\,\cdot)}_\Hart\\
 &\quad\le K\bigl(\norm{t_\nu-t(\lambda_\nu\,\cdot)}_\Hart
        +\norm{R_\nu-R(\lambda_\nu\,\cdot)}_\Hart\bigr)=o(1).
 \end{aligned}
\]
The row equals $x$ on $I$ ($R_\nu|_I=x$ if $k=0$), so
$(t_\nu,R_\nu)\in\X_k$ eventually. Lemma~\ref{lem:quotient} gives
$A_\nu\to A$ locally uniformly.

Take $G_\nu$ as in \eqref{eq:div}, using \eqref{eq:common} for prescribed $D$.
By Montel's theorem and Cauchy's formula, along a subsequence
\[
 G_\nu\to G,\qquad [u^j]E_{t_\nu}(G_\nu)\to[u^j]E_t(G)
 \quad(0\le j\le k),
\]
preserving the identities on $I$. Near each accessible point choose
a connected neighborhood $V$ by Lemma~\ref{lem:closed}. By \eqref{eq:nodal} and \eqref{eq:div},
$A_\nu^k\mid E_{t_\nu}(G_\nu)$ on $V$ eventually. Lemma~\ref{lem:quotient} gives
\[
 \frac{E_{uA_\nu}(G_\nu)}{A_\nu^k}\longrightarrow
 \frac{E_t(G)}{A^k}\quad\text{locally uniformly on }V.\qedhere
\]
\end{proof}

Assume Theorem~\ref{th:jet} at order $k$. A \emph{test} is a pair
$(s,L)\in H^\infty(\Hart)\times H^\infty(\Hart)^2$ with $s=UB$,
$B,L$ entire and
\begin{equation}\label{eq:test}
 B(U,0)=0,\quad L(0,W)=c_k,\quad
 Y\triangleq\Ph(s)+s^kL\ \text{satisfying }\eqref{eq:gap}.
\end{equation}
Here $B_0$ has only simple zeros and satisfies
\eqref{eq:rigidity-bound} with $\varrho=\rho$.

\begin{remark}\label{rem:testing}
For solutions $H$ of $Y$ use $E=E_s(H)$ in \eqref{eq:roots}.
Each zero $\beta$ of $B_0$ is simple, so $(0,\beta)$ is accessible.
Proposition~\ref{lem:transfer} gives a solution with $B^k\mid E$
at all these points, hence \eqref{eq:roots}.
For every solution satisfying \eqref{eq:roots}, Lemma~\ref{lem:rigid} gives
\begin{equation}\label{eq:leading}
 E_s(H)(U,W)=D_H U^k B_0(W)^k+O(U^{k+1})
 \quad\text{as }U\to0
\end{equation}
locally uniformly in $W$, with $D_H$ constant.
\end{remark}

\begin{lemma}\label{lem:lattice}
Take $(t_i,R_i)\in\Y_k$ for $1\le i\le m$. Set $a_i=i\,d$, $d>0$,
and for $a\in\R$ write
\[
 S_a(u,v)=\left(u\e^{av-a^2/2},v-a\right).
\]
For all sufficiently large $d$ there is a test $(s_d,L_d)$ with
\begin{equation}\label{eq:lattice}
 (s_d,L_d)\circ S_{a_i}^{-1}\to(t_i,R_i)
 \quad\text{locally uniformly on }\Hart\text{ as }d\to\infty.
\end{equation}
\end{lemma}
\begin{proof}
By \cite[Theorem~10]{KNY} with $n=m=1$, $\mu=1$ and parameter
$-a$ in coordinates $(v,u)$, $S_a$ is an automorphism of $\Hart$ with
\begin{equation}\label{eq:shift}
 S_a^{-1}=S_{-a},\qquad
 \rho(v)\left|\e^{av-a^2/2}\right|=\rho(v-a).
\end{equation}
Set $F_i=(t_i,R_i-c_k)$ and
\[
 (\widehat s_d,L_d-c_k)=\sum\limits_{i=1}^m F_i\circ S_{a_i}.
\]
Each component of $F_i$ is a polynomial divisible by $u$. Thus
\eqref{eq:shift} gives, with $\xi=W-a_i$,
\[
 |F_i\circ S_{a_i}(U,W)|\le K(1+|\xi|)^p\rho(\xi)
                         \le K'\e^{-\frac{|\xi|^2}{4}}.
\]
Let $X_i=\Ph(t_i)+t_i^kR_i$. At most one $a_i$ satisfies
$|W-a_i|<d/3$. All other terms sum to $O(\e^{-d^2/36})$,
giving \eqref{eq:lattice} for $(\widehat s_d,L_d)$ and, uniformly on $\Hart$,
\[
 \Ph(\widehat s_d)+\widehat s_d^k L_d=
 \begin{cases}
 X_i\circ S_{a_i} & (|W-a_i|<d/3),\\
 x & (\min_{1\le i\le m}|W-a_i|\ge d/3)
 \end{cases}
 +O(\e^{-d^2/36}).
\]
The finitely many rows $X_i$ in \eqref{eq:classes} have a uniform margin.

For each integer $n\ge1$ put $r_n=4n$ and define
\[
 T_n(W)=\e^{r_n^2/2}\left(\frac{W}{r_n}\right)^{r_n^2},
 \qquad T(W)=\sum\limits_{n=1}^\infty T_n(W).
\]
For $r=|W|>0$, $\log(r/r_n)\le r/r_n-1$ yields
\[
 \rho(W)|T_n(W)|\le\e^{-r^2/2+r_n^2/2+r_n(r-r_n)}
 =\e^{-(r-r_n)^2/2}.
\]
This holds also at $r=0$, so $T$ is entire and $T(0)=0$. Since
$\#\{n:4j\le|r-r_n|<4(j+1)\}\le2$ for $j\ge0$ and
$\rho|T_n|=1$ on $\partial D_n$, $D_n=r_n\D$,
\[
 \norm{\rho T}_\C\le2\sum\limits_{j=0}^\infty\e^{-8j^2},\qquad
 \inf\limits_{\partial D_n}\rho|T|\ge1-2\sum\limits_{j=1}^\infty\e^{-8j^2}
 \ge1-\frac{2}{\e^8-1}>\frac12.
\]

Set
\[
 \begin{aligned}
 s_d^0(U,W)&=\widehat s_d(U,W)-\widehat s_d(U,0)
                   +\frac{U}{d}T(W),\\
 g_d(W)&=\frac{[U]s_d^0}{W},\qquad s_d=s_d^0+\eta_d UW.
 \end{aligned}
\]
Since $s_d^0(U,0)=0$, $g_d$ is entire. Avoiding its at most countably
many critical values, take $|\eta_d|<1/d$ with $-\eta_d\ne g_d(0)$
a regular value. Thus $[U]s_d=W(g_d+\eta_d)$ has only simple zeros.
For fixed $d$, Cauchy's estimate in $U$ gives as $|W|\to\infty$,
\[
 \rho(W)\left|[U]s_d-\frac{T(W)}{d}\right|
 \le K'\sum\limits_{i=1}^m\e^{-\frac{|W-a_i|^2}{4}}
      +C_d(1+|W|)\rho(W)\to0.
\]
Thus \eqref{eq:rigidity-bound} holds with lower bound $\frac{1}{4d}$
after discarding finitely many discs. Finally $|a_i|\ge d$ gives
\[
 \norm{s_d-\widehat s_d}_\Hart
 \le mK'\e^{-\frac{d^2}{4}}
 +\frac{\norm{\rho T}_\C+\norm{UW}_\Hart}{d}=o(1).
\]
Thus \eqref{eq:test} and \eqref{eq:lattice} hold.
\end{proof}

\begin{prop}\label{prop:common}
There exists $D\in\Ds$ such that for every $\ep>0$ some test has
$|D_H|\le |D|+\ep$ for all solutions $H$ satisfying \eqref{eq:roots}.
\end{prop}
\begin{proof}
For $(t_i,R_i)\in\Y_k$, $1\le i\le m$, write $t_i=uA_i$. Take the tests
of Lemma~\ref{lem:lattice} and any solutions $H_d$ as in
Remark~\ref{rem:testing}. By Montel's theorem and \eqref{eq:lattice},
on a common subsequence
\[
 \begin{gathered}
 (\sigma_{d,i},G_{d,i})\triangleq(s_d,H_d)\circ S_{a_i}^{-1}
 \longrightarrow(t_i,G_i),\\
 (\Ph(t_i)+t_i^kR_i)G_i=1,\qquad\norm{G_i}_\Hart\le C.
 \end{gathered}
\]
By \eqref{eq:shift} and \eqref{eq:leading},
\[
 u^{k+1}\mid E_{\sigma_{d,i}}(G_{d,i})-D_{H_d}\sigma_{d,i}^k
 \quad\text{along }I.
\]
For $A_1(0,v_*)\ne0$, Cauchy's formula yields
\[
 D_{H_d}=\frac{([u^k]E_{\sigma_{d,1}}(G_{d,1}))(v_*)}
                    {([u^k]\sigma_{d,1}^k)(v_*)}
 \longrightarrow D'\triangleq\frac{([u^k]E_{t_1}(G_1))(v_*)}
                                     {A_1(0,v_*)^k}.
\]
For $1\le i\le m$, Cauchy's formula and Lemma~\ref{lem:quotient} give
\[
 u^{k+1}\mid E_{t_i}(G_i)-D't_i^k\quad\text{along }I,\qquad
 B_{d,i}\triangleq\frac{\sigma_{d,i}}u\longrightarrow A_i.
\]
At $(0,v_0)\in I\cap Z_{A_i}$, $\partial_v A_i\ne0$.
By Rouch\'e's theorem and local uniform convergence of derivatives,
$Z_{B_{d,i}}$ in a fixed small bidisc is a single simple graph
$v=v_{d,i}(u)$ for large $d$. By \eqref{eq:shift} and Lemma~\ref{lem:rigid},
$B_{d,i}^k\mid E_{\sigma_{d,i}}(G_{d,i})$ at $(0,v_{d,i}(0))$.
The identity theorem extends
\[
 \partial_v^j E_{\sigma_{d,i}}(G_{d,i})(u,v_{d,i}(u))=0
 \qquad(0\le j<k)
\]
to the whole graph. Thus division holds throughout the bidisc.
Lemma~\ref{lem:quotient} gives $A_i^k\mid E_{t_i}(G_i)$ there,
and the same identity theorem in overlapping charts extends this to
$M_{A_i}$. At each crossing $(u,A_i)$ are coordinates, so
$(u^k)\cap(A_i^k)=((uA_i)^k)$. Hence
\[
 t_i^k\mid E_{t_i}(G_i)\quad\text{along }I\cup M_{A_i},\qquad
 D'\in\bigcap\limits_{i=1}^m\mathcal D(t_i,R_i).
\]

By Proposition~\ref{lem:transfer} and the finite intersection property,
$\Ds$ is nonempty and compact. Take $D\in\Ds$ of maximal modulus.
For $\ep>0$, compactness gives a finite family with
\[
 \bigcap\limits_{i=1}^m\mathcal D(t_i,R_i)\subset\{|z|<|D|+\ep\}.
\]
For this family, $|D_{H_d}|>|D|+\ep$ along any sequence $d\to\infty$
would give a subsequential limit $D'$ in the intersection with
$|D'|\ge|D|+\ep$, a contradiction.
\end{proof}

\subsection{Common Taylor coefficients on the transverse curves}\label{sec:insert}
\begin{lemma}\label{lem:chart}
For a regular polynomial $A$ let $\mathcal G$ denote the boundary
components of $M_A$. Each $\Gamma\in\mathcal G$ admits a biholomorphic
chart $\Theta=\Theta_\Gamma$ from a neighborhood of $\T\times\{0\}$
onto a neighborhood of $\Gamma$. For $\zeta=\e^{\tau+\ii\theta}$,
\begin{equation}\label{eq:chart}
\begin{aligned}
 \Theta(\T\times\{0\})&=\Gamma,\qquad A\circ\Theta(\zeta,w)=wD(\zeta,w),\qquad D\ne0,\\
 \Theta(\zeta,w)\in\Hart
 &\ \Longleftrightarrow\ \tau<h(\theta,w),\qquad
 h(\theta,w)=-\frac{|w|^2}{2}+O(|w|^3).
\end{aligned}
\end{equation}
Here $D$ is holomorphic, $h$ is real analytic and the estimate is uniform in $\theta$.
The charts can be chosen with disjoint images avoiding $I$.
\end{lemma}

\begin{proof}
Extend the real analytic arc length parametrization $\T\to\Gamma$
holomorphically to an annulus about $\T$
\cite[Proposition~3.1.3]{Lebl}. For this extension $p=(u_0,v_0)$,
$A\circ p=0$ by the identity theorem and $u_0\ne0$ after shrinking.
By transversality we may orient $\Gamma$ so that
\[
 \varphi(u,v)\triangleq\log|u|+\frac{|v|^2}{2},\qquad
 \lambda(\theta)\triangleq
 \left.\partial_\tau(\varphi\circ p)(\e^{\tau+\ii\theta})\right|_{\tau=0}>0.
\]
Extend $l=\sqrt\lambda$ holomorphically from $\T$ and set
\[
 b(\zeta)\triangleq\overline{v_0\left(\frac{1}{\bar\zeta}\right)},\qquad
 \Theta(\zeta,w)\triangleq
 \left(u_0(\zeta)\e^{-l(\zeta)b(\zeta)w},\,v_0(\zeta)+l(\zeta)w\right).
\]
For $\zeta=\e^{\ii\theta}$ we have $b(\zeta)=\overline{v_0(\zeta)}$ and
\[
 (\varphi\circ\Theta)(\zeta,w)
 =(\varphi\circ p)(\zeta)-\Rea(lbw)+\Rea\bigl(\bar v_0lw\bigr)
    +\frac{|l|^2|w|^2}{2}=\frac{\lambda(\theta)}{2}|w|^2.
\]
Thus at $(\zeta,0)$, $\partial_w\Theta$ spans $\ker\partial\varphi$,
whereas $\partial_\tau(\varphi\circ\Theta)=\lambda>0$.
Hence $\Theta$ is locally biholomorphic and, by compactness and
injectivity on $\T\times\{0\}$, injective nearby. Since
$A\circ p=0$ and $\mathrm dA\ne0$, we get $A\circ\Theta=wD$ with $D\ne0$
as in \eqref{eq:chart}.
The implicit function theorem gives the boundary graph $\tau=h(\theta,w)$ with
\[
 0=\tfrac12\lambda|w|^2+h\bigl(\lambda+O(|h|+|w|)\bigr)
 \quad\Longrightarrow\quad h=-\tfrac12|w|^2+O(|w|^3).
\]
This proves \eqref{eq:chart}. By Remark~\ref{rem:surface} we can shrink the finitely many charts
to have disjoint images avoiding $I$.
\end{proof}

\begin{prop}\label{prop:insert}
Let $(t,\widetilde R)\in\X_{k+1}$, $R=c_k+t\widetilde R$,
$X=\Ph(t)+t^kR$, and fix a test $(s,L)$. For large $N$ there
are holomorphic pairs $(t_N,R_N)$ on $\Hart$ with
\begin{equation}\label{eq:AN}
 \begin{gathered}
 t_N=uA_N,\qquad A_N=A(1+u^2f_N),\qquad R_N=R+u^3g_N,\\
 X_N\triangleq\Ph(t_N)+t_N^kR_N,\qquad
 (t_N,R_N)\longrightarrow(t,R)\quad\text{locally uniformly}.
 \end{gathered}
\end{equation}
Here $f_N,g_N$ are holomorphic, $(t_N,R_N)$ are uniformly bounded,
the rows $X_N$ satisfy \eqref{eq:gap} uniformly and the only
singularities of $Z_{A_N}\cap\Hart$ are ordinary nodes.

In each chart \eqref{eq:chart} put
\[
 Z_N(\xi,W)\triangleq\Theta\left(\xi,\frac{W}{\sqrt N}\right),
 \qquad a(\xi)\triangleq\partial_w(t\circ\Theta)(\xi,0).
\]
On compact subsets of $\Hart\setminus I$ in the variables $(U,W)$,
uniformly over $\xi^N=U$,
\begin{equation}\label{eq:local}
 (t_N,R_N,X_N)(Z_N(\xi,W))\longrightarrow(s,L,Y)(U,W).
\end{equation}
There exists $\kappa>0$ such that, with $r_N=N^{-1/4}$,
$\lambda_N=1-\kappa r_N$ and any fixed $H,\eta>0$,
whenever $|W|\le H$ and $\eta/\sqrt N\le|\xi|^N\le \e^{-(H+1)^2/2}$,
we have
\begin{equation}\label{eq:bridge}
 t_N(Z_N(\xi,W))
 =\xi^NB(\xi^N,\lambda_N W)+\frac{a(\xi)W}{\sqrt N}
   +O_H\left(\frac{1}{N}\right).
\end{equation}
\end{prop}
\begin{proof}
In the charts of Lemma~\ref{lem:chart}, write $\tau=\log|\xi|$,
$w=\frac{W}{\sqrt N}$ and $U=\xi^N$. Define
\[
 \Hart_N^+\triangleq\{(u,v):|u|<\e^{\frac{1}{N}}\rho(v)\},\qquad
 d_\Gamma\triangleq(\tau^2+|w|^2)^{\frac{1}{2}}.
\]
For $\varphi=\log|u|+|v|^2/2$, $\partial_\tau(\varphi\circ\Theta)$ has a positive
lower bound near $\Gamma$. Thus \eqref{eq:chart} gives on
$\Hart_N^+\cap\{d_\Gamma\le 2r_N\}$,
\[
 \tau\le-\tfrac12|w|^2+K|w|^3+\tfrac KN\le\tfrac KN,
 \qquad \tau\le\tfrac{2K}N-|\tau|.
\]
On $\Hart$ we may omit $K/N$ and $2K/N$.
Combining the bounds with weights $1-r_N,r_N$ and using
$1-\lambda_N^2\ge\kappa r_N$ for $\kappa>4K+3$, $\kappa r_N<1$, we get
\begin{equation}\label{eq:collar}
 \begin{aligned}
 \log\frac{|U|}{\rho(\lambda_N W)}
 &=N\tau+\frac{\lambda_N^2}{2}|W|^2\\
 &\le 2K-Nr_N|\tau|-
 \left(\frac{1-r_N-\lambda_N^2}{2}-2Kr_N\right)|W|^2\\
 &\le 2K-Nr_Nd_\Gamma^2.
 \end{aligned}
\end{equation}
On $\Hart$ the term $2K$ vanishes, so $(U,\lambda_NW)\in\Hart$.
On $\Hart_N^+$ with $r_N/2\le d_\Gamma\le 2r_N$ the ratio is at most
$\exp(2K-N^{1/4}/4)$.

Put $F=(s,L-c_k)$ and $F^\sharp=(\frac{s}{W},L-c_k)$.
By \eqref{eq:test} both are entire, vanish on $I$ and are bounded
on $\Hart$ (for $s/W$ use compactness on $|U|,|W|\le1$).
Schwarz's lemma on $|U|<\rho(W)$ gives
\begin{equation}\label{eq:testdecay}
 |F(U,W)|+|F^\sharp(U,W)|\le K_0\frac{|U|}{\rho(W)}.
\end{equation}
Choose $\chi\in C^\infty([0,\infty),[0,1])$ with $\chi|_{[0,1]}=1$
and $\chi|_{[2,\infty)}=0$. Set $\chi_{\Gamma,N}=\chi(d_\Gamma/r_N)$
and $\mathcal M(f,g)=(Af,g)$. Extending each summand by zero off its chart, put
\[
 \begin{aligned}
 V_N&\triangleq u^{-3}\sum\limits_{\Gamma\in\mathcal G}
 \chi_{\Gamma,N}\left(\frac{s(U,\lambda_N W)}{A},
                          L(U,\lambda_N W)-c_k\right),\\
 T_N&\triangleq u^3\mathcal M V_N
     =\sum\limits_{\Gamma\in\mathcal G}\chi_{\Gamma,N}F(U,\lambda_N W).
 \end{aligned}
\]
In each chart,
\[
 \frac{s(U,\lambda_N W)}{A}
 =\frac{\lambda_N\sqrt N}{D(\xi,w)}
      \left(\frac{s}{W}\right)(U,\lambda_N W).
\]
Since $|uD|$ is bounded below and
$|\bpa\chi_{\Gamma,N}|=O(r_N^{-1})$, \eqref{eq:collar} and
\eqref{eq:testdecay} give, on $\Hart_N^+$ with
$\frac{r_N}{2}\le d_\Gamma\le 2r_N$,
\[
 |V_N|+|\bpa V_N|
 \le K_1\frac{\sqrt N}{r_N}\exp\left(2K-\frac{1}{4}N^{\frac{1}{4}}\right)
 \le K_1\e^{-c_1N^{\frac{1}{4}}}
\]
for some $c_1>0$. Outside these regions $\bpa V_N=0$.

The plurisubharmonic exhaustion $|z|^2-\log(1-|u|^2\e^{|v|^2-2/N})$,
$z=(u,v)$, gives pseudoconvexity of $\Hart_N^+$
\cite[Theorem~2.6.7(ii) and Definition~2.6.8]{Horm}.
Since $\supp\bpa V_N$ stays bounded, H\"ormander's estimate
\cite[Theorem~4.4.2, (4.4.5)]{Horm} with $p=q=0$ and zero potential
gives, componentwise for Lebesgue measure $\mathrm dV$,
\begin{equation}\label{eq:solve}
 \begin{gathered}
 \bpa Q_N=\bpa V_N,\\
 \int\limits_{\Hart_N^+}\frac{|Q_N(z)|^2}{(1+|z|^2)^2}\dd V(z)
 \le\int\limits_{\Hart_N^+}|\bpa V_N|^2\dd V
 \le K_2\e^{-2c_1N^{\frac{1}{4}}}.
 \end{gathered}
\end{equation}
By local regularity \cite[proof of Theorem~4.2.5, part~(a)]{Horm},
$\bpa(V_N-Q_N)=0$ gives a holomorphic representative $P_N=V_N-Q_N$.
Take $Q_N=V_N-P_N$. For $z\in\Hart$, set $d=\rho(v)/(4N)$ and $B=B(z,d)$.
Since $|v|\rho(v)\le1$, for $z'=(u',v')\in B$,
\[
 \frac{|u'|}{\rho(v')}
 \le\left(1+\frac{1}{4N}\right)\e^{|v|d+\frac{d^2}{2}}
 <\e^{\frac{1}{N}},\qquad B(z,d)\subset\Hart_N^+.
\]
By the mean value formula for $P_N$,
\[
 Q_N(z)-\frac1{|B|}\int_B Q_N\dd V
 =V_N(z)-\frac1{|B|}\int_B V_N\dd V .
\]
This vanishes if $B\cap\supp\bpa V_N=\varnothing$. Otherwise
$d_\Gamma\ge r_N/2$ on $B$ in one chart by local Lipschitz continuity
and $d=o(r_N)$, so $\norm{V_N}_B\le K_1\e^{-c_1N^{1/4}}$.
Thus by Cauchy--Schwarz and \eqref{eq:solve},
\[
 \begin{aligned}
 |Q_N(z)|&\le |B|^{-\frac{1}{2}}\norm{Q_N}_{L^2(B)}
                 +2K_1\e^{-c_1N^{\frac{1}{4}}}\\
 &\le K_3N^2(1+|z|^2)\rho(v)^{-2}\e^{-c_1N^{\frac{1}{4}}},
 \qquad |B|=\frac{\pi^2d^4}{2}.
 \end{aligned}
\]
Since $A$ is polynomial and $|u|\le\rho(v)$, for some $p,K_4,c_2>0$,
\begin{equation}\label{eq:insert}
 \begin{aligned}
 \norm{u^3\mathcal M P_N-T_N}_\Hart
 &=\norm{u^3\mathcal M Q_N}_\Hart\\
 &\le K_4N^2\e^{-c_1N^{\frac{1}{4}}}
       \sup\limits_{v\in\C}(1+|v|)^p\rho(v)
 \le K_4\e^{-c_2N^{\frac{1}{4}}}.
 \end{aligned}
\end{equation}

Write $P_N=(f_N^0,g_N)$. By Sard's theorem \cite[Theorems~4.1 and~7.2]{Sard}, take a
common regular value $\ep_N$ of $u^{-2}+f_N^0$ on $\Hart\setminus I$
and on $Z_A\cap(\Hart\setminus I)$ with $|\ep_N|<\e^{-N}$.
Put $f_N=f_N^0-\ep_N$. Then $Z_{1+u^2f_N}$ is smooth, avoids $I$
and meets $Z_A$ transversely, giving only ordinary nodes. Since
$\norm{\ep_N u^3A}_\Hart\le \e^{-N}\norm{u^3A}_\Hart$,
\eqref{eq:insert} and \eqref{eq:AN} give
\[
 (t_N,R_N)=(t,R)+T_N+O\bigl(\e^{-c_2N^{\frac{1}{4}}}\bigr)
 \quad\text{uniformly on }\Hart.
\]
On $d_\Gamma\le r_N$,
$|t|+|R-c_k|=|uA|(1+|\widetilde R|)=O(r_N)$.
Elsewhere \eqref{eq:testdecay} gives $T_N=o(1)$ uniformly. Hence
\[
 (t_N,R_N,X_N)=
 \begin{cases}
 (s,L,Y)(U,\lambda_NW)+O(r_N) & (d_\Gamma\le r_N),\\
 (t,R,X)+o(1) & \text{elsewhere}.
 \end{cases}
\]
This gives uniform boundedness and, since $X_N|_I=x$, \eqref{eq:gap}
uniformly. Local convergence follows as $\supp T_N$ shrinks to $\partial M$.

Both on compact subsets of $\Hart\setminus I$ in \eqref{eq:local}
and in the range of \eqref{eq:bridge}, $|W|$ is bounded and
$\log|U|+|W|^2/2\le-\ep$ for some $\ep>0$. Thus for large $N$,
\[
 \begin{gathered}
 N\log|\xi|=\log|U|<Nh\left(\arg\xi,\frac W{\sqrt N}\right)
 =-\frac{|W|^2}{2}+O(N^{-1/2}),\\
 d_\Gamma\le\frac{-\log|U|}N+\frac{|W|}{\sqrt N}
 =O\left(\frac{\log N}N+\frac1{\sqrt N}\right)<r_N.
 \end{gathered}
\]
Now $\lambda_N\to1$ gives \eqref{eq:local}, also after differentiation
in $W$ by Cauchy's formula. Since $\chi_{\Gamma,N}=1$, we obtain
\eqref{eq:bridge} from
\[
 t_N\circ Z_N-s(U,\lambda_NW)
 =t\circ Z_N+O(\e^{-c_2N^{1/4}})
 =\frac{a(\xi)W}{\sqrt N}+O_H(N^{-1}).\qedhere
\]
\end{proof}

\begin{lemma}\label{lem:connect}
In Proposition~\ref{prop:insert}, fix $\Gamma\in\mathcal G$ and
a zero $\beta$ of $B_0$ with germ $\beta(U)$ as in \eqref{eq:roots}.
For sufficiently small fixed $U\ne0$ and all large $N$, each root
$\xi$ of $\xi^N=U$ admits a $W_{N,\xi}$ with
\begin{equation}\label{eq:link}
 t_N\left(\Theta\left(\xi,\frac{W_{N,\xi}}{\sqrt N}\right)\right)=0,
 \qquad W_{N,\xi}=\beta(U)+o(1).
\end{equation}
The convergence is uniform in $\xi$, and the corresponding points
are accessible for $A_N$.
\end{lemma}

\begin{proof}
By Proposition~\ref{prop:insert}, $M\subset Z_{A_N}$, $A_N|_I=A_0$,
and all singularities in $\Hart$ are nodes. Thus every point of $M$
is accessible. If $\beta=0$, simplicity and \eqref{eq:test} give
$\beta(U)=0$. Take $W_{N,\xi}=0$, since $\Theta(\xi,0)\in M$
by \eqref{eq:chart}.

Suppose $\beta\ne0$. Put $b(W)\triangleq\frac{B_0(W)}{W}$,
$b(0)=B_0'(0)$ and $\alpha\triangleq a(1)=u(\Theta(1,0))D(1,0)\ne0$
by \eqref{eq:chart}.
Choose a closed disc $\Delta$ centered at $\beta$ containing no other zero of $B_0$.
For $H>\max_{W\in\Delta}|W|$, $0<q\le\e^{-(H+1)^2/2}$ and $L_0>1$,
let $L_0/(2\sqrt N)\le|\xi|^N\le q$. On $\partial\Delta$,
\eqref{eq:bridge} and the mean value estimate give
\[
 \begin{aligned}
 &|\xi^{-N}t_N(Z_N(\xi,W))-B_0(W)|\\
 &\le |B(\xi^N,\lambda_N W)-B_0(W)|
   +\frac{2H|a(\xi)|+O_H(N^{-\frac{1}{2}})}{L_0}\\
 &\le C_H(q+r_N+L_0^{-1})<\min\limits_{\partial\Delta}|B_0|
 \end{aligned}
\]
for $q$ small, $L_0$ large and then $N$ large.
By Rouch\'e's theorem and the implicit function theorem, the unique
root $W_N(\xi)\in\Delta$ is simple and holomorphic on this annulus,
with connected graph. For fixed $0<|U|<q$, \eqref{eq:local} and
Rouch\'e's theorem on small circles about $\beta(U)$ give
\[
 W_{N,\xi}\triangleq W_N(\xi),\qquad
 \max\limits_{\xi^N=U}|W_{N,\xi}-\beta(U)|\to0.
\]

Since $b'(\beta)\ne0$, for large $L_0$ choose
$W_*\in\operatorname{int}\Delta$ with $b(W_*)=-\alpha/L_0$.
Along a simple polygonal path from $W_*$ to $0$ avoiding $Z_b$,
choose a continuous logarithm
\[
 \mu(W)=\log\frac{-\alpha}{b(W)},\qquad \mu(W_*)=\log L_0.
\]
For $\mu\in\C$ set $\xi_N(\mu)\triangleq\exp(\frac{\mu-\frac{1}{2}\log N}{N})$.
Since $\xi_N(\mu)^N=\frac{\e^\mu}{\sqrt N}$ and $\xi_N(\mu)\to1$,
\eqref{eq:bridge} gives locally uniformly for $(\mu,W)\in\C^2$
\[
 \begin{aligned}
 \sqrt N\,t_N(Z_N(\xi_N(\mu),W))
 &=\e^\mu B\left(\frac{\e^\mu}{\sqrt N},\lambda_N W\right)
     +a(\xi_N(\mu))W+O_H\left(\frac{1}{\sqrt N}\right)\\
 &\longrightarrow W(\alpha+\e^\mu b(W)).
 \end{aligned}
\]
By \eqref{eq:AN} the left side vanishes at $W=0$. Hence
Lemma~\ref{lem:quotient} gives, uniformly along the path for $|z|\le1$,
\[
 \frac{\sqrt N\,t_N(Z_N(\xi_N(\mu(W)+z),W))}{W}
 \longrightarrow \alpha+\e^{\mu(W)+z}b(W)=\alpha(1-\e^z).
\]
The limit has a single simple zero in every $|z|<r_0$, $0<r_0<1$.
By Rouch\'e's theorem and uniqueness, the zeros give a continuous
branch $\mu_N(W)=\mu(W)+o(1)$ uniformly along the path. Since
\[
 |\xi_N(\mu_N(W))|^N=\frac{\exp(\Rea\mu_N(W))}{\sqrt N},
 \qquad |\xi_N(\mu_N(W_*))|^N=\frac{L_0+o(1)}{\sqrt N},
\]
\eqref{eq:chart} places the path in $\Hart$, starting on the graph
of $W_N$ and ending at $w=0$ in $M$. As $u\ne0$ on the chart, the
graph and path lie in $Z_{A_N}\cap\Hart$ by \eqref{eq:AN}.
\end{proof}

\begin{prop}\label{prop:trace}
Assume Theorem~\ref{th:jet} at order $k$. Fix $D\in\Ds$,
$(t,\widetilde R)\in\X_{k+1}$ and a test $(s,L)$ as in \eqref{eq:test}.
Suppose $B_*>0$ and $|D_H|\le B_*$ for every solution $H$ satisfying \eqref{eq:roots}
with $E=E_s(H)$. Put $R=c_k+t\widetilde R$. Then
$X=\Ph(t)+t^kR$ has a solution $G$ satisfying \eqref{eq:div} whose
quotient $J$ in \eqref{eq:J} satisfies
\[
 J|_I=D,\qquad \norm J_M\le B_*.
\]
\end{prop}

\begin{proof}
Set $\mathcal K=\{z\in\C:|z|\le B_*\}$. By \eqref{eq:AN} in
Proposition~\ref{prop:insert}, $A_N|_I=A_0$, $R_N|_I=c_k$.
As in Lemma~\ref{lem:connect}, every point of $M$ is accessible
for $A_N$. Proposition~\ref{lem:transfer} gives solutions $G_N$ with
\begin{equation}\label{eq:EN}
 \begin{gathered}
  E_N\triangleq E_{t_N}(G_N)=D u^k A_0(v)^k+O(u^{k+1}),\\
  A_N^k\mid E_N\ \text{at every accessible point of }Z_{A_N}.
 \end{gathered}
\end{equation}
At crossings with $I$, $(u,A_N)$ are coordinates. Thus
$J_N\triangleq E_N/t_N^k$ is holomorphic near $I\cup M$ with $J_N|_I=D$.
By Montel's theorem, \eqref{eq:AN} and Lemma~\ref{lem:quotient},
along a subsequence
\[
 G_N\to G,\quad XG=1,\quad \norm G_\Hart\le C,\qquad
 \frac{t_N}t=1+u^2f_N\to1
\]
locally uniformly. Thus $t_N,t$ eventually have the same zeros locally
near $I\cup M$. Applying the lemma again gives
\[
 J_N\to J=\frac{E_t(G)}{t^k}\quad\text{locally near }I\cup M,\qquad J|_I=D.
\]

In each chart $\Theta=\Theta_\Gamma$, on $r_0<|\zeta|<1$ we have
\[
 j_N(\zeta)\triangleq J_N(\Theta(\zeta,0))
 \longrightarrow j(\zeta)\triangleq J(\Theta(\zeta,0))
 \quad\text{locally uniformly}.
\]
Since $B_0'(0)\ne0$, choose $c,d,b>0$ with
$c<\rho(d)$ and $\inf_{|U|\le c}|\partial_W B(U,0)|\ge b$.
For $|\zeta|^N=c$, $|W|\le d$, we have $Z_N(\zeta,W)\in\Hart$ for large $N$.
As $t_N(Z_N(\zeta,0))=0$, \eqref{eq:local} gives
\begin{equation}\label{eq:circle}
 \begin{aligned}
 a_N(\zeta)&\triangleq[W]\,t_N(Z_N(\zeta,W))
     =\zeta^N\partial_W B(\zeta^N,0)+o(1),\\
 [W^k]E_N(Z_N(\zeta,W))&=a_N(\zeta)^k j_N(\zeta).
 \end{aligned}
\end{equation}
On $|\zeta|^N=c$ we have $|a_N|\ge\frac{cb}{2}$. Cauchy's estimate
 and \eqref{eq:jets} give
\begin{equation}\label{eq:bounded}
 |j_N(\zeta)|\le\left(\frac{2}{dcb}\right)^k
 \sup\limits_N\norm{E_N}_\Hart<\infty.
\end{equation}

Set $q=\lfloor\sqrt N\rfloor$, $\theta_N=2\pi q/N$, $\rho_N=c^{1/N}$ and
\[
 P_N(\eta)\triangleq\frac1{\theta_N}\int_0^{\theta_N}
 j_N(\rho_N\eta\e^{\ii t})\dd t,\qquad \eta\in\T.
\]
We claim that
\begin{equation}\label{eq:poisson-trace}
 \sup\limits_{\eta\in\T}\dist(P_N(\eta),\mathcal K)\longrightarrow0.
\end{equation}
For a nearest $N$th root of unity $\eta'$ to $\eta$, \eqref{eq:bounded} gives
\[
 |P_N(\eta)-P_N(\eta')|
 \le\frac{2\pi}{N\theta_N}\sup\limits_{|\zeta|=\rho_N}|j_N(\zeta)|
 =O(q^{-1}).
\]
On any subsequence choose $\eta_N^N=1$ maximizing
the distance in \eqref{eq:poisson-trace} among the roots. Take $n=N$, $\omega=1$
in \eqref{eq:rootsum}, so $\xi_l^N=U=\e^\sigma$.
By Proposition~\ref{prop:insert} and $\norm{G_N}_\Hart\le C$,
$(G_N,E_N)\circ Z_N$ are locally uniformly bounded on the cover.
Lemma~\ref{lem:arcs} gives a further subsequence with
\begin{equation}\label{eq:averageE}
 \begin{aligned}
 H&=\lim\limits_{N\to\infty}\mathcal B_N(G_N\circ Z_N),\qquad
 \norm H_\Hart\le C,\\
 YH&=\lim\limits_{N\to\infty}\mathcal B_N((X_NG_N)\circ Z_N)=1,\\
 E_s(H)&=\lim\limits_{N\to\infty}\mathcal B_N(E_N\circ Z_N).
 \end{aligned}
\end{equation}
Indeed, by \eqref{eq:local},
\[
 \begin{aligned}
 &\left|\mathcal B_N((X_NG_N)\circ Z_N)
      -Y\mathcal B_N(G_N\circ Z_N)\right|\\
 &\qquad\le C\max\limits_{0\le l<q}|X_N(Z_N(\xi_l,W))-Y(U,W)|\to0,\\
 &\mathcal B_N(\Ps(t_N\circ Z_N))\to\Ps(s)
 \end{aligned}
\]
locally uniformly. The bounded limits extend across $I$
by \cite[Theorem~1.6.1]{Lebl}.

Fix a zero $\beta$ of $B_0$, a sufficiently small $U\ne0$ and $0\le j<k$.
For $\zeta^N=U$, Lemma~\ref{lem:connect}, \eqref{eq:EN} and Cauchy's
estimates on a fixed disc about $\beta(U)$ give
\[
 \begin{aligned}
 \partial_W^j(E_N\circ Z_N)(\zeta,W_{N,\zeta})&=0,\\
 |\partial_W^j(E_N\circ Z_N)(\zeta,\beta(U))|
 &\le K_U|W_{N,\zeta}-\beta(U)|=o(1)
 \end{aligned}
\]
uniformly by \eqref{eq:link}. Averaging and differentiating
\eqref{eq:averageE} yields \eqref{eq:roots}.
For $\gamma(U)=(U\partial_W B(U,0))^k$, \eqref{eq:leading} now gives
\[
 \frac{[W^k]E_s(H)}{\gamma(U)}
 =\frac{D_H B_0'(0)^k+O(U)}{(B_0'(0)+O(U))^k}
 =D_H+O(U).
\]
This quotient extends to $|U|\le c$. By \eqref{eq:circle},
\[
 \inf\limits_{|U|=c}|\gamma(U)|\ge(cb)^k,\qquad
 \sup\limits_{|\zeta|^N=c}
 \left|\frac{a_N(\zeta)^k}{\gamma(\zeta^N)}-1\right|\to0.
\]
Hence by \eqref{eq:bounded}, \eqref{eq:circle} and Cauchy's formula in $W$,
uniformly for $\sigma=\log c+\ii t$, $0\le t\le2\pi$,
\[
 \begin{aligned}
 \mathcal B_N j_N(\sigma)
 &=\frac1q\sum\limits_{l=0}^{q-1}
        \frac{a_N(\xi_l)^k}{\gamma(U)}j_N(\xi_l)+o(1)\\
 &=\frac{[W^k]\mathcal B_N(E_N\circ Z_N)}{\gamma(U)}+o(1)
 \longrightarrow\frac{[W^k]E_s(H)}{\gamma(U)} .
 \end{aligned}
\]
By \eqref{eq:contour} and Cauchy's formula in $U$,
\[
 \lim\limits_{N\to\infty}P_N(\eta_N)=\frac{1}{2\pi\ii}\int\limits_{|U|=c}
 \frac{[W^k]E_s(H)}{\gamma(U)}\frac{\dd U}{U}=D_H\in\mathcal K.
\]
This proves \eqref{eq:poisson-trace} by maximality. By
Lemma~\ref{lem:short-arcs} and compactness of $\T$,
$\limsup_{|\zeta|\to1}|j(\zeta)|\le B_*$ in each chart.
The maximum principle on each component of $M$ truncated at $|\zeta|=r$
therefore gives
\[
 \norm J_M\le\limsup_{r\uparrow1}\max_{\Gamma\in\mathcal G}
 \sup_{|\zeta|=r}|J(\Theta_\Gamma(\zeta,0))|\le B_*.\qedhere
\]
\end{proof}

\begin{proof}[Proof of Theorem~\ref{th:jet}]
The case $k=0$ is Hypothesis~\ref{hyp:bound}.
Assume the assertion at order $k$ and choose $D\in\Ds$ by
Proposition~\ref{prop:common}. For $(t,\widetilde R)\in\X_{k+1}$, put
\[
 R\triangleq c_k+t\widetilde R,\qquad (t,R)\in\Y_k,\qquad
 \Phi_{<k+1}(t)+t^{k+1}\widetilde R=\Ph(t)+t^kR.
\]
For $\ep>0$, apply Propositions~\ref{prop:common} and~\ref{prop:trace}
with $B_*=|D|+\ep$. The resulting solutions $G_\ep$ satisfy
\[
 J_\ep=\frac{E_t(G_\ep)}{t^k},\qquad
 J_\ep|_I=D,\qquad \norm{J_\ep}_M\le |D|+\ep.
\]
As $\ep\downarrow0$, Lemma~\ref{lem:quotient} gives a limiting
solution and quotient with $J|_I=D$, $\norm J_M\le|D|$.
Every component of $M$ meets $I$ by \eqref{eq:curve}, so $J|_M=D$
by the maximum principle. Since $(u,A)$ are coordinates at the
crossings, $t\mid J-D$ along $I\cup M$. Setting $D_k\triangleq D$ yields
\[
 G_2-\Psi_{<k+1}(t)=t^k(J-D),\qquad
 t^{k+1}\mid G_2-\Psi_{<k+1}(t)\quad\text{along }I\cup M.\qedhere
\]
\end{proof}

\subsection{The two-point obstruction to bounded division}\label{sec:two}

\begin{prop}\label{prop:two}
Hypothesis~\ref{hyp:bound} implies Hypothesis~\ref{hyp:IC}
with the sequence from Theorem~\ref{th:jet} applied to the Taylor
coefficients of $\Phi$.
\end{prop}

\begin{proof}
Let $\Phi,F,a,k,z_0,z_a$ be as in Hypothesis~\ref{hyp:IC}.
For $b\in\{0,a\}$ we have $F=\Ph(z_b)+O((u-b)^k)$.
Apply Lemma~\ref{lem:deformation} with $\mathcal B=\{0,a\}$ to obtain
$L,P,R_0$ and
\begin{equation}\label{eq:two-local}
 t_0(u)=u(u-a)\e^{L(u)}=z_b(u)+O((u-b)^{k+1}),\qquad
 F=\Ph(t_0)+t_0^kR_0.
\end{equation}
For $(u,s)\in K=[0,1]^2$ and $T=(1-s)t_0(u)$,
\begin{equation}\label{eq:deform}
 Y(u,s)\triangleq\Ph(T)+T^k\big(R_0(u)+sP(u,s)\big)\in U.
\end{equation}

For integers $N\ge2$ put
\begin{equation}\label{eq:chi}
 q\triangleq u\e^{\frac{v^2}{2}},\qquad
 \chi_N(q)\triangleq1-(1-q)^{\frac{1}{N}},\qquad
 s_N\triangleq\chi_N(q),
\end{equation}
using the logarithm on the right half-plane with $\log1=0$.
Since $|q|<\e^{-(\Ima v)^2}\le1$ on $\Hart$, we have
$|1-q|<2$ and $|\arg(1-q)|<\pi/2$. Hence
\[
 \dist(s_N,[0,1])\le2^{1/N}-1+\frac{\pi\,2^{1/N}}{2N}=O(N^{-1}).
\]
Also $\chi_N\to0$ locally uniformly on $\overline\D\setminus\{1\}$. Set
\begin{equation}\label{eq:deformed-row}
 \begin{gathered}
 H_N\triangleq1-s_N-\frac{v}{N},\qquad
 A_N\triangleq(u-a)\e^{L(u)}H_N,\qquad t_N\triangleq uA_N,\\
 R_N\triangleq R_0(u)+s_NP(u,s_N),\qquad
 X_N\triangleq\Ph(t_N)+t_N^k R_N.
 \end{gathered}
\end{equation}
Since $k\ge1$, \eqref{eq:deformed-row} gives uniformly in $N$,
\[
 |R_N|\le K_1,\qquad |X_N-x|+|t_N|
 \le K_1(1+|v|)\rho(v)\longrightarrow0\quad\text{as }|v|\to\infty.
\]
If $v$ stays bounded as $N\to\infty$, pass to a subsequence with
$(u,v,s_N)\to(u_*,v_*,s_*)\in\clHart\times[0,1]$ and set
$q_*=u_*\e^{v_*^2/2}$. Then
\[
 \begin{aligned}
 q_*\ne1&\ \Longrightarrow\ s_*=0,\qquad X_N\to F(u_*),\\
 q_*=1&\ \Longrightarrow\ 1\le\e^{-(\Ima v_*)^2},\qquad v_*\in\R,\\
 &\ \Longrightarrow\ u_*=\e^{-v_*^2/2}\in[0,1],\qquad X_N\to Y(u_*,s_*).
 \end{aligned}
\]
Thus all cluster values lie in the compact set $F(\overline\D)\cup Y(K)\subset U$
by \eqref{eq:deform}. Since $X_N|_I=x$, \eqref{eq:gap} follows for large $N$.

Since $A_N(0,v)=-a\e^{L(0)}(1-v/N)$, its zero at $N$ is simple.
For $0<y\le N$, put $u(y)=\rho(y)(1-(y/N)^N)$. Then
\[
 q(u(y),y)=1-(y/N)^N\in[0,1),\qquad H_N(u(y),y)=0.
\]
As $u(y)$ decreases strictly from $1$ to $0$, take $y_*$ with $u(y_*)=a$.
Since $a<\rho(y_*)\le\rho(v)$ for $0\le v\le y_*$, we have
\[
 \begin{gathered}
 \{(u(y),y):y_*\le y\le N\}\cup\{(a,v):0\le v\le y_*\}
 \subset Z_{A_N}\cap\Hart,\\
 \partial_v H_N=-\frac{qv}{N}(1-q)^{1/N-1}-\frac1N<0
 \quad\text{on this path}.
 \end{gathered}
\]
Thus $((u-a)\e^{L(u)},H_N)$ are coordinates at $(a,y_*)$, the only
node on the path. The other points are regular, so $(a,0)$ is accessible.

By Theorem~\ref{th:jet} and Proposition~\ref{lem:transfer}, $X_N$
has a solution $G_N$ satisfying \eqref{eq:extend}. Since
$H_N(a,0)=(1-a)^{1/N}>0$, restriction to $v=0$ gives, for
$b\in\{0,a\}$ and $0\le j<k$,
\[
 [h^j]\bigl(G_{N,2}(b+h,0)-\Ps(t_N(b+h,0))\bigr)=0.
\]
By \eqref{eq:chi}, \eqref{eq:deformed-row} and Lemma~\ref{lem:quotient},
locally uniformly on $\D$ along a subsequence,
\[
 (t_N,X_N,G_N)(\cdot,0)\to(t_0,F,g),\qquad
 Fg=1,\qquad\norm g_\D\le C.
\]
Hence Cauchy's formula and \eqref{eq:two-local} give
\[
 g_2(u)=\Ps(t_0(u))+O((u-b)^k)=\Ps(z_b(u))+O((u-b)^k)
 \quad(b=0,a).\qedhere
\]
\end{proof}

\begin{corollary}\label{cor:hartogs}
For every $0<\delta<r<1$, the polynomial rows satisfying
\eqref{eq:gap} have unbounded division constants on $\Hart$.
\end{corollary}
\begin{proof}
A uniform bound implies Hypothesis~\ref{hyp:bound} by
Lemma~\ref{lem:quotient}, hence Hypothesis~\ref{hyp:IC} by
Proposition~\ref{prop:two}. This contradicts
Proposition~\ref{prop:obstruction}.
\end{proof}

\section{Density of regular paths on the bidisc}\label{bd:regular}

Equip $\mathcal A\triangleq C(\overline\D^2)\cap\mathcal O(\D^2)$
with the uniform norm. Use $U,x$ from \eqref{eq:target} and
$\Ph,\Ps$ from \eqref{eq:jets}.

\begin{hyp}\label{hyp:bd}
There is a finite $C>0$ such that every $X\in\mathcal A^2$
with $X(0,0)=x$ and $X(\overline\D^2)\subset U$ admits a holomorphic
column $G$ on $\D^2$ with $XG=1$ and $\norm G_\infty\le C$.
\end{hyp}
In Sections~\ref{bd:regular}--\ref{bd:common}, a solution is a
holomorphic right inverse with the bound in Hypothesis~\ref{hyp:bd}.

\subsection{Simple roots and disjoint graphs on the torus}\label{bd:s1}

For $d\ge1$ consider polynomials of bidegree $(d,d)$ and phase $\omega$,
\begin{equation}\label{bd:phase}
 Q(z,w)=\sum\limits_{a,b=0}^d q_{ab}z^aw^b,\qquad
 q_{00}=1,\quad q_{dd}=\omega,\quad |\omega|=1,
\end{equation}
where $q_{ab}=\omega\overline{q_{d-a,d-b}}$ and $q_{d0}\ne0$.
For $z=\exp(\ii(u+v))$ and $w=\exp(\ii(u-v))$ set
\begin{equation}\label{bd:e1}
 p(u,v)=\omega^{-\frac{1}{2}}\exp(-\ii du)Q(z,w),\qquad
 \mathcal D=\ii(z\partial_z-w\partial_w).
\end{equation}
For real $u,v$, $p$ is real and $\mathcal D$ acts as $\partial_v$.
Choose $\omega^{1/2}$ continuously along paths.

For $u\in\R$ let $v_1(u),\ldots,v_{2d}(u)$ be the roots of
$p(u,\cdot)$ modulo $2\pi$, counted with multiplicity. Consider the
following conditions on local labels, for $1\le j\le2d$.
\begin{equation}\label{bd:weak}
 v_j(u)\in\R,\qquad |v_j(u)-v_j(u')|\le |u-u'|.
\end{equation}
\begin{equation}\label{bd:strict}
 v_j(u)\in\R,\qquad p_v(u,v_j(u))\ne0,\qquad |v'_j(u)|<1.
\end{equation}
For $d=0$, $Q=1$ satisfies both conditions. Multiplication
concatenates the root lists in \eqref{bd:weak} and multiplies the
phases in \eqref{bd:phase}. For $|a|=|b|=1$ the roots of
$(1-az)(1-bw)$ have slopes $-1$ and $1$.

\begin{lemma}\label{bd:l1.1}
The operators $1+\ep\mathcal D$, $\ep\in\R$, preserve
\eqref{bd:phase} and \eqref{bd:weak}. A product of at least $2d$
such operators with nonzero parameters sends every $Q$ satisfying
\eqref{bd:weak} to a polynomial satisfying \eqref{bd:strict}.
\end{lemma}

\begin{proof}
The periodic analogue of Nuij's operator \cite[Lemma, pp.~69--70]{Nuij}
sends $q_{ab}$ to $(1+\ii\ep(a-b))q_{ab}$, preserving \eqref{bd:phase}.
For $d\ge1$ and $\ep\ne0$, factoring $\e^{\ii dv}p$ in $\e^{\ii v}$
gives, off the roots,
\[
 p=C(u)\prod\limits_{l=1}^{2d}\sin\frac{v-v_l}{2},\qquad
 \frac{\partial_v p}{p}=\frac{1}{2}\sum\limits_{l=1}^{2d}\cot\frac{v-v_l}{2}.
\]
If there are $h$ distinct roots, Rolle's theorem for $\e^{v/\ep}p(u,v)$
gives a zero of $p+\ep p_v$ in each cyclic gap. Each old
multiplicity drops by one, leaving $2d-h$ old zeros, hence exactly
one simple zero per gap.

Since the product of the roots in $\e^{\ii v}$ is
$\exp(\ii\sum_{l=1}^{2d}v_l)=q_{0d}/q_{d0}$,
we have $\sum_{l=1}^{2d}v_l'=0$ almost everywhere. The new root $V$
in an open gap is analytic by the implicit function theorem.
Differentiating $\sum_{l=1}^{2d}\cot((V-v_l)/2)=-2/\ep$ where the
Lipschitz labels are differentiable gives
\[
 V'(u)=\frac{\sum\limits_{l=1}^{2d} a_l v_l'}{\sum\limits_{l=1}^{2d} a_l},\qquad
 a_l=\sin^{-2}\bigl(\frac{V-v_l}{2}\bigr).
\]
Locally $1\le a_l\le C_1$. Hence almost everywhere, and by
continuity everywhere in this neighborhood,
\[
 |V'|=\frac{|\sum_{l=1}^{2d}(a_l-1)v_l'|}{\sum_{l=1}^{2d}a_l}
 \le1-\frac{2d}{\sum_{l=1}^{2d}a_l}\le1-C_1^{-1}.
\]
Order the roots locally and set $V=v_l$ on
$E=\{v_l=v_{l+1}\}$ for the gap $[v_l,v_{l+1}]$.
If $[u,u']$ meets $E$ first at $a$ and last at $b$, continuity gives
\[
 |V(u')-V(u)|\le(u'-b)+|v_l(b)-v_l(a)|+(a-u)\le u'-u.
\]
Thus \eqref{bd:weak} persists. After $2d-1$ steps all roots are
simple, so one further step gives \eqref{bd:strict}.
\end{proof}

\begin{lemma}\label{bd:l1.2}
If $Q$ satisfies \eqref{bd:strict}, its zeros on $\T^2$ form $d$
disjoint graphs of orientation-preserving real analytic circle
diffeomorphisms. The leading coefficient in $z$ is nonzero for
$|w|\le1$. The $d$ roots in $z$ lie in $\D$ for $w\in\D$ and are
simple and unimodular for $w\in\T$. These assertions hold also
with $z,w$ interchanged. If $Q$ is nonzero on the diagonal circle,
the image of each connected component of the normalization of
$\{Q=0\}\cap\D^2$ meets the diagonal.

Conversely, suppose $Q$ satisfies \eqref{bd:phase} and its leading
coefficient in $z$ is nonzero on $\T$. If its zeros on $\T^2$ form
$d$ such graphs counted with multiplicity, allowing intersections
and coincidences, then $Q$ satisfies \eqref{bd:weak}.
\end{lemma}

\begin{proof}
For $d>0$ order the lifted roots on the real $u$-axis by
$v_j<v_{j+1}$ and $v_{j+2d}=v_j+2\pi$ for $j\in\Z$.
They are analytic by simplicity and the implicit function theorem. By \eqref{bd:e1},
\[
 p(u+\pi,v+\pi)=(-1)^dp(u,v),\qquad
 \exp\left(\ii\sum\limits_{j=1}^{2d}v_j(u)\right)
 =\frac{q_{0d}}{q_{d0}}.
\]
Simplicity and order give $v_j(u+\pi)=v_{j+h}(u)+\pi$ for a fixed
$h\in\Z$. The sum of the lifts is constant, so
\[
 0=\sum_{j=1}^{2d}\bigl(v_j(u+\pi)-v_j(u)\bigr)=2\pi(h+d).
\]
Thus $h=-d$ and $v_j(u+2\pi)=v_j(u)$. Both angles $u\pm v_j(u)$
increase by $2\pi$ with positive derivative. The double covering
\eqref{bd:e1} pairs $j$ with $j+d$ modulo $2d$, giving $d$ disjoint
graphs. At a zero,
\[
 \tfrac12(p_u\pm p_v)=\tfrac12(-v_j'\pm1)p_v\ne0.
\]
Hence both projections have simple fibers over $\T$. For a local
holomorphic root $y(\e^{\ii t})=\e^{\ii g(t)}$, we have
\[
 \left.\partial_\rho\log|y(\rho\e^{\ii t})|\right|_{\rho=1}
 =\Rea\frac{\e^{\ii t}y'(\e^{\ii t})}{y(\e^{\ii t})}
 =g'(t)>0.
\]
Thus the $d$ roots in $z$ lie in $\D$ for $|w|<1$ near one.
Since $Q(z,w)=0$ and $|z|=1$ imply $|w|=1$, the argument principle
gives the same count for every $w\in\D$. In particular the leading
coefficient never vanishes there. Interchanging $z,w$ gives the
other projection.

Assume $Q(\zeta,\zeta)\ne0$ on $\T$. The discriminant in $z$ has
finitely many zeros, all off $\T$. Complete the coverings over the
disc minus these values \cite[Theorems~8.4 and~8.5]{Forster}. The
bounded coordinate $z$ extends across the punctures, and the boundary
graphs give collars. On each compact bordered component $S$, the
interior projection $w$ is proper of degree $l\ge1$
\cite[Theorem~4.24]{Forster}. Since $|z|=|w|=1$ and $z\ne w$ on
$\partial S$, we have $w-tz\ne0$ there for $0\le t\le1$.
By the argument principle the zero count, with multiplicities, is
\[
 N_S(w-tz)=\frac1{2\pi\ii}\int_{\partial S}\frac{\dd(w-tz)}{w-tz}
 =N_S(w)=l,
\]
since the integral is continuous and integer-valued. Take $t=1$.

Conversely, for each graph $(t,g(t))$ in angle coordinates,
\[
 u=\frac{t+g(t)}{2},\qquad v=\frac{t-g(t)}{2},\qquad
 \left|\frac{\mathrm dv}{\mathrm du}\right|
 =\left|\frac{1-g'}{1+g'}\right|<1.
\]
The double covering gives two roots per graph, hence $2d$ roots
counted with multiplicity, as required by \eqref{bd:weak}.
\end{proof}

\subsection{Polynomial paths with no diagonal boundary zeros}\label{bd:s2}

\begin{prop}\label{bd:p2.1}
Let $Q_s$, $0\le s\le1$, be a continuous path of polynomials of
bidegree $(d,d)$, $d\ge1$, satisfying \eqref{bd:weak}. Arbitrarily
close to $Q_s$ in the uniform coefficient norm there is a path
$\widehat Q_s$ satisfying \eqref{bd:strict} for which one can choose
continuous $a_j,b_j\colon[0,1]\to\T$, $1\le j\le d$, such that
\[
 P_s(z,w)=\widehat Q_s(z,w)\prod\limits_{j=1}^d(1-a_j(s)z)(1-b_j(s)w)
\]
can be approximated uniformly in coefficients by paths satisfying
\eqref{bd:strict} and having no zeros on the diagonal circle.
\end{prop}

\begin{proof}
Apply Lemma~\ref{bd:l1.1} with $2d$ small nonzero parameters.
Normalize the phase by $(z,w)\mapsto(\lambda_s z,\lambda_s w)$
with $\lambda_s^{2d}=\overline{\omega_s}$ chosen continuously.
By compactness and the implicit function theorem, \eqref{bd:strict}
is open in the real affine coefficient space of \eqref{bd:phase}.
Thus we may approximate the path there by polynomials in $s$.
Write $p_s$ as in \eqref{bd:e1}. For $d\ge2$ add to $Q_s$
\[
 \frac{a_1}{2}(z^d+w^d)+
 \frac{a_2+\ii a_3}{2}z^{d-1}+\frac{a_2-\ii a_3}{2}zw^d.
\]
For small real $a_j$ this preserves \eqref{bd:phase} and
\eqref{bd:strict}. The new diagonal restriction in \eqref{bd:e1} is
\[
 \mathbf v(u)=(1,\cos u,\sin u),\qquad
 f(s,u)=p_s(u,0)+a\cdot\mathbf v(u),\quad a\in\R^3.
\]
Since $\operatorname{rank}\partial_a(f,f_u)=2$,
$M=\{f=f_u=0\}$ has dimension three and its endpoint slices
have dimension two. By Sard's theorem \cite[Theorem~4.1]{Sard},
the projection $M\to\R^3$ onto $a$ has arbitrarily small regular
values outside the endpoint images. Indeed, the endpoint projections
extended constantly in one extra variable have rank at most two.
At each preimage of such a value,
\[
 0\ne\det\frac{\partial(f,f_u)}{\partial(s,u)}
 =\det\begin{pmatrix} f_s & 0\\ f_{us} & f_{uu}\end{pmatrix}
 =f_s f_{uu}.
\]
The zeros of $(f,f_u)$ are therefore isolated and finite. At each,
$\nabla_a s=-\mathbf v(u)/f_s$. Since $\mathbf v$ has first coordinate
one, distinct angles at the same time give distinct gradients.
Perturbing $a$ off finitely many smooth hypersurfaces separates these
times, and compactness excludes new zeros elsewhere.

For $d=1$ add $a(z+w)/2$, so $f=2\cos u+c(s)+a$.
By \cite[Theorem~4.1]{Sard} choose $a$ small with
$c(s)=\pm2-a\Rightarrow (0<s<1\ \text{and}\ c'(s)\ne0)$.
Denote the perturbed path by $\widehat Q_s$ and its representative
in \eqref{bd:e1} by $\widehat p_s$, so $\widehat p_s(u,0)=f(s,u)$.

At a simple diagonal intersection $u_0$ write the zero set of
$\widehat Q_s$ locally as $v=b(s,u)$ and adjoin the line
\begin{equation}\label{bd:pair}
 \begin{cases}
 z=\exp(\ii u_0),\quad v=-(u-u_0),& b_u>0,\\
 w=\exp(\ii u_0),\quad v=u-u_0,& b_u<0.
 \end{cases}
\end{equation}
By Lemma~\ref{bd:l1.2} both projections have degree one, so the
angle difference has a periodic real lift. Its derivative at a
simple crossing is $2b_u$, and double roots are tangencies. Thus
the crossing counts satisfy $N_+=N_-$ and $N_++N_-\le2d$ by the
trigonometric degree of $f(s,\cdot)$. Pair the remaining lines as
$z=\xi$, $w=\xi$ with $\xi\in\T$ and call them free pairs.

Near a double root at time $s_0$, a translation $U=u-u_*(s)$ gives
\begin{equation}\label{bd:e2}
 b(s,u)=c(s,U)(U^2-\lambda(s)),\quad
 \lambda(s_0)=0,\quad \lambda'(s_0)c(s_0,0)\ne0.
\end{equation}
Indeed, $\partial_v\widehat p_s\ne0$ makes $b$ real analytic, and
at the tangency
\[
 b=b_u=0,\qquad b_s b_{uu}=\frac{f_s f_{uu}}{(\partial_v\widehat p_s)^2}
 \ne0.
\]
Weierstrass preparation \cite[Theorem~6.2.3]{Lebl} gives a unit times
$u^2+A(s)u+B(s)$ with real coefficients by uniqueness. Hence
\[
 u_*=-A/2,\qquad \lambda=A^2/4-B,\qquad
 b_s(s_0,u_*(s_0))=-c(s_0,0)\lambda'(s_0).
\]
Use \eqref{bd:pair} at both roots for $\lambda>0$ and a free pair
at $u_*(s)$ for $\lambda\le0$. The two lines vary continuously and satisfy
\[
 (v-h)^2-U^2=0,\qquad
 h=\operatorname{sgn}(c(s_0,0))\sqrt{\max\limits(\lambda,0)}.
\]
Near each tangency time fix the other free pairs at distinct points
away from diagonal intersections. In each intervening interval their
number is constant. Matching them in cyclic order and interpolating
the lifted angles linearly keeps them distinct and labels them
continuously, allowing crossings with simple intersections.

Let $p_s(u,v)$ now denote the real function in \eqref{bd:e1} for $P_s$,
of degree $2d$. For an integer $m\ge2d$ apply to $P_s$ the operator
\[
 (1-\ep^2\mathcal D^2)^m(1+2\tau(s)\ep\mathcal D)
 (1-\tau(s)\ep\mathcal D)^2.
\]
Choose a continuous $\tau$ with $|\tau|\le1$ supported in disjoint
neighborhoods of the tangency times, with
$\tau=\operatorname{sgn}(c(s_0,0))$ near each $s_0$. The other free
pairs avoid simple intersections on this support. Lemma~\ref{bd:l1.1}
gives \eqref{bd:strict} for $\ep>0$. In the variable $v$ the operator is
\begin{equation}\label{bd:e3}
 1-(m+3\tau^2)\ep^2\partial_v^2
    +2\tau^3\ep^3\partial_v^3+O(\ep^4),
\end{equation}
uniformly on this family of fixed degree.

If diagonal zeros persist as $\ep\downarrow0$, take a subsequence
converging to a zero of $p_s(u,0)$. Locally factor $p_s=FL$, where
$L$ is the product of the colliding linear factors and $F\ne0$ has
bounded $v$-derivatives through order $2m+3$. Evaluate
\eqref{bd:e3} on $FL$ at $v=0$ and divide by $F(s,u,0)$.

If exactly two roots meet, the product is $(v-b_1)(v-b_2)$ with $b_1b_2\le0$
by \eqref{bd:pair} or the two opposite slopes of a free pair.
Since $b_1,b_2\to0$, the result of \eqref{bd:e3} after division is
\[
 b_1b_2-(2+o(1))(m+3\tau^2)\ep^2+O(\ep^3)<0.
\]

If a free pair crosses a simple intersection, then $\tau=0$. Let $x_1,x_2$
be the signed angular displacements from the current simple intersection
and the free pair, respectively. The product is
\[
 (v-b_1)(v-b_2)(v^2-x_2^2),\quad
 b_1b_2\le-c_1 x_1^2,\quad |b_1|+|b_2|\le C_1|x_1|
\]
for some $c_1>0$. With $l=|x_1|+|x_2|$, we have
$\partial_v^jL(0)=O(l^{4-j})$ for $0\le j\le4$,
$L''(0)=2(b_1b_2-x_2^2)$ and $L^{(4)}(0)=24$.
Since $x_2^2-b_1b_2\ge\frac{1}{2}\min\limits(1,c_1)l^2$, the result is
\[
 \begin{aligned}
 &-b_1b_2x_2^2+2m\ep^2\bigl(x_2^2-b_1b_2+O(l^3)\bigr)\\
 &\qquad+24\binom{m}{2}\ep^4(1+O(l))+O(\ep^6)>0.
 \end{aligned}
\]

At a limiting tangency $L=(v-b)((v-h)^2-U^2)$. Set
$\sigma=\operatorname{sgn}(c(s_0,0))$ and $a=|h|$. Since
$L''(0)=-2(b+2h)$ and $L'''(0)=6$, multiplication by $\sigma$
gives, by \eqref{bd:e2} and \eqref{bd:e3},
\[
 \begin{aligned}
 &|c(s,U)|(U^2-\lambda)(U^2-h^2)\\
 &\quad+2(m+3)\ep^2\bigl(|c(s,U)|(U^2-\lambda)+2a+O(a^2+U^2)\bigr)\\
 &\quad+(12+o(1))\ep^3+O(\ep^4).
 \end{aligned}
\]
Here the terms involving derivatives of $F$ in $(FL)''$ are
$O(a^2+U^2)$ since $a^2=\max(\lambda,0)$. For $U^2\le2a^2$ the
first term is nonnegative and the parentheses are at least
$2a-O(a^2)$. For $U^2>2a^2$ use
\[
 |c|(U^2-\lambda)(U^2-h^2)\ge c_2U^4,\qquad
 2\ep^2U^2\le\ep^{1/2}(U^4+\ep^3)
\]
with $c_2>0$. Both cases give a positive value, a contradiction.
Undoing the rotation preserves the diagonal circle.
\end{proof}

\subsection{Density of regular endpoints with prescribed jets}\label{bd:s3}

Set $\Delta(z,w)=z-w$. For $k\ge1$ fix $c_0=x,c_1,\ldots,c_{k-1}$
as in \eqref{eq:jets}. Consider paths on $0\le s\le1$ of the form
\begin{equation}\label{bd:e4}
 t_s=s\tau_s\Delta Q_sh_s,\qquad X_s=\Ph(t_s)+t_s^k R_s.
\end{equation}
The parameters satisfy
\[
 \tau_s\ne0,\quad h_s\in\mathcal A,\quad h_s(0,0)=1,\quad
 \inf\limits_{\overline\D^2}|h_s|>0,\quad R_s\in\mathcal A^2.
\]
The $Q_s$ satisfy \eqref{bd:weak} with fixed bidegree $(d,d)$,
$d\ge0$, and the $X_s$ have a uniform margin. All parameters are
continuous in $s$, using the coefficient topology for $Q_s$.

For bidisc data let $\X_k$ denote the endpoints $(t,R)=(t_1,R_1)$ of \eqref{bd:e4}.
For a fixed $c_k$, let $\Y_k$ consist of the endpoints of paths with
\begin{equation}\label{bd:e5}
 R_s(0,0)=c_k\qquad\text{for every }0\le s\le1.
\end{equation}
A path is regular when $Q_s$ satisfies \eqref{bd:strict} and
$Q_s(\zeta,\zeta)\ne0$ on $[0,1]\times\T$. The corresponding
endpoint classes are $\X_k^\circ$ and $\Y_k^\circ$.

For $C>0$ and $\Ps$ as in \eqref{eq:jets}, consider the equations
for $G\in H^\infty(\D^2)^2$ and $J\in\mathcal O(\D^2)$
\begin{equation}\label{bd:e6}
 XG=1,\qquad \norm{G}_\infty\le C,\qquad
 G_2-\Ps(t)=t^kJ,\qquad X=X_{s=1}.
\end{equation}
At order zero let $\X_0=\Y_0=\Y_0^\circ$ consist of rows
$X=R\in\mathcal A^2$ with a strict margin and $X(0,0)=x$.
Then $\Phi_{<0}=\Psi_{<0}=0$, $t^0=1$ and $J=G_2$.
For $Y\in\Y_k$, write $K(Y)$ for the set of values $J(0,0)$
in \eqref{bd:e6}, where $Y=(t,R)$ if $k\ge1$ and $Y=R$ if $k=0$.

\begin{prop}\label{bd:l3.1}
The substitution $R_s=c_k+t_s\widetilde R_s$ maps data of order
$k+1$ into $\Y_k$, preserving regularity.
The sets $K(Y)$ are compact and convex. If data converge
locally uniformly to data of the same order, solvability of \eqref{bd:e6}
passes to the limit, also with the constraint $J(0,0)=D$.
\end{prop}
\begin{proof}
Since
\[
 \Phi_{<k+1}(t_s)+t_s^{k+1}\widetilde R_s
 =\Ph(t_s)+t_s^k(c_k+t_s\widetilde R_s),\qquad t_s(0,0)=0,
\]
the substitution preserves $X_s,Q_s$ and gives \eqref{bd:e5}.
For convergent data, Lemma~\ref{lem:quotient} yields a subsequence with
\[
 \begin{gathered}
 G_n\to G,\qquad XG=1,\qquad \norm G_\infty\le C,\\
 J_n=\frac{G_{n,2}-\Ps(t_n)}{t_n^k}
 \longrightarrow\frac{G_2-\Ps(t)}{t^k}=J
 \end{gathered}
\]
locally uniformly, since $t^k\not\equiv0$. Thus $J_n(0,0)\to J(0,0)$,
which also gives compactness for fixed data. Convexity follows from
\eqref{bd:e6}.
\end{proof}

\begin{lemma}\label{bd:l4.1}
Assume that $Q_s$ in \eqref{bd:e4} satisfies \eqref{bd:strict}. Write
$T_s=\tau_s\Delta Q_sh_s$, so $t_s=sT_s$. With $P=(z,w)$ consider two
closed families of faces
\[
 \begin{aligned}
 F_z&=\{(s,P):z\in E_z(s),\ |w|\le1\},\\
 F_w&=\{(s,P):|z|\le1,\ w\in E_w(s)\}.
 \end{aligned}
\]
Assume one of the following conditions.
\begin{enumerate}
\item\label{bd:l4.1:i} Each $E_j(s)$ is the set of values of finitely
many continuous maps $[0,1]\to\T$ at $s$.
\item\label{bd:l4.1:ii} $E_z(s)=E_w(s)=\T$ and
$Q_s(\zeta,\zeta)\ne0$ for $(s,\zeta)\in[0,1]\times\T$.
\end{enumerate}
Put $\Gamma_E=\{(s,P)\in F_z\cup F_w:T_s(P)=0\}$. All such roots are on
$\T^2$ by Lemma~\ref{bd:l1.2}. Write
\[
 V_{s,r}(P)=\Ph(rt_s(P))+(rt_s(P))^kR_s(P),\qquad 0\le r\le1.
\]
There are continuous rows $C_j(s,P,r)$ on $F_j\times[0,1]$, $j=z,w$,
holomorphic in the free disc variable, polynomial in $r$ and zero
for $r=1$ or $(s,P)\in\Gamma_E$. Suppressing $s,P$ in $C_j$, the rows
\begin{equation}\label{bd:e7}
 V_{s,r}+(rt_s)^k C_j(r)\qquad\text{on }F_j,
\end{equation}
\begin{equation}\label{bd:e8}
 V_{s,uv}+(uvt_s)^k\bigl(C_z(uv)+C_w(v)-C_z(v)\bigr)
 \qquad\text{on }F_z\cap F_w
\end{equation}
have a uniform margin for $0\le u,v,r\le1$. Put
\begin{equation}\label{bd:cross}
 C_\times(s,P,u,v)=C_z(s,P,uv)-C_z(s,P,u)-C_z(s,P,v).
\end{equation}
The three rows $C_z(u),C_w(v),C_\times(u,v)$ admit uniform
coefficientwise approximations by Laurent polynomials in the circle
variables and polynomials in the disc variables, continuously in $s$.
These preserve \eqref{bd:cross}, the factors $1-u$, $1-v$ and
$(1-u)(1-v)$, respectively, and the margins in \eqref{bd:e7}--\eqref{bd:e8}.
\end{lemma}

\begin{proof}
Let $h(r)=X_s(rP)-V_{s,r}(P)$. Then $h(0)=h(1)=0$ and $h=0$
at $s=0$. Choose a continuous $0\le\chi(s)\le1$ vanishing near zero
and equal to one outside a slightly larger neighborhood.
For integers $a,b\ge0$ and $n>a+b$ set
\begin{equation}\label{eq:bernstein}
 \mathcal P_n^{a,b}h(r)=\sum\limits_{j=a}^{n-b}
 h\left(\frac{j}{n}\right)\binom{n}{j}r^j(1-r)^{n-j}.
\end{equation}
By Bernstein's theorem \cite{Bernstein} and contractivity,
$\mathcal P_n^{0,0}h\to h$ uniformly on this compact family. Since
$h(0)=h(1)=0$, joint continuity gives
\[
 \norm{\mathcal P_n^{k,1}h-\mathcal P_n^{0,0}h}_\infty
 \le\sum_{j=0}^{k-1}|h(j/n)|\longrightarrow0
\]
uniformly. Put
\[
 S_0=\chi(s)\frac{\mathcal P_n^{k,1}h(r)}{r^k},\qquad
 H=V_{s,r}+r^k S_0.
\]
Then $S_0$ is polynomial in $r$, $S_0(1)=0$, and
\[
 \norm{H-X_s(rP)}_\infty
 \le\norm{\mathcal P_n^{k,1}h-h}_\infty+\norm{(1-\chi)h}_\infty.
\]
Shrinking $\supp(1-\chi)$ and then taking $n$ large gives $H$
a uniform margin.

On $K=\Gamma_E\times[0,1]^2$ with coordinates $(s,P,r,b)$ choose a
continuous row $B$ satisfying
\[
 B|_{b=1}=S_0,\qquad B=0\ \text{for } r=1\ \text{or small }s,\qquad
 Y=x+r^k b B\in U.
\]
In case \textup{(\ref{bd:l4.1:i})}, the projection
$(s,P,r,b)\mapsto(s,r,b)$ is closed with finite fibers by compactness
and Lemma~\ref{bd:l1.2}. Hence $\dim K\le\dim[0,1]^3=3$ by
\cite[Theorems~1.7.7 and~1.12.4, Corollary~1.8.3]{Engelking}.
Choose $s_0>0$ with $S_0=0$ for $s\le s_0$. Put
\[
 W=x+r^kbS_0,\qquad d=r^kb(1-b)(1-r)\max\limits\{s-s_0,0\}.
\]
On $\{d=0\}$ either $W=x$ or $W=H$ since $V_{s,r}=x$ on
$\Gamma_E$. Apply Lemma~\ref{lem:shell} to get $W+dA\in U$.
Hence $B=S_0+(1-b)(1-r)\max\limits\{s-s_0,0\}A$ gives $Y=W+dA$.

In case \textup{(\ref{bd:l4.1:ii})}, label the roots at $w=1$
continuously in $s$. By Lemma~\ref{bd:l1.2}, each returns after
one turn in $w$, giving disjoint graphs $P_j(s,\zeta)$ over
$[0,1]\times\T$, including the diagonal. Set
\[
 B(s,P_j(s,\zeta),r,b)=\frac{S_0(bs,P_j(bs,\zeta),r)}{b}.
\]
For small $b$ the numerator vanishes. Extending by zero at $b=0$,
we obtain $Y=H(bs,P_j(bs,\zeta),r)$ on each graph.

On $F_z$ write
$(z-w)Q_s(z,w)=\sum\limits_{h=0}^m a_h(s,z)w^h$,
$m=1+\deg_z Q_s$. By Lemma~\ref{bd:l1.2} all roots in $w$ are
unimodular and $a_0a_m\ne0$. On $K$ over $F_z$,
\[
 \bar w=-\frac{1}{a_0(s,z)}\sum\limits_{h=1}^m a_h(s,z)w^{h-1}.
\]
Thus the algebra of polynomials in $w,r,b$ with continuous
coefficients in $(s,z)$ is self-adjoint and separates points.
For $\epsilon>0$, Stone--Weierstrass gives $D_z$ in this algebra
with $\norm{D_z-(B-S_0)}_\infty<\epsilon/8$ on this set.
Choose a continuous $0\le\psi(s)\le1$ equal to zero near zero
and one where $B$ or $S_0$ may be nonzero. Put
\[
 S_z=S_0+\psi(s)\bigl(D_z(r,b)-D_z(r,1)-D_z(1,b)+D_z(1,1)\bigr).
\]
Since $B-S_0$ vanishes at $r=1$ and $b=1$, we obtain
\[
 S_z(r,1)=S_0,\qquad S_z(1,b)=0,\qquad
 |S_z-B|\le\frac{\epsilon}{2}\quad\text{on }K\text{ over }F_z.
\]
Interchanging $z,w$ gives $S_w$ with the same estimates.

Let $w_1,\ldots,w_m$ denote the roots in $w$ with multiplicities.
Set $\sigma_n=1-\exp(-n^2)$, $r_n(\xi)=\frac{1-\xi}{1-\sigma_n\xi}$,
and use principal powers continuous at zero. On $F_z$ put
\[
 \begin{aligned}
 p_z&=\prod\limits_{l=1}^m
 r_n(\overline{w_l}w)^k(1-\overline{w_l}w)^{\frac{1}{n}},\\
 C_z(s,P,r)&=\frac{p_z}{t_s^k}S_z(s,P,r,p_z).
 \end{aligned}
\]
Set $C_z=0$ for small $s$. Since
$T_s=\tau_s h_s a_0\prod\limits_{l=1}^m(1-\overline{w_l}w)$,
for $s>0$ we have the continuous extension
\[
 \frac{p_z}{t_s^k}=\frac{1}{(s\tau_s h_s a_0)^k}
 \prod\limits_{l=1}^m
 \frac{(1-\overline{w_l}w)^{\frac{1}{n}}}
 {(1-\sigma_n\overline{w_l}w)^k},
\]
so $C_z$ vanishes at the roots. The product is continuous by
Rouch\'e's theorem on disjoint circles around the distinct limiting
roots. Interchange $z,w$ to define $p_w,C_w$.

For each integer $a\ge1$ and $\theta\in\{1,\sigma_n\}$,
\begin{equation}\label{bd:cutfactor}
 \sup\limits_{|\xi|\le1}
 \left|r_n(\xi)^a(1-\theta\xi)^{\frac{1}{n}}-|1-\xi|^{\frac{1}{n}}\right|\to0.
\end{equation}
Indeed, $\norm{r_n}_{\overline\D}\le 2/(1+\sigma_n)$ by the maximum
principle. With $d_n=\e^{-n^2/2}$,
\[
 \begin{aligned}
 |1-\xi|\le d_n&\ \Longrightarrow\
 |1-\theta\xi|^{1/n}\le 2^{1/n}\e^{-n/2},\\
 |1-\xi|>d_n&\ \Longrightarrow\
 \left|\frac{1-\theta\xi}{1-\xi}-1\right|\le d_n.
 \end{aligned}
\]
In the second case $r_n=1+o(1)$ and the argument of the principal
power is bounded by $\pi/(2n)$. This proves \eqref{bd:cutfactor}.
By Lemma~\ref{bd:l1.2},
\[
 |T_s|\asymp\prod\limits_{l=1}^m|1-\overline{w_l}w|,\qquad
 p_j=|T_s|^{\frac{1}{n}}+o(1)\quad\text{uniformly on }F_j
\]
with the product shown for $j=z$. Thus $p_z-p_w=o(1)$ on the overlap.
Along a convergent sequence on $F_j$, pass to a subsequence with
$p_j\to b\in[0,1]$. At a limit off $\Gamma_E$ one has $b=1$.
Hence, with $s,P,r$ denoting limiting parameters, put
\[
 A(r)=\begin{cases}
 S_0(s,P,r),&(s,P)\notin\Gamma_E,\\
 b B(s,P,r,b),&(s,P)\in\Gamma_E.
 \end{cases}
\]
On each face $t_s^kC_j(r)\to bS_j(r,b)$ with
$|bS_j(r,b)-A(r)|\le\epsilon$. In \eqref{bd:e8} the two $A(v)$
terms cancel. Hence the limiting errors relative to $H$ or $Y$ in
\eqref{bd:e7} and \eqref{bd:e8} are at most $\epsilon$ and $3\epsilon$,
respectively. Take $4\epsilon$ below the common margin of $H,Y$
and then fix $n$ large.

Since $C_z(1)=0$, $(1-u)(1-v)\mid C_\times$ by \eqref{bd:cross}.
For the coefficients of $C_z(r)/(1-r)$, dilate and truncate the
Taylor series in $w$, then apply Stone--Weierstrass in $(s,z)$ on
$\{(s,z):z\in E_z(s)\}$. Restore $1-r$, repeat for $C_w$, and use
\eqref{bd:cross}. Fixed degrees in $u,v$ give uniform convergence
on bounded parameter sets, including over $\Gamma_E$.
\end{proof}

\begin{lemma}\label{bd:laurent}
Use $E_z,E_w,F_z,F_w$ as in Lemma~\ref{bd:l4.1}, with $s$ in a
compact metric space and spatial variables $Z,W$. In
$C=C_z(u)+C_w(v)+C_\times(u,v)$ let the summands be polynomials
in $u,v$ divisible by $1-u$, $1-v$ and $(1-u)(1-v)$, respectively.
Their coefficients are Laurent polynomials in $Z,W$ of bounded
degree depending continuously on $s$. Negative powers occur only
in $Z$ for $C_z$ and only in $W$ for $C_w$. Let $h$ bound their
orders in all three summands.
Let $A_n,B_n\in\mathcal A$ depend continuously on $s$ and be uniformly
bounded. Suppose that $A_n\to1$ locally uniformly off $F_z$ and
$B_n\to1$ locally uniformly off $F_w$ in the compact parameter space
times $\overline\D^2$. Put
\begin{equation}\label{bd:e28}
 \begin{aligned}
 A_n^\flat&=A_n-\sum\limits_{j=0}^h Z^j[Z^j](A_n-1),\\
 B_n^\flat&=B_n-\sum\limits_{j=0}^h W^j[W^j](B_n-1).
 \end{aligned}
\end{equation}
Then $\norm{A_n^\flat-A_n}_\infty+\norm{B_n^\flat-B_n}_\infty\to0$
uniformly in $s$. The row $C(A_n^\flat,B_n^\flat)$ belongs to
$\mathcal A^2$, vanishes at the origin and tends locally uniformly to
zero on $\D^2$. If $s,Z,W,A_n,B_n$ converge, the limit of the row
is the sum, at the limiting arguments, of the corrections whose
faces contain the limit point. The face for $C_\times$ is $F_z\cap F_w$.
\end{lemma}

\begin{proof}
Cauchy's coefficient formula gives,
for $0\le j\le h$,
\[
 \norm{[Z^j](A_n-1)}_\infty
 \le 2^j\sup\limits_{|Z|=1/2,\ |W|\le1}|A_n-1|\longrightarrow0
\]
uniformly in $s$, and similarly for $B_n$. This gives norm
convergence in \eqref{bd:e28}. Since $Z^{h+1}\mid1-A_n^\flat$,
$(1-A_n^\flat)/Z^j\in Z\mathcal A$ for $0\le j\le h$. By the maximum
principle, for $0<\rho\le1$,
\[
 \sup\limits_{|Z|\le\rho,\ |W|\le1}
 \left|\frac{1-A_n^\flat}{Z^j}\right|
 \le \rho^{-j}\sup\limits_{|Z|=\rho,\ |W|\le1}|1-A_n^\flat|.
\]
The bound is $O(1)$ for $\rho=1$ and $o(1)$ for $\rho<1$.
At $|Z|=1$ off $F_z$ the numerator tends to zero. The same holds
for $W,B_n^\flat,F_w$. The factors $1-u$, $1-v$ and $(1-u)(1-v)$
therefore cancel all negative powers, giving zero at the origin
and convergence to zero off each respective face.
\end{proof}

\begin{theorem}\label{bd:t2}
Every datum in $\X_k$ is a locally uniform limit of data in $\X_k^\circ$,
and the same holds for $\Y_k$ and $\Y_k^\circ$, $k\ge1$.
\end{theorem}

\begin{proof}
For $Q_s=1$ the path is regular. For $d>0$ replace $Q_s$ by
$\widehat Q_s$ from Proposition~\ref{bd:p2.1}, retaining $\tau_s,h_s,R_s$.
A small perturbation preserves the uniform margin. Write $t_s$ for the
perturbed parameter. Use Lemma~\ref{bd:l4.1}\textup{(\ref{bd:l4.1:i})} with the
points $\overline{a_j(s)}$ and $\overline{b_j(s)}$ from Proposition~\ref{bd:p2.1}.
Fix Laurent polynomial approximations in Lemma~\ref{bd:l4.1} with
the stated margins, and let $C$ be the sum of the three corrections.
Set $\sigma_n=1-\exp(-n^2)$ and
\[
 U_n(s,z)=\prod\limits_{j=1}^d
    \frac{1-a_j(s)z}{(1-\sigma_na_j(s)z)^{1-1/n}},\qquad
 W_n(s,w)=\prod\limits_{j=1}^d
    \frac{1-b_j(s)w}{(1-\sigma_nb_j(s)w)^{1-1/n}}.
\]
By \eqref{bd:cutfactor} with $a=1$, $\theta=\sigma_n$, each product
has distance from $[0,1]$ tending uniformly to zero and converges
locally uniformly to one off the corresponding selected faces. Put
\[
 t_s^*=t_s U_n W_n,\qquad
 R_s^*=R_s+C(s,z,w,U_n^\flat,W_n^\flat).
\]
By Lemma~\ref{bd:laurent}, $R_s^*\in\mathcal A^2$,
$R_s^*(0,0)=R_s(0,0)$ and $(t_s^*,R_s^*)\to(t_s,R_s)$ locally
uniformly on $\D^2$. Along any subsequence with
$(s,z,w,U_n,W_n)\to(s_0,z_0,w_0,u,v)$, set $p=(s_0,z_0,w_0)$.
By Lemma~\ref{bd:laurent} and \eqref{bd:cross}, at $p$ we have
\[
 R_s^*-R_s\longrightarrow
 \begin{cases}
 0, &p\notin F_z\cup F_w,\\
 C_z(u), &p\in F_z\setminus F_w,\\
 C_w(v), &p\in F_w\setminus F_z,\\
 C_z(uv)+C_w(v)-C_z(v), &p\in F_z\cap F_w.
 \end{cases}
\]
Since $u,v\in[0,1]$, $u=1$ off $F_z$ and $v=1$ off $F_w$,
each limiting row is $X_{s_0}(z_0,w_0)$ or one of
\eqref{bd:e7}--\eqref{bd:e8}. Compactness gives a uniform margin for large $n$.

Fix such an $n$. Since
\[
 t_s^*=s\tau_s\Delta P_s h_s
 \prod\limits_{j=1}^d(1-\sigma_na_j(s)z)^{\frac{1}{n}-1}
                  (1-\sigma_nb_j(s)w)^{\frac{1}{n}-1},
\]
replace $P_s$ by a regular approximation from Proposition~\ref{bd:p2.1},
keeping $R_s^*$ fixed. The fixed fractional powers are nonvanishing,
so a close approximation preserves the margin and \eqref{bd:e5}
when imposed. For $l\ge2$ choose the first perturbation, $n$ and
the last perturbation successively with errors below $1/l$ in
$(t_s,R_s)$ on $(1-1/l)\overline\D^2$, uniformly in $s$.
\end{proof}

\section{Boundary interpolation on the bidisc}\label{bd:insertion}

\begin{remark}\label{bd:geometry}
For regular data $(t,\widetilde R)$ of order $k+1$, $k\ge0$, put
\[
 R=c_k+t\widetilde R,\quad X=\Ph(t)+t^kR,\quad
 M=\{t=0\}\cap\D^2,\quad\Gamma=\{t=0\}\cap\T^2.
\]
By Lemma~\ref{bd:l1.2},
\begin{equation}\label{bd:monic}
 t=qP,\qquad P(z,w)=\prod\limits_{i=1}^b(z-y_i(w)),\qquad b=1+\deg_z Q_1,
\end{equation}
where $A(w)=[z^{b-1}]Q_1$, $q=\tau_1h_1A$ is invertible in $\mathcal A$,
and $P=(z-w)Q_1/A$ has coefficients holomorphic near $\overline\D$.
The disjoint graphs of Lemma~\ref{bd:l1.2} label the simple roots
$y_i$ holomorphically on an annulus about $\T$, with
$y_i|_\T$ orientation-preserving diffeomorphisms.

Let $\Sigma$ be the normalization of $\{P=0\}$ in the closed bidisc. The discriminant
locus is finite and disjoint from $\T$. At each discriminant point
$w_0$, a cycle of length $m$ extends in the chart $w=w_0+\zeta^m$
\cite[Theorems~5.10 and~8.4]{Forster}, as $y$ is bounded.
Thus $\Sigma$ is a finite union of compact bordered Riemann surfaces
with finite proper projections $y,w$ on their interiors.
\end{remark}

Parametrize each component of $\Gamma$ and its annular neighborhood by
$a(\zeta)=(\zeta,b_a(\zeta))$, $b_a=y_i^{-1}$. For $N\ge1$ set
\begin{equation}\label{bd:e13}
 \begin{gathered}
 \mathcal W=\{(A,V)\in\C^2:|A|\exp(2|\Rea V|)<1\},\qquad L=2N+1,\\
 \zeta^L=A\ne0,\qquad \eta=\frac{\zeta}{|\zeta|},\qquad
 Z_\zeta(V)=\bigl(\zeta\exp(\frac{V}{N}),b_a(\zeta\exp(-\frac{V}{N}))\bigr).
 \end{gathered}
\end{equation}
On compact subsets of $\mathcal W\cap\{A\ne0\}$, for large $N$,
\[
 \max_\pm|\zeta\e^{\pm V/N}|^L
 =|A|\e^{(2+1/N)|\Rea V|}<1
 \quad\Longrightarrow\quad Z_\zeta(V)\in\D^2.
\]

\begin{theorem}\label{bd:t3}
With the notation of Remark~\ref{bd:geometry} and \eqref{bd:e13},
partition each circle of $\Gamma$ into finitely many arcs. Assign to
each open arc a test $(t_i',R_i')\in\Y_k^\circ$ if $k\ge1$, or
$R_i'\in\Y_0$ if $k=0$. For $k\ge1$, $a\in\Gamma$, put
$\partial_z t(a)=q(a)\partial_z P(a)$ by \eqref{bd:monic} and
\[
 \alpha(a)=\frac{\partial_z t(a)}{|\partial_z t(a)|},\qquad
 \beta_i(a)=\alpha(a)\frac{|\tau_{i,1}'|}{\tau_{i,1}'}.
\]
Here $\tau_{i,1}'$ is the final coefficient of the $i$th test in
\eqref{bd:e4}. Put $\beta_i=1$ if $k=0$.

For some sequence of integers $N\to\infty$ there are data
$(t_N,R_N)\in\Y_k$ if $k\ge1$, or $R_N\in\Y_0$ if $k=0$, such that
\begin{enumerate}
\item\label{bd:t3:i} Locally uniformly on $\D^2$,
$R_N\to R$ and, if $k\ge1$, $t_N\to t$ with $t\mid t_N$.
\item\label{bd:t3:ii} Put $Z=A\exp(2V)$ and $W=A\exp(-2V)$.
On compact subsets of $\mathcal W\cap\{A\ne0\}$, uniformly for roots
with $a(\eta)$ in a compact subarc of the $i$th open arc,
\begin{equation}\label{bd:e14}
 (t_N,R_N)(Z_\zeta(V))=
 (t_i',R_i')\bigl(\beta_i(a(\eta))Z,\beta_i(a(\eta))W\bigr)+o(1).
\end{equation}
At order zero retain only the equality for the remainders.
\item\label{bd:t3:iii} For $k\ge1$ there are $0<c<\e^{-3}$ and $B<\infty$ such
that for all roots with $|A|=c$ and all sufficiently large $N$,
\begin{equation}\label{bd:e15}
 \left|\left.\partial_V t_N(Z_\zeta(V))\right|_{V=0}\right|\ge\frac{1}{B},
 \qquad \sup\limits_{|V|\le1}|t_N(Z_\zeta(V))|\le B.
\end{equation}
\end{enumerate}
\end{theorem}

\subsection{Boundary families of fixed bidegree and phase}\label{bd:s9}
For $k\ge1$ write each regular test path in \eqref{bd:e4}--\eqref{bd:e5} as
\begin{equation}\label{bd:e19}
 \begin{gathered}
 t_s=s\tau_s(Z-W)Q_s(Z,W)\exp H_s(Z,W),\\
 X_s=\Ph(t_s)+t_s^k R_s,\qquad R_s(0,0)=c_k.
 \end{gathered}
\end{equation}
Let $Q_s$ have bidegree $(d,d)$ and phase $\omega_s$ ($\omega_s=1$ for $d=0$).
Contractibility of $[0,1]\times\overline\D^2$ and $h_s(0,0)=1$
give a continuous logarithm $H_s=\log h_s$, $H_s(0,0)=0$
\cite[Theorem~4.17]{Forster}, holomorphic locally in the bidisc.
For $a\in\Gamma$ and $\alpha=\alpha(a)$ from Theorem~\ref{bd:t3} put
\begin{equation}\label{bd:e20}
 \beta_s\triangleq\alpha\frac{|\tau_s|}{\tau_s}.
\end{equation}
For $R\in\mathcal A^2$ consider corrections of the form
\begin{equation}\label{bd:e21}
 \mathcal R(u,v)\triangleq R+C_Z(u)+C_W(v)+C_\times(u,v).
\end{equation}
Here $C_Z,C_W,C_\times$ are continuous on $\T\times\overline\D$,
$\overline\D\times\T$ and $\T^2$, respectively, holomorphic in each
free disc variable, and polynomial in $u,v$ with
\[
 C_Z(1)=C_W(1)=0,\qquad C_\times(1,v)=C_\times(u,1)=0.
\]
For $(Z,W)\in\overline\D^2$ evaluate \eqref{bd:e21} under the conditions
\begin{equation}\label{bd:e22}
 0\le u,v\le1,\qquad
 |Z|<1\ \Longrightarrow\ u=1,\qquad
 |W|<1\ \Longrightarrow\ v=1.
\end{equation}
Extend each correction by zero off its face in \eqref{bd:e22}.

\begin{prop}\label{bd:p9.1}
For the partition and tests in Theorem~\ref{bd:t3} there exist
a degree $D$ and a sequence of continuous families on
$(a,s)\in\Gamma\times[0,1]$ of the form
\begin{equation}\label{bd:e24}
 \begin{aligned}
 \widetilde t&=s\alpha\lambda(Z-W)Q(Z,W)\exp H(Z,W),\\
 \widetilde{\mathcal R}(u,v)&=\widetilde R+\widetilde C_Z(u)
     +\widetilde C_W(v)+\widetilde C_\times(u,v),
 \end{aligned}
\end{equation}
with the following properties.
\begin{enumerate}
\item\label{bd:p9.1:i} We have $0<\lambda_-\le\lambda\le\lambda_+<\infty$
uniformly, $H(0,0)=0$ and $\widetilde R(0,0)=c_k$.
The polynomial $Q$ deforms continuously in all parameters, through
polynomials of bidegree $(D,D)$ and phase one satisfying
\eqref{bd:strict}, to
\[
 P_{e_0,D}\triangleq 1+(ZW)^D-(1+e_0)(Z^D+W^D),\qquad e_0=1.
\]
\item\label{bd:p9.1:ii} The corrections have the properties specified in
\eqref{bd:e21}. On all of \eqref{bd:e22} the rows
\[
 \Ph(uv\widetilde t)+(uv\widetilde t)^k\widetilde{\mathcal R}(u,v)
\]
have a uniform margin, and $Q\exp H$ is uniformly bounded on
$\overline\D^2$.
\item\label{bd:p9.1:iii} Uniformly for $a$ in a compact subarc of each
assigned open arc and locally uniformly in $\D^2$,
\[
 (\widetilde t,\widetilde R)|_{s=1}
 \longrightarrow(t_1,R_1)(\beta_1 Z,\beta_1 W),
\]
where the limit uses the assigned path and \eqref{bd:e20}.
\end{enumerate}
\end{prop}

\begin{proof}
For each path in \eqref{bd:e19}, Lemma~\ref{bd:l4.1}\textup{(\ref{bd:l4.1:ii})} and \eqref{bd:cross}
give Laurent polynomial corrections for which the rows
\begin{equation}\label{bd:e23}
 \Ph(uvt_s)+(uvt_s)^k\mathcal R_s(u,v)
\end{equation}
have a uniform margin throughout \eqref{bd:e22}.
For $q$ tests of degrees $d_i$, set $D=1+\max_{1\le i\le q}d_i$.
On each path choose $\omega_s^{-1/2}$ continuously and put
\[
 a_1=\omega_s^{-\frac12}\beta_s^{-d},\qquad
 a_j=1\quad(2\le j\le D-d).
\]
Define
\begin{equation}\label{bd:e25}
 Q^{(0)}\triangleq Q_s(\beta_s Z,\beta_s W)
    \prod\limits_{j=1}^{D-d}(1-a_jZ)(1-a_jW).
\end{equation}
It satisfies \eqref{bd:weak} and has phase
$\omega_s\beta_s^{2d}\prod\limits_{j=1}^{D-d}a_j^2=1$.
Set $b_n=1-\e^{-n^2}$ and $\gamma_n=1/n$. With logarithms normalized at zero, put
\begin{equation}\label{bd:e26}
 \begin{aligned}
 U_n(\xi)=V_n(\xi)
 &=\prod\limits_{j=1}^{D-d}
        \frac{1-a_j\xi}{(1-b_na_j\xi)^{1-\gamma_n}},\\
 H&=H_s(\beta_s Z,\beta_s W)\\
 &\quad -(1-\gamma_n)\sum\limits_{j=1}^{D-d}
      \bigl(\log(1-b_na_j Z)+\log(1-b_na_j W)\bigr).
 \end{aligned}
\end{equation}
For $\lambda=|\tau_s|$, $Q=Q^{(0)}$, \eqref{bd:e24} and
\eqref{bd:cutfactor} with $a=1$, $\theta=b_n$ give
\[
 \begin{gathered}
 \widetilde t=t_s(\beta_s Z,\beta_s W)U_n(Z)V_n(W),\\
 \sup_{|\xi|\le1}\dist(U_n(\xi),[0,1])\to0,\qquad
 U_n\to1\ \text{locally uniformly in }\D.
 \end{gathered}
\]

Rotate the corrections $C$ of \eqref{bd:e23} by
$(Z,W)\mapsto(\beta_s Z,\beta_s W)$. In Lemma~\ref{bd:laurent} take
$(A_n,B_n)=(U_n,V_n)$, $E_z=E_w=\T$ and parameters $(a,s)$.
Put $J(u,v)=C(uA_n^\flat,vB_n^\flat)$ and
\begin{equation}\label{bd:e29}
 \begin{aligned}
 \widetilde R&=R_s(\beta_s Z,\beta_s W)+J(1,1),\\
 \widetilde C_Z(u)&=J(u,1)-J(1,1),\\
 \widetilde C_W(v)&=J(1,v)-J(1,1),\\
 \widetilde C_\times(u,v)&=J(u,v)-J(u,1)-J(1,v)+J(1,1).
 \end{aligned}
\end{equation}
At $u=1$ or $v=1$, Lemma~\ref{bd:laurent} cancels each corresponding
pole of order $j$ in $J$. Indeed,
\[
 \frac{1-A_n^\flat}{Z^j}=O(Z),\qquad
 \frac{1-B_n^\flat}{W^j}=O(W)
\]
uniformly, with locally uniform limit zero in the respective disc.
Thus \eqref{bd:e29} satisfies \eqref{bd:e21} with uniformly
bounded coefficients, $J(1,1)(0,0)=0$ and $J(1,1)\to0$ locally uniformly.

Along any convergent sequence in \eqref{bd:e22}, pass to a subsequence with
\[
 (uU_n,vV_n)=(uA_n^\flat,vB_n^\flat)+o(1)\to(u',v')\in[0,1]^2.
\]
At an interior limit of $Z$ we have $u=1$ eventually, $u'=1$,
and the terms containing $1-A_n^\flat$ vanish by Lemma~\ref{bd:laurent}.
Likewise for $W$. By continuity on the remaining faces, each limiting
row is \eqref{bd:e23} at the rotated point with $(u',v')$, giving
a uniform margin.

For the operator in \eqref{bd:e1} and an integer $m\ge D$ put
\[
 \mathcal L_t=1-t^2\mathcal D^2=(1-t\mathcal D)(1+t\mathcal D),
 \qquad Q=\mathcal L_{\ep_n}^m Q^{(0)}.
\]
Lemma~\ref{bd:l1.1} gives \eqref{bd:strict} and phase one for
$\ep_n>0$. Write $H_b$ for \eqref{bd:e26} with $b_n$ replaced by $b$.
By compactness choose $0<\ep_n\le1$ so that
\[
 \sup\limits_{0\le b\le b_n}
 \norm{(Q-Q^{(0)})\exp H_b}_\infty\le\frac{1}{n}.
\]
For $|\xi|\le1$, $0\le b\le b_n$,
\[
 |1-\xi|\le2|1-b\xi|
 \ \Longrightarrow\
 \frac{|1-\xi|}{|1-b\xi|^{1-\gamma_n}}\le2^{1+\gamma_n}.
\]
Thus \eqref{bd:e26} bounds $Q\exp H_b$ uniformly, and the perturbation
preserves the margin and \textup{(\ref{bd:p9.1:iii})} for large $n$.

Write $q_{d0}(s)=[Z^d]Q_s(Z,0)$, including $q_{00}(s)=1$ if $d=0$.
By \eqref{bd:e25},
\begin{equation}\label{bd:extreme}
 [Z^D]Q^{(0)}(Z,0)
 =(-1)^{D-d}\omega_s^{-\frac{1}{2}}q_{d0}(s)
 =R_0\e^{\ii\theta_s},
\end{equation}
where $\inf R_0>0$ by \eqref{bd:phase} and compactness. Choose
$\theta_s$ continuously, independently of $\alpha,n$.
For $\ep_n\le t\le1$, Lemma~\ref{bd:l1.1} gives \eqref{bd:strict}
for $\mathcal L_t^m Q^{(0)}$. Since
$\mathcal L_t^m(Z^aW^b)=(1+t^2(a-b)^2)^mZ^aW^b$, in \eqref{bd:e1}
with $R_m=(1+D^2)^mR_0$ from \eqref{bd:extreme},
\[
 \begin{aligned}
 R_m^{-1}\e^{-\ii Du}(\mathcal L_1^m Q^{(0)})(Z,W)
 &=2\cos(Dv+\theta_s)+E(u,v),\\
 \norm E_{C^1}&\le
 C_D\left(\frac{1+(D-1)^2}{1+D^2}\right)^m.
 \end{aligned}
\]
Indeed $|a-b|=D$ only at $(D,0),(0,D)$, and $Q^{(0)}$ has uniformly
bounded coefficients. Fix $m$ with $R_m\ge2$ and error bound below
$1/2$. The bound persists when all terms of $E$ except those from
$1+(ZW)^D$ are scaled linearly to zero. Alternating signs at
$Dv+\theta_s=j\pi$ give $2D$ roots per period, each satisfying
$|\cos(Dv+\theta_s)|\le1/4$ and
\[
 |\partial_v(2\cos(Dv+\theta_s)+E)|
 \ge\frac{\sqrt{15}}{2}D-\frac{1}{2}>\frac{1}{2}\ge|\partial_u E|.
\]
This proves \eqref{bd:strict} along the segment.
For the remaining expression $2\cos(Du)+2R_m\cos(Dv+\theta_s)$
interpolate $(R_m,\theta_s)$ linearly to $(2,\pi)$. At each intermediate
$(R',\theta')$ the same sign test applies, and at the roots
\[
 |v'(u)|^2=\frac{\sin^2(Du)}{(R')^2-\cos^2(Du)}<1
 \qquad(R'>1).
\]
The endpoint is $P_{1,D}$, with all coefficient bounds independent of $n$.

In \eqref{bd:e24} reparametrize $s\mapsto cs$ for $1\ge c\ge\kappa_0>0$.
Then $\lambda\mapsto c\lambda(a,cs)$ and the margin persists.
At $c=\kappa_0$ interpolate $\widetilde R$ to $c_k$ and all corrections
to zero. Decrease $b_n$ in \eqref{bd:e26} to zero, then scale the
rotated $H_{\kappa_0s}$ to zero. Deform $Q$ to $P_{e_0,D}$ and
interpolate $\lambda$ to $\lambda_0>0$. The uniform bounds on
$Q\exp H_b$ and the coefficients give, throughout these last steps,
\[
 \begin{aligned}
 |T|=|uv\widetilde t|&\le C_1\max(\kappa_0,\lambda_0),\\
 |\Ph(T)+T^k\widetilde{\mathcal R}-x|
 &\le\sum\limits_{j=1}^{k-1}|c_j||T|^j+C_2|T|^k.
 \end{aligned}
\]
Choose $\kappa_0,\lambda_0$ so the right side is below
$\frac{1}{2}\min\limits(r-\delta,1-r)$, using \eqref{eq:target}.
For each test, $\lambda\ge\min(\kappa_0\min_{0\le s\le1}|\tau_s|,\lambda_0)>0$.

Use the approximating family on each arc and follow the deformation
to the common data on two end intervals shrinking to the endpoints
as $n\to\infty$. Continuity of $\alpha(a)$ gives agreement there.
The unused part of each deformation takes $Q$ to $P_{e_0,D}$.
\end{proof}

\Needspace{6\baselineskip}

\subsection{Holomorphic traces and interpolation at order zero}\label{bd:s10.3}
Put $d_j=4^{-j}\binom{2j}{j}$ for $j\ge0$. For an integer $M\ge3$,
$r\ge0$ and a Lipschitz function $F\colon[0,1]\to\C$ with $F(0)=0$, set
\begin{equation}\label{bd:weighted}
 \begin{aligned}
 \chi_M(r)&\triangleq\max\limits\left(0,1-\frac{\log(1+r)}{\log M}\right),\\
 f_{\pm,M}^{F}(V)&\triangleq
 \sinh V\sum\limits_{j\ge0}\frac{d_j F(\chi_M(\pi j))}{V\mp\ii\pi j}.
 \end{aligned}
\end{equation}
Use the removable values at the poles of the summands.

\begin{lemma}\label{bd:l10.2}
For $F,G$ as in \eqref{bd:weighted} and $u=\chi_M(|V|)$,
\begin{equation}\label{bd:e33}
 \left|2V f_{+,M}^{F}(V)f_{-,M}^{G}(V)-F(u)G(u)\sinh(2V)\right|
 \le C_{F,G}\frac{\e^{2|\Rea V|}}{\log M}.
\end{equation}
The constant depends only on the two Lipschitz constants.
\end{lemma}
\begin{proof}
Set
\[
 B(q)=\sum\limits_{j\ge0}\frac{d_j}{q+j},\qquad
 A_\pm(V)=\sum\limits_{j\ge0}\frac{d_j}{V\mp\ii\pi j}
 =\frac{\pm\ii}{\pi} B\left(\frac{\pm\ii V}{\pi}\right).
\]
By duplication and the gamma quotient asymptotic
\cite[(5.4.1), (5.5.5), (5.11.12)]{DLMF},
\[
 d_j=\frac{\Gamma(j+\tfrac12)}{\sqrt\pi\,\Gamma(j+1)}
 \sim(\pi j)^{-1/2}.
\]
Both series converge normally off the poles. For $\Rea q>0$,
$\sum_{j\ge0}d_j/(\Rea q+j)<\infty$, so integration term by term using
\cite[(4.6.7), (5.4.6), (5.12.1)]{DLMF} gives
\begin{equation}\label{bd:beta}
 B(q)=\int\limits_0^1\frac{t^{q-1}}{\sqrt{1-t}}\dd t
 =\sqrt\pi\,\frac{\Gamma(q)}{\Gamma(q+\tfrac12)}.
\end{equation}
By meromorphic continuation and the recurrence and reflection formulas
\cite[(5.5.1), (5.5.3)]{DLMF},
\[
 B(q)B(-q)
 =\pi\frac{\Gamma(q)\Gamma(-q)}
 {\Gamma(\tfrac12+q)\Gamma(\tfrac12-q)}
 =-\frac{\pi}{q}\cot(\pi q).
\]
Taking $q=\ii V/\pi$ yields
\begin{equation}\label{bd:product}
 A_+(V)A_-(V)=\frac{B(q)B(-q)}{\pi^2}=\frac{\coth V}{V}.
\end{equation}
By \eqref{bd:beta} and \cite[\S5.2(i) and (5.11.12)]{DLMF},
$B(q)\sim\sqrt\pi\,q^{-1/2}$ uniformly in $|\arg q|\le\pi/2$,
with no zeros or poles there for $|q|\ge1$.
Put $r=|V|$, $x=|\Rea V|$. For $r\ge\pi$ choose the sign with $\Rea(\pm q)\ge0$.
Then \eqref{bd:product} gives
\[
 |A_\pm(V)|\asymp r^{-1/2},\qquad
 |\sinh V\,A_\mp(V)|=\frac{|\cosh V|}{r|A_\pm(V)|}
 \le C\e^x r^{-1/2}.
\]
Since $\sinh V$ cancels the poles, compactness for $r\le\pi$ yields
\begin{equation}\label{bd:e34}
 |\sinh V\, A_\pm(V)|\le\frac{C\e^x}{\sqrt{1+r}}.
\end{equation}
Put $A=1+r$, $B_j=1+\pi j$. Off the poles, $|V\mp\ii\pi j|\ge |A-B_j|$ gives
\[
 \frac{|\chi_M(\pi j)-\chi_M(r)|\log M}{|V\mp\ii\pi j|}
 \le\frac{\log A-\log B_j}{A-B_j}
 =\int\limits_0^\infty\frac{\dd t}{(A+t)(B_j+t)},
\]
using the continuous extension at $A=B_j$. By \eqref{bd:beta}, for $t\ge0$,
\[
 \sum\limits_{j\ge0}\frac{d_j}{B_j+t}
 =\frac1\pi B\left(\frac{1+t}{\pi}\right)
 \le C(1+t)^{-1/2}.
\]
Tonelli's theorem now gives
\[
 \sum\limits_{j\ge0} d_j
  \frac{|\chi_M(\pi j)-\chi_M(r)|}{|V\mp\ii\pi j|}
 \le \frac{C}{\log M}\int\limits_0^\infty
 \frac{\dd t}{(A+t)\sqrt t}
 =\frac{C\pi}{\sqrt A\log M}.
\]
Consequently, with $L_F$ the Lipschitz constant of $F$,
\[
 \left|f_{\pm,M}^{F}(V)-F(u)\sinh V\,A_\pm(V)\right|
 \le\frac{C L_F\e^x}{\sqrt{1+r}\log M}.
\]
Put $P=F(u)\sinh V\,A_+$ and $Q=G(u)\sinh V\,A_-$.
By \eqref{bd:product}, $2VPQ=F(u)G(u)\sinh(2V)$. Since
$|F(u)|\le L_F$, $|G(u)|\le L_G$, \eqref{bd:e34} yields
\[
 2r|f_{+,M}^{F}f_{-,M}^{G}-PQ|
 \le \frac{C L_F L_G r\e^{2x}}{(1+r)\log M},
\]
proving \eqref{bd:e33}.
\end{proof}

For $0<\sigma\le1$ define
\begin{equation}\label{bd:e36}
 \begin{aligned}
 j_0&\triangleq\left\lceil\frac{\sigma N}{2M}\right\rceil,\quad
 j_1\triangleq\left\lfloor\frac{\sigma N}{2}\right\rfloor,\qquad
 B_{M,N}(u)\triangleq\frac{1}{\log M}
     \sum\limits_{j=j_0}^{j_1}\frac{u^j}{j},\\
 H_M(v)&\triangleq\frac{1}{\log M}
  \int\limits_{\frac{1}{M}}^1\exp(-qv)\frac{\dd q}{q},\qquad
 B_+\triangleq B_{M,N}\left(\frac{y}{z}\right),\quad
 B_-\triangleq B_{M,N}\left(\frac{z}{y}\right).
 \end{aligned}
\end{equation}

\begin{prop}\label{bd:angular}
For $\frac{y}{z}=\e^{\ii\theta}$, $|\theta|\le\pi$, set
$\rho=\chi_M(\frac{N|\theta|}{2})^2$. Uniformly in $\theta$, as
$N\to\infty$ for fixed $M,\sigma$, one has
\begin{equation}\label{bd:e37}
 B_\pm^2=\rho+O_\sigma(\frac{1}{\log M})+o_{M,\sigma}(1),\qquad
 \frac{|\partial_\theta B_\pm|}{N}\le\frac{C}{\log M}.
\end{equation}
For $\frac{y}{z}=\e^{-\frac{2V}{N}}$ one has
$B_\pm\to H_M(\pm\sigma V)$ locally uniformly in $V$. For
$x_\pm=\max\limits(0,\mp\Rea V)$ and any integer $l\ge1$, on $\C$ one has
\begin{equation}\label{bd:e58}
 \left|H_M(\pm\sigma V)^{2l}-\chi_M(|V|)^{2l}\right|
 \le\frac{C_{l,\sigma}}{\log M}\e^{2l\sigma x_\pm}.
\end{equation}
\end{prop}
\begin{proof}
The Riemann sums in \eqref{bd:e36} have mesh $2/(\sigma N)$,
hence converge locally uniformly to $H_M(\pm\sigma V)$.
Set $a=(1+|v|)^{-1}$, $b=\max(1/M,a)$ and
$E_v=\exp(\max\{0,-\Rea v\})$. Then
\[
 \log(Mb)=\chi_M(|v|)\log M,\qquad
 \left|\int_{1/M}^b(\e^{-qv}-1)\frac{\dd q}{q}\right|
 \le \e a|v|\le\e.
\]
The integral of $\e^{-qv}/q$ over $[b,1]$ is bounded by $\e\log 2$
if $|v|\le1$. Otherwise $b|v|\ge1/2$, so integration by parts gives
\[
 \left|\int\limits_b^1\e^{-qv}\frac{\dd q}{q}\right|
 \le \frac{E_v}{|v|}
 \left(1+\frac{1}{b}+\int\limits_b^1\frac{\dd q}{q^2}\right)
 \le\frac{2E_v}{b|v|}\le4E_v.
\]
As $|\chi_M(\sigma r)-\chi_M(r)|\le\frac{|\log\sigma|}{\log M}$,
we obtain
\begin{equation}\label{bd:e38}
 |H_M(\pm\sigma V)-\chi_M(|V|)|
 \le \frac{C_\sigma}{\log M}\exp(\max\limits(0,\mp\sigma\Rea V)).
\end{equation}
Factoring the difference of powers, \eqref{bd:e38} and
$|H_M(\pm\sigma V)|\le\e^{\sigma x_\pm}$ imply \eqref{bd:e58}.
For bounded $N|\theta|$ take $V=-\ii N\theta/2$, $l=1$.
If $N|\theta|\to\infty$, then $\rho=0$ eventually and summation by parts gives
\[
 |B_\pm|\le\frac{2}{j_0|1-\e^{\ii\theta}|\log M}=o_{M,\sigma}(1).
\]
Since $|\partial_\theta B_\pm|\le j_1/\log M$, this proves \eqref{bd:e37}.
\end{proof}

For integers $p\ge2$ set $\gamma_p=\frac{1}{p}$, $\ep_p=\exp(-p^2)$.

\begin{prop}\label{bd:damp}
There are polynomials $a_p$ with $a_p(1)=0$ and
$\norm{a_p}_{\overline\D}<1$ having the following properties.
For $0\le d'\le1$ set $a_{p,d'}=(1-d')a_p+d'(1-\ep_p)$.
For integers $m>\deg a_p$ define
\begin{equation}\label{bd:e41}
 \begin{aligned}
 D_m(z,y)&\triangleq\bigl(1-z^m a_{p,d'}(\frac{y}{z})\bigr)^{-(1-\gamma_p)},\\
 B_m(z,y)&\triangleq(1-z^m)D_m(z,y),
 \end{aligned}
\end{equation}
with the principal power. Then $D_m$ is holomorphic and nonvanishing
on a neighborhood of the closed bidisc, $\norm{D_m}_\infty\le D_p^*$
for some $D_p^*\ge1$, and $\norm{B_m}_\infty\le C$ independently of
$p,m,d'$. When $m\to\infty$ and then $p\to\infty$, uniformly for
$|z-y|\ge d>0$ and $0\le d'\le1$,
\begin{equation}\label{bd:damp-limit}
 \dist(B_m,[0,1])+|(1-B_m)(1-z^m)|\longrightarrow0.
\end{equation}
For $d'=1$, \eqref{bd:damp-limit} holds on the entire closed bidisc.
\end{prop}
\begin{proof}
Set $\sigma_p=1-\ep_p^2$ and
\[
 d_0(\lambda)=\frac{\ep_p}{\sqrt{1-\sigma_p\lambda}},
 \qquad a(\lambda)=(1-\ep_p)(1-d_0(\lambda)).
\]
On $\overline\D$ the principal square root gives $a(1)=0$ and
\[
 |d_0|\le1,\qquad
 1-|1-d_0|^2=2\Rea d_0-|d_0|^2\ge(\sqrt2-1)|d_0|.
\]
Hence $1-|a|\ge c(\ep_p+|d_0|)$ and $|1-a|\le\ep_p+|d_0|$.
Since $a$ is holomorphic for $|\lambda|<1/\sigma_p$, choose a Taylor
polynomial $P$ with $\norm{a-P}_\infty<\ep_p^2/8$. Then
$a_p=P-P(1)$ satisfies $\norm{a_p-a}_\infty<\ep_p^2/4$. For $|1-\lambda|\ge d$ and large $p$,
\[
 |1-\sigma_p\lambda|\ge d-\ep_p^2\ge\frac{d}{2},\qquad
 |1-a_p(\lambda)|^{\gamma_p}\le(C_d\ep_p)^{\frac{1}{p}}\longrightarrow0.
\]
For $a_*=a_{p,d'}$, convexity and the preceding bounds give,
uniformly in $d'$,
\begin{equation}\label{bd:e39}
 |1-a_*|\le (1-d')|1-a_p|+d'\ep_p\le C(1-|a_*|)
 \quad (|\lambda|\le1),
\end{equation}
\begin{equation}\label{bd:e40}
 \sup\limits_{\substack{|\lambda|\le1\\|\lambda-1|\ge d}}
 |1-a_*(\lambda)|^{\gamma_p}\longrightarrow0.
\end{equation}
The maximum principle on $\D^2$ gives
\[
 \norm{z^ma_*(y/z)}_\infty\le\norm{a_*}_\infty\le1-\ep_p/2,\qquad
 \norm{D_m}_\infty\le D_p^*=2/\ep_p.
\]
On $\T^2$, \eqref{bd:e39} gives $|1-z^m|\le(1+C)|1-z^ma_*(y/z)|$,
hence $\norm{B_m}_\infty\le(1+C)2^{\gamma_p}$.
Fix $p$ and pass to a subsequence with $z,y,z^m,d'$ convergent.
If $|z|\le c<1$, then $|z^ma_*(y/z)|\le C_pc^{m-\deg a_p}$, so $B_m\to1$.
If $|z|\to1$, write $(z^m,y/z,d')\to(Z_0,\lambda,d'_0)$ and take $a_*=a_{p,d'_0}$. Then
\[
 B_m\longrightarrow \frac{1-Z_0}{(1-Z_0a_*(\lambda))^{1-\gamma_p}},
 \qquad |\lambda|\le1.
\]
For $|z-y|\ge d$ we have $|\lambda-1|\ge d$, and for $d'=1$,
$a_*=1-\ep_p$. Thus $h=|1-a_*(\lambda)|$ satisfies
$h^{\gamma_p}\to0$ uniformly by \eqref{bd:e40}.
If $|1-Z_0|\le\sqrt h$, \eqref{bd:e39} bounds the modulus of the
quotient by $(1+C)(2\sqrt h)^{\gamma_p}$. Otherwise it equals
\[
 (1-Z_0)^{\gamma_p}
 \left(1+\frac{Z_0(1-a_*(\lambda))}{1-Z_0}\right)^{\gamma_p-1}
 =(1-Z_0)^{\gamma_p}(1+O(\sqrt h)).
\]
The power has modulus at most $2^{\gamma_p}$ and absolute argument
at most $\frac{\pi\gamma_p}{2}$. It tends to one uniformly away from
$Z_0=1$, proving \eqref{bd:damp-limit}.
\end{proof}

On $\Sigma$ from Remark~\ref{bd:geometry}, with independent variable $z$, put
\[
 L=2N+1,\qquad Z=z^L,\qquad W=y^L,\qquad a=(y,w)\in\partial\Sigma.
\]
For the original $Q=Q_1$ of phase $-\omega_0$, set $b=1+\deg_y Q$ and
\begin{equation}\label{bd:slow}
 P_0(y,w)\triangleq(y-w)Q(y,w)=a_0(w)\prod\limits_{j=1}^b(y-y_j(w)).
\end{equation}
By Lemma~\ref{bd:l1.2}, $a_0\ne0$ on $\overline\D$, $|y_j(w)|<1$
on $\D$, and the $y_j|_\T$ are orientation-preserving
real analytic diffeomorphisms with disjoint graphs. By reflection,
\[
 P_0(y,w)=\omega_0(yw)^b\overline{P_0(y,w)}\qquad ((y,w)\in\T^2).
\]

\begin{lemma}\label{bd:l11.1}
For $n$ sufficiently large let $H(z;y,w)$ be a polynomial of degree $n$
in $z$ with coefficients holomorphic near $\Sigma$. Let $H$ vary
continuously from
\[
 P_{e,n}=1+(zy)^n-(1+e)(z^n+y^n),\qquad 0<e\le1.
\]
Only powers $1,\ldots,n-1$ in $z$ vary. Assume that on each boundary
graph the $n$ roots stay simple on $\T$ and, for $|z|=|w|=1$,
\begin{equation}\label{bd:e42}
 H(z;y_j,w)=(zy_j)^n\overline{H(z;y_j,w)}.
\end{equation}
Put $B(z,w)=\prod\limits_{j=1}^b H(z;y_j(w),w)$ and
$D(z,w)=a_0(w)^n B(z,w)$. Then
\begin{equation}\label{bd:e43}
 B(z,w)=Q_{\mathrm{add}}(z,w)B(0,0)
       \left(\frac{a_0(0)}{a_0(w)}\right)^n,
 \qquad Q_{\mathrm{add}}=\frac{D}{D(0,0)},
\end{equation}
where $Q_{\mathrm{add}}$ is a polynomial satisfying \eqref{bd:weak}.
The factors in \eqref{bd:e43} vary continuously, also as $P_{e,n}$
tends to $P_{0,n}$.
\end{lemma}

\begin{proof}
For fixed $z$, $B$ is holomorphic in $w$ by \cite[Theorem~8.2]{Forster}
on each component of $\Sigma$. Interpolation at $nb+1$ points in
$z$ gives holomorphic coefficients. For $|w|=1$,
\[
 \prod\limits_{j=1}^b y_j(w)=(-1)^b\frac{P_0(0,w)}{a_0(w)}
    =(-1)^b\omega_0 w^b\frac{\overline{a_0(w)}}{a_0(w)}.
\]
Multiplying \eqref{bd:e42} over the roots gives on $\T^2$
\[
 D=\bigl((-1)^b\omega_0\bigr)^n(zw)^{nb}\overline D.
\]
Thus on $\T^2$, Cauchy's formula and reflection give
\[
 \widehat D(j,k)=0\quad\text{if } \min(j,k)<0
 \quad\text{or}\quad\max(j,k)>nb.
\]
The fixed extreme coefficients of $H$ give
\[
 B(0,0)=\prod\limits_{j=1}^b(1-(1+e)y_j(0)^n)\to1,\qquad
 [z^{nb}]B=\prod\limits_{j=1}^b(y_j(w)^n-1-e)\ne0
\]
for $e>0$, since $|y_j(0)|<1$ and $|y_j(w)|\le1$.
Hence $Q_{\mathrm{add}}$ satisfies \eqref{bd:phase} with phase
$((-1)^b\omega_0)^n\overline{D(0,0)}/D(0,0)$.
Its coefficients vary continuously by Cauchy's formula.

Initially, as $w$ traverses $\T$,
\[
 z^n=\frac{1-(1+e)y^n}{1+e-y^n},\qquad
 \operatorname{wind}(z^n)=\operatorname{wind}(y^n)=n,
\]
since the fraction is a disc automorphism evaluated at $y^n$.
By simplicity and Rouch\'e's theorem the roots cover the parameter
cylinder. Lift them and their arguments to the parameter rectangle
$0\le\arg w\le2\pi$ \cite[Theorem~4.17]{Forster}. By continuity the permutation remains trivial and
each argument increment stays $2\pi$. Thus each factor has $n$ degree-one graphs $z=g_{ja}(w)$,
analytic by simplicity. Each fiber over $z\in\T$ is finite, so
$D(z,\cdot)\not\equiv0$. Local factorization gives
\[
 nb\ge\deg_w D(z,\cdot)\ge
 \sum\limits_{j=1}^b\sum\limits_{a=1}^n
 \sum\limits_{\substack{w\in\T\\g_{ja}(w)=z}}
 \operatorname{ord}_w(g_{ja}-z)\ge nb.
\]
Equality forces one simple preimage per graph, hence positive
orientation by the winding number. Lemma~\ref{bd:l1.2} yields
\eqref{bd:weak} for $Q_{\mathrm{add}}$.
For $H=P_{0,n}$,
\[
 D=(1-z^n)^b a_0(w)^n\prod\limits_{j=1}^b(1-y_j(w)^n).
\]
The $w$-factor has nonzero constant term, degree $\le nb$, and
$n$ circle roots per $y_j$, counted with multiplicity. Pairing
these $nb$ roots with those in $z$ gives \eqref{bd:weak} by
the product rule after \eqref{bd:strict}.
\end{proof}

For fixed boundary data take successive limits in the order
\begin{equation}\label{bd:limits}
 N\longrightarrow\infty,\quad M\longrightarrow\infty,\quad
 p\longrightarrow\infty,\quad \text{coefficient errors}\longrightarrow0.
\end{equation}
At each stage pass to convergent subsequences of bounded parameters.

\begin{prop}\label{bd:lift}
Let $T\in C(\partial\Sigma\times[0,1],\mathcal A)$ satisfy
$T(a,0,Z,W)=T(a,r,0,0)=0$, allowing joint continuous dependence on
$s\in[0,1]$. Then $T$ admits uniform approximations
\begin{equation}\label{bd:e45}
 \sum\limits_{\substack{j,\ell\ge0\\1\le j+\ell\le g}}\sum\limits_{m=1}^h
         G_{j\ell m}(y,w)r^m Z^j W^\ell,
\end{equation}
where $g,h\ge1$ and a common power of $y$ clears the poles of the
coefficients near $\Sigma$. Conjugacy of boundary coefficient pairs
and vanishing at $s=0$ can be preserved.
For a fixed sum and $0<\sigma<1/(4h+4)$, set $Z=z^L$, $W=y^L$.
In each term take $r=B_+^2$ if $j>0$ or $r=B_-^2$ if $\ell>0$,
with either choice if both apply. For large $N$ the resulting $T_N$
is holomorphic near $\overline\D\times\Sigma$, vanishes at $z=0$ and satisfies
\begin{enumerate}
\item\label{bd:lift:i} On $\T\times\partial\Sigma$, $T_N$ differs from
\eqref{bd:e45} at $r=\rho=\chi_M(\frac N2|\arg(y/z)|)^2$ by at most
$C/\log M+o_M(1)$.

\item\label{bd:lift:ii} For fixed $M$, $T_N\to0$ as $N\to\infty$ if
$N|z-y|\to\infty$ or $\min(|z|,|y|)$ stays bounded away from one.

\item\label{bd:lift:iii} If $z,y\to\eta\in\T$ and $N|z-y|$ stays
bounded, write
\begin{equation}\label{bd:e46}
 V=\frac{N}{2}\log(\frac{z}{y}),\quad z=\xi\e^{\frac{V}{N}},\quad
 y=\xi\e^{-\frac{V}{N}},\quad A=\xi^L,
\end{equation}
using the branch of $\log$ near one with $\log 1=0$. For fixed $M$,
pass to a subsequence on which
$A,V,y,w$ and the parameters converge, retaining their notation
for the limits. Then $|A|\exp(2|\Rea V|)\le1$.
Set
\[
 Z_*=A\exp(2V),\quad W_*=A\exp(-2V),\quad r_*=\chi_M(|V|)^2.
\]
At $(a,r_*,Z_*,W_*)$ the limiting error relative to \eqref{bd:e45}
is at most $\frac{C}{\log M}$ uniformly in $A,V$.
\end{enumerate}
The constants in \textup{(\ref{bd:lift:i})}, \textup{(\ref{bd:lift:iii})}
may depend on the fixed sum. The trace over all roots
is holomorphic near $\overline\D^2$.
\end{prop}
\begin{proof}
Bernstein approximation in $r$ by \eqref{eq:bernstein} with $(a,b)=(1,0)$,
followed by dilation and Taylor truncation in $Z,W$, gives
\eqref{bd:e45} with continuous coefficients and both vanishing conditions.

Set $F(y)=P_0(y,0)$ and $F^\#(y)=\overline{F(\frac{1}{\bar y})}$.
Since $F$ has no zero on $\T$, the self-adjoint algebra
\begin{equation}\label{bd:e44}
 \C[y,y^{-1},wF^\#(y),\bar w F(y)]\big|_{\T^2}
\end{equation}
separates points. After Bernstein approximation in $s$ preserving
vanishing at $s=0$, approximate the coefficients on $\partial\Sigma$
in this algebra by Stone--Weierstrass. On \eqref{bd:slow},
\[
 \bar w F(y)=\frac{P_0(y,0)-P_0(y,w)}{w}
 =-\sum\limits_{\ell=1}^b w^{\ell-1}[w^\ell]P_0(y,w).
\]
Thus a common power of $y$ clears all poles. Taking conjugate
approximants in pairs preserves the symmetry on $\partial\Sigma$.

By \eqref{bd:e36}, each exponent $q$ in $B_\pm^{2m}$ satisfies
$2j_0\le q\le2hj_1\le h\sigma N$. Thus before multiplication by
$G_{j\ell m}$ the exponents of $(z,y)$ are
\[
 (Lj-q,L\ell+q)\quad\text{or}\quad(Lj+q,L\ell-q).
\]
Both exceed $c_MN$ for large $N$ even after clearing poles. Thus
$T_N$ is holomorphic with $T_N(0;y,w)=0$. For the absolute coefficient
sum $\norm{\cdot}_1$, telescoping gives
\[
 \norm{B_{M,N}}_1=O_M(1),\qquad
 \norm{(1-u)B_{M,N}}_1=\frac{2}{j_0\log M}=O_M(N^{-1}).
\]
Applying the second bound to one factor in $(z-y)T_N$ leaves exponents
at least $c_MN-1$. Hence
\begin{equation}\label{bd:lift-bound}
 (1+N|z-y|)|T_N|\le C_M |zy|^{c_M N-1},
\end{equation}
which gives \textup{(\ref{bd:lift:ii})}.

Assertion \textup{(\ref{bd:lift:i})} follows from \eqref{bd:e37}.
In \textup{(\ref{bd:lift:iii})}, $|\xi|^N\e^{|\Rea V|}\le1$ gives
$|A|\e^{2|\Rea V|}\le1$ and
\[
 |Z_*|\le\e^{-4x_+},\qquad |W_*|\le\e^{-4x_-},
 \qquad x_\pm=\max\limits(0,\mp\Rea V).
\]
Thus Proposition~\ref{bd:angular} and \eqref{bd:e58} give
\[
 |Z_*^j W_*^\ell|\,|H_M(\pm\sigma V)^{2m}-r_*^m|
 \le\frac{C_{h,\sigma}}{\log M}\e^{(2h\sigma-4)x_\pm}
 \le\frac{C_{h,\sigma}}{\log M},
\]
proving \textup{(\ref{bd:lift:iii})}. The trace is single-valued
off the discriminant and locally bounded across it, hence holomorphic
by \cite[Theorem~1.6.1]{Lebl}. By the maximum principle on $\Sigma$
and $\D$, \textup{(\ref{bd:lift:i})} bounds $T_N$ on $\overline\D\times\Sigma$.
By \textup{(\ref{bd:lift:ii})} and separation, only one branch contributes
on the scale \eqref{bd:e46}.
\end{proof}

\begin{proof}[Proof of Theorem~\ref{bd:t3} at order zero]
Write $X=R=x+t\widetilde R$. On each assigned arc take
$Y_a=R'_i(vZ,vW)$ with $v=1$ except on short end intervals, where
$v$ decreases linearly to zero at the endpoints. Since $Y_a(0,0)=x$,
the family is continuous with a uniform margin. Apply
Proposition~\ref{bd:lift} with approximation error $\epsilon$ to
$T(a,r,Z,W)=Y_a(rZ,rW)-x$. Put
\[
 R_N=R+\sum_{i=1}^b T_N(z;y_i(w),w).
\]
Then $R_N(0,0)=x$ and $R_N\to R$ locally uniformly by
Proposition~\ref{bd:lift}\textup{(\ref{bd:lift:ii})}.
At a boundary limit, $R_N-R\to0$ if $\min_{1\le i\le b}N|z-y_i(w)|\to\infty$.
Otherwise, along a subsequence \eqref{bd:e46} holds for a unique graph, so
\[
 R\to x,\qquad
 \limsup_{N\to\infty}|R_N-Y_a(r_*Z_*,r_*W_*)|
 \le\epsilon+C/\log M.
\]
Compactness gives a uniform margin for small $\epsilon$ and large $M,N$.
Since $r_*\to1$ uniformly on compacta in \eqref{bd:e13}, a diagonal
choice with $\epsilon$ and the end intervals shrinking to zero suffices.
\end{proof}

\Needspace{6\baselineskip}

\subsection{Boundary interpolation at positive orders}\label{bd:s12}
Fix $k\ge1$ and a family in Proposition~\ref{bd:p9.1} with path
parameter $\ell$ and common degree $d$. For $s,r\in[0,1]$ put
\begin{equation}\label{bd:insertion-parameters}
 \ell=sr,\qquad \beta_p^0(\ell)=\min\limits(1,p\ell),\qquad
 P_{e,d}(Z,W)=1+(ZW)^d-(1+e)(Z^d+W^d).
\end{equation}
Take $d'=0$ in \eqref{bd:e41} and $e=1/(p(D_p^*)^2)$ with $D_p^*$ from
Proposition~\ref{bd:damp}. Increase $e$ linearly to $e_0$, then reverse
the deformation in Proposition~\ref{bd:p9.1}\textup{(\ref{bd:p9.1:i})}.
The resulting $F_{a,\ell,v}$, $0\le v\le1$, satisfy \eqref{bd:strict}
with bidegree $(d,d)$, phase one and coefficients bounded independently
of $p$. Put
\[
 F_{a,\ell,0}=P_{e,d},\qquad F_{a,\ell,1}=Q_{a,\ell},\qquad
 T_{a,s,r}\triangleq F_{a,sr,\beta_p^0(sr)}.
\]
Here $Q_{a,\ell}$ is from \eqref{bd:e24}. Thus $T_{a,s,r}=P_{e,d}$ if $sr=0$.

\begin{lemma}\label{bd:l12.1}
There are factors $H_{Q,s}(z;y,w)$, continuous in $s$, holomorphic on
a neighborhood of $\overline\D\times\Sigma$, and of degree $dL$ in $z$,
with the following properties.
\begin{enumerate}
\item\label{bd:l12.1:i} $H_{Q,0}=P_{e,dL}(z,y)$ and
$\prod_{i=1}^b H_{Q,s}(z;y_i(w),w)$ factors continuously in $s$ into
a polynomial satisfying \eqref{bd:weak} and a zero-free factor.
\item\label{bd:l12.1:ii} Put $E_Q=H_{Q,s}D_{dL}(z,y)D_{dL}(y,z)$. As $N,M,p$
tend successively to infinity, $E_Q$ is uniformly bounded and tends to
one uniformly on compact subsets of $\D\times\operatorname{int}\Sigma$.
If $N|z-y|\to\infty$, then
\[
 \limsup\limits_{N\to\infty}|E_Q-B_{dL}(z,y)B_{dL}(y,z)|\le\frac{2}{p}.
\]
\item\label{bd:l12.1:iii} On the scale \eqref{bd:e46}, any limit of $E_Q$ as $N\to\infty$
differs from $T_{a,s,r_*}(Z_*,W_*)$ by at most $\frac{1}{p}+\frac{C_p}{\log M}$,
uniformly in $A,V$.
\end{enumerate}
\end{lemma}

\begin{proof}
Fix $p$. By Lemma~\ref{bd:l1.2} and compactness, the real function
\[
 f(\theta,\varphi)=\e^{-\frac{\ii d(\theta+\varphi)}{2}}
 T_{a,s,r}(\e^{\ii\theta},\e^{\ii\varphi})
\]
satisfies $|f|\le3\nu_p\Rightarrow|\partial_1 f|>3\nu_p$ for some $\nu_p>0$.

Approximate the coefficients of $T_{a,s,r}-P_{e,d}$ by \eqref{bd:e45},
preserving the powers of $Z,W$ and vanishing at $sr=0$, with total
error $\ep<\min(1/p,\nu_p/(2d+2))$. The coefficients at $(0,0),(d,d)$
vanish. For each remaining reflected pair choose conjugate approximants
and, as in Proposition~\ref{bd:lift}, substitute
\[
 (j,l)\colon r=B_+^2,\qquad (d-j,d-l)\colon r=B_-^2
 \qquad (j>0,\ l<d).
\]
Average both choices for a self-reflected index. Add $P_{e,dL}(z,y)$
to obtain $H_{Q,s}$.

The paired $z$-exponents are $Lj-q,L(d-j)+q$, with
$2\lceil\sigma N/(2M)\rceil\le q\le h\sigma N$, so both lie in
$[1,dL-1]$. Pairing gives \eqref{bd:e42} with $n=dL$.
On a boundary graph set $z=\e^{\ii\theta}$, $y=\e^{\ii\varphi}$,
with $w$ determined locally by $y$, and put
\[
 g(\theta,\varphi)=\e^{-\frac{\ii dL(\theta+\varphi)}{2}}H_{Q,s}(z;y,w).
\]
Since $G$ in \eqref{bd:e45} is independent of $\theta$,
\eqref{bd:e37} gives $L^{-1}|\partial_\theta(G B_\pm^{2m})|\le C_p/\log M$.
The normalized derivative of the phase contributes $\ii(j-d/2)$.
Evaluating $f,\partial_1 f$ at $(L\theta,L\varphi)$ with $a=(y,w)$,
$r=\rho$ fixed, Proposition~\ref{bd:lift}\textup{(\ref{bd:lift:i})} yields
\[
 |g-f|+\left|L^{-1}\partial_\theta g-\partial_1 f\right|
 \le(1+d)\ep+\frac{C_p}{\log M}+o_{p,M}(1)<\nu_p
\]
for large $M$ and then large $N$. Hence
\[
 g=0\quad\Longrightarrow\quad |f|<\nu_p
 \quad\Longrightarrow\quad|\partial_\theta g|>2L\nu_p.
\]
For fixed $(y,w)$, strict monotonicity and sign change near each
zero preserve the number $dL$ of simple circle roots as $s$ varies.
Lemma~\ref{bd:l11.1} gives \textup{(\ref{bd:l12.1:i})}.

For $m=dL$ put $D=D_m(z,y)D_m(y,z)$. Then
\begin{equation}\label{bd:pe-error}
 |P_{e,m}(z,y)D-B_m(z,y)B_m(y,z)|
 =e|(z^m+y^m)D|\le2e(D_p^*)^2=\frac{2}{p}.
\end{equation}
For fixed $p,M$, $D$ is bounded. By Proposition~\ref{bd:lift}\textup{(\ref{bd:lift:ii})},
$H_{Q,s}-P_{e,m}\to0$ if $N|z-y|\to\infty$ or either coordinate
stays in a compact subdisc. On interior compacta,
$D,B_m\to1$ and $z^m+y^m\to0$. On the scale \eqref{bd:e46},
$a_p(1)=0$ gives $D\to1$, so Proposition~\ref{bd:lift}\textup{(\ref{bd:lift:iii})}
gives \textup{(\ref{bd:l12.1:iii})}. Together with Proposition~\ref{bd:damp}
and the uniform coefficient bound on $T$, these estimates prove
\textup{(\ref{bd:l12.1:ii})}.
\end{proof}

\begin{lemma}\label{bd:l12.2}
For $a\in\Gamma$ put
\[
 b_{\partial}(a)=|\partial_z t(a)|,\qquad
 \Lambda(a,\ell)=\frac{\lambda_{a,\ell}}{b_{\partial}(a)}.
\]
Take a real $\Lambda^0$ polynomial in $\ell$ with coefficients
in \eqref{bd:e44} and $\norm{\Lambda^0-\Lambda}_{\Gamma\times[0,1]}\le1/p$.
Then $\Lambda^0>0$ for large $p$. Let $h_0\ge1$ exceed the pole orders
in $y$ after eliminating $\bar w F(y)$ as in Proposition~\ref{bd:lift}.
For $j\in\Z$ put
\begin{equation}\label{bd:e30}
 \omega_j=\exp\left(\frac{2\pi\ii j}{N}\right),\qquad
 L_{N,j}(z,y)=\sum\limits_{l=h_0}^{N-h_0}
                  \omega_j^l z^{N-l}y^l.
\end{equation}
With $u_j=\chi_M(\pi j)$ for $j\ge0$ and $e_N=N^{-\frac{1}{4}}$, set
\begin{equation}\label{bd:e47}
\begin{aligned}
 D^+&=2\sum\limits_{j\ge0}d_j u_j\Lambda^0(y,w,su_j^2)L_{N,j}(z,y),\\
 D^-&=\sum\limits_{j\ge0}d_j u_j L_{N,-j}(z,y),\\
 H_{\pm,s}&=P_{e_N,N}(z,y)-\sqrt{\frac{s}{N}}\,D^\pm,\\
 E_0&=(z-y)H_{+,s}H_{-,s}D_N(z,y)^2D_N(y,z)^2.
\end{aligned}
\end{equation}

The product of each $H_{\pm,s}$ over the roots admits the factorization
of Lemma~\ref{bd:l11.1}. For fixed $p,M$, $E_0\to z-y$ locally
uniformly on $\D\times\operatorname{int}\Sigma$, and uniformly on
$\overline\D\times\Sigma$ we have
\begin{equation}\label{bd:e48}
\begin{aligned}
 E_0={}&(z-y)B_N(z,y)^2 B_N(y,z)^2\\
 &+O_{p,M}\big((1+N|z-y|)^{-1}\big)+o_{p,M}(1).
\end{aligned}
\end{equation}
On the scale \eqref{bd:e46}, uniformly in $A,V,s$,
\[
 \limsup_{N\to\infty}
 |E_0-sr_*\Lambda(a,sr_*)(Z_*-W_*)|
 \le C/p+C_p/\log M.
\]
\end{lemma}

\begin{proof}
Obtain $\Lambda^0$ by Bernstein approximation in $\ell$ as in
\eqref{eq:bernstein} and real parts of Stone--Weierstrass
approximants in \eqref{bd:e44}. The choice of $h_0$ makes
\eqref{bd:e47} holomorphic. Real weights and
$\omega_j^{N-l}=\overline{\omega_j^l}$ give \eqref{bd:e42}.
For $z=\omega_k y$ on the torus,
\begin{equation}\label{bd:sign}
 \frac{L_{N,j}}{z^N}=\sum\limits_{l=h_0}^{N-h_0}\omega_{j-k}^l
 = N\mathbf 1_{\{j\equiv k\pmod N\}}+O(h_0)
\end{equation}
by summing over $0\le l<N$. Since the weights are nonnegative and
finitely supported for fixed $M$,
\[
 \frac{H_{\pm,s}}{z^N}
 \le2\Rea z^N-2(1+e_N)+O_{p,M}(N^{-1/2})<0.
\]
Thus the real function $g(\theta)=y^{-N}\e^{-\ii N\theta/2}
H_{\pm,s}(y\e^{\ii\theta};y,w)$ satisfies by \eqref{bd:sign}
$(-1)^kg(2\pi k/N)<0$. Its $N$ circle roots are simple by degree,
so Lemma~\ref{bd:l11.1} applies.

On the torus $|L_{N,j}|\le N$. Telescoping \eqref{bd:e30} gives
\begin{equation}\label{bd:e32}
 |(z-y)L_{N,j}|
 \le |(z-\omega_j y)L_{N,j}|+|1-\omega_j|N
 \le 2+2\pi|j|.
\end{equation}
By \eqref{bd:e32} and the maximum principle for $D^\pm$ and $(z-y)D^\pm$,
\[
 (1+N|z-y|)|D^\pm|\le C_{p,M}N\qquad
 \text{on }\overline\D\times\Sigma.
\]
With $D=D_N(z,y)D_N(y,z)$, $P=P_{e_N,N}(z,y)$, \eqref{bd:e47} gives
\[
 \begin{aligned}
 E_0&=(z-y)(PD)^2-\sqrt{\frac{s}{N}}(z-y)PD^2(D^++D^-)\\
 &\quad+\frac{s(z-y)}{N} D^2D^+D^-,\\
 PD&=B_N(z,y)B_N(y,z)-e_N(z^N+y^N)D.
 \end{aligned}
\]
For $u=N|z-y|$, the last two terms in $E_0$ are
$O_{p,M}(N^{-1/2})$ and $O_{p,M}(u/(1+u)^2)$, giving \eqref{bd:e48}.
Clearing the fixed poles gives
\[
 |z|,|y|\le c<1\ \Longrightarrow\
 |D^\pm|\le C_{p,M}Nc^{N-h_0}
 \ \Longrightarrow\ H_{\pm,s},D\to1.
\]
On the scale \eqref{bd:e46}, $a_p(1)=0$ implies $D\to1$. Set
\[
 F(v)=v\Lambda^0(y,w,sv^2),\qquad G(v)=v,\qquad
 u=\chi_M(|V|).
\]
In \eqref{bd:e46}, \eqref{bd:e30} gives the Riemann sum
\begin{equation}\label{bd:e31}
 \begin{aligned}
 \frac{L_{N,j}}{N\xi^N}
 &=\frac{1}{N}\sum\limits_{l=h_0}^{N-h_0}
 \exp\left(\left(1-\frac{2l}{N}\right)V+\frac{2\pi\ii jl}{N}\right)\\
 &\longrightarrow\int\limits_0^1\e^{(1-2v)V+2\pi\ii jv}\dd v
 =\frac{\sinh V}{V-\ii\pi j}
 \end{aligned}
\end{equation}
locally uniformly in $V$ with the removable value at $V=\ii\pi j$.
By \eqref{bd:e31}, \eqref{bd:e47} and \eqref{bd:weighted},
\[
 \frac{D^+}{N}=2\xi^N f_{+,M}^{F}(V)+o(1),\qquad
 \frac{D^-}{N}=\xi^N f_{-,M}^{G}(V)+o(1).
\]
Since $N(z-y)=2\xi V+o(1)$ and $\xi^{2N+1}=A$,
\[
 \begin{aligned}
 \lim_{N\to\infty}E_0&=4sAV f_{+,M}^{F}(V)f_{-,M}^{G}(V)\\
 &=2sA F(u)G(u)\sinh(2V)+O\left(\frac{C_p}{\log M}\right)\\
 &=sr_*\Lambda^0(y,w,sr_*)(Z_*-W_*)
       +O\left(\frac{C_p}{\log M}\right).
 \end{aligned}
\]
Here \eqref{bd:e33} of Lemma~\ref{bd:l10.2} applies since
$|A|\e^{2|\Rea V|}\le1$ and $L_F,L_G=O_p(1)$.
Finally $sr_*|\Lambda^0-\Lambda||Z_*-W_*|\le2/p$.
\end{proof}

For each root $y=y_i(w)$ from \eqref{bd:slow}, use the factors
of \eqref{bd:e41} to define
\begin{equation}\label{bd:e59}
\begin{aligned}
 S_{z,i}&=B_N(z,y)^2 B_{dL}(z,y),&
 S_{w,i}&=B_N(y,z)^2 B_{dL}(y,z),\\
 S_z&=\prod\limits_{i=1}^b S_{z,i},&
 S_w&=\prod\limits_{i=1}^b S_{w,i},\\
 S_z^{(i)}&=\prod\limits_{\substack{1\le j\le b\\j\ne i}}S_{z,j},&
 S_w^{(i)}&=\prod\limits_{\substack{1\le j\le b\\j\ne i}}S_{w,j}.
\end{aligned}
\end{equation}
By symmetry and Proposition~\ref{bd:damp}, $S_z,S_w$ are single-valued
off the discriminant of \eqref{bd:slow} and uniformly bounded in $p,M,N,d'$.
Local boundedness across the discriminant thus gives holomorphic
extensions near $\overline\D^2$ by \cite[Theorem~1.6.1]{Lebl}.

\begin{lemma}\label{bd:l12.3}
Take $d'=0$ and $r_0<1$ so that the branches are holomorphic near
$\mathfrak A=\{r_0\le|w|\le1\}$. For each $i$ there are $U_{i,N,s}$
holomorphic near $\overline\D^2$, continuous in $s\in[0,1]$, with
$U_{i,N,0}=0$ and $U_{i,N,s}(0,0)=0$. For fixed auxiliary parameters
$U_{i,N,s}\to0$ away from $\T^2$ and whenever $w\in\mathfrak A$,
$N|z-y_i(w)|\to\infty$. On the scale \eqref{bd:e46} with $y=y_i(w)$
take successive limits as in \eqref{bd:limits}, writing
\[
 S_z^{(i)}\to u,\qquad S_w^{(i)}\to v,\qquad
 sr_*\to\ell,\qquad \beta_p^0(sr_*)\to\beta.
\]
Then $(u,v,Z_*,W_*)$ satisfy \eqref{bd:e22}, and at the limiting
point $a\in\Gamma$,
\begin{equation}\label{bd:e52}
 U_{i,N,s}\longrightarrow
 \beta\bigl(\widetilde{\mathcal R}_{a,\ell}(u,v)
                     -\widetilde R_{a,\ell}\bigr)(Z_*,W_*).
\end{equation}
\end{lemma}

\begin{proof}
Since the boundary maps preserve orientation, uniformly in $\theta$,
\[
 \lim\limits_{\rho\uparrow1}
 \frac{\log|y_j(\rho\e^{\ii\theta})|}{\log\rho}
 =\Rea\frac{\e^{\ii\theta}y'_j(\e^{\ii\theta})}{y_j(\e^{\ii\theta})}
 =\frac{\mathrm d}{\mathrm d\theta}\arg y_j(\e^{\ii\theta})>0.
\]
Increasing $r_0$ gives constants $0<c_-\le1\le c_+$ such that
\begin{equation}\label{bd:e49}
 |w|^{c_+}\le|y_j(w)|\le|w|^{c_-}\qquad\text{for }w\in\mathfrak A.
\end{equation}

Fix $i$ and abbreviate $S_z^{(i)},S_w^{(i)}$ to $S'_z,S'_w$.
On $\overline\D\times\mathfrak A$ define
\begin{equation}\label{bd:e50}
 \begin{aligned}
 X_z&=z^L,& Y_z&=(1-z^N)(1-z^{dL}),\\
 X_w&=y_i(w)^L,&
 Y_w&=\prod\limits_{\substack{1\le j\le b\\j\ne i}}(1-y_j(w)^N)(1-y_j(w)^{dL}).
 \end{aligned}
\end{equation}
On the scale \eqref{bd:e46}, separation gives $|z-y_j(w)|\ge c>0$
for $j\ne i$. By \eqref{bd:damp-limit} all factors of $S'_z,S'_w$
in \eqref{bd:e59} have limits in $[0,1]$.
For $\nu=z,w$, if $S'_\nu\not\to1$, some factor $B_m(a',b')$
has limit different from one. Hence for $m=N$ or $dL$,
\begin{equation}\label{bd:e53}
 (a')^m\to1,\qquad Y_\nu\to0,\qquad |X_\nu|\to1.
\end{equation}
Indeed, \eqref{bd:damp-limit} gives $(a')^m\to1$ and
$1-(a')^m$ divides $Y_\nu$. For $\nu=z$, $a'=z$. For $\nu=w$,
\eqref{bd:e49} gives
\[
 1\leftarrow |y_j(w)|^m\le|w|^{c_-N},\qquad
 1\ge |X_w|\ge |w|^{3c_+N}\to1.
\]
Thus the limits satisfy \eqref{bd:e22}.

Index the corrections in \eqref{bd:e24} by
$E\in\mathcal E=\{\{z\},\{w\},\{z,w\}\}$. At
$\theta\in\T$, $a=(y_i(\theta),\theta)$, $\ell=sr$, for $\epsilon>0$ write
\[
 \widetilde C_E=\prod_{\nu\in E}(1-S'_\nu)
       \bigl(T_E+O(\epsilon)\bigr)
\]
coefficientwise in $S'_z,S'_w$. By dilation and Taylor truncation in
the free disc variable and Stone--Weierstrass in the other variables,
take $T_E$ Laurent polynomial in $\theta,X_\nu$ for $\nu\in E$ and
polynomial in $\ell,X_\nu$ for $\nu\notin E$. Let $h$ bound the pole
orders in $X_z,X_w$. Choose an integer $J$ with
$c_-J>3c_+(h+1)$ and put
\begin{equation}\label{bd:e54}
 K_\nu=(1-Y_\nu)^J X_\nu^{-h-1}.
\end{equation}
By \eqref{bd:e50}, each term of $1-Y_z$ contains $z^N$ and each term
of $1-Y_w$ contains some $y_j(w)^N$. Therefore \eqref{bd:e49} gives
\[
 |1-Y_\nu|\le C|\nu|^{c_-N},\qquad |X_\nu|\ge|\nu|^{3c_+N}
 \quad(\nu=z,w).
\]
Hence in \eqref{bd:e54} $K_z$ extends across $z=0$ and
\begin{equation}\label{bd:e56}
 |K_\nu|\le C_J|\nu|^{(c_-J-3c_+(h+1))N}\le C_J
 \qquad\text{on }\overline\D\times\mathfrak A.
\end{equation}

By \eqref{eq:bernstein} choose a Bernstein polynomial $b_p$ with $b_p(0)=0$ and
$\norm{b_p-\beta_p^0}_\infty\le1/p$. Then
\[
 \widehat T_E=b_p(sr)T_E\prod_{\nu\in E}X_\nu^{h+1}
\]
is a polynomial in $r,Z=X_z,W=X_w$, with positive $X_\nu$-powers
for $\nu\in E$. Set $y=y_i(w)$ and substitute $\theta=w$ in its
Laurent coefficients. We work on $\mathfrak A$, where each of the
finitely many powers of $w$ that occur is bounded and holomorphic.
Treating $S'_z,S'_w$ as indeterminates, we estimate their coefficients
separately.

Let $h'\ge1$ bound the degrees in $r$ for all $E$ and take
$0<\sigma<1/(4h'+4)$. In each monomial $r^mZ^jW^l$ we have
$1\le m\le h'$ and $j+l\ge1$. Replace $r^m$ by $B_+^{2m}$ if
$j>0$ and by $B_-^{2m}$ otherwise, as in Proposition~\ref{bd:lift}.
Denote the resulting polynomial in $S'_z,S'_w$ by $T_{E,N}^*$.
By \eqref{bd:e36}, each exponent $q$ in $B_{M,N}^{2m}$ satisfies
\[
 \frac{\sigma N}{M}\le 2j_0\le q\le 2h'j_1\le h'\sigma N<\frac N4.
\]
The exponents of $(z,y)$ are $(Lj-q,Ll+q)$ or $(Lj+q,Ll-q)$,
respectively. Both are at least $\sigma N/M$. Hence $T_{E,N}^*$ is
holomorphic near $\overline\D\times\mathfrak A$ and vanishes for
$sz=0$, since $b_p(0)=0$.

Write $B=B_{M,N}$. For the absolute coefficient sum we have
\[
 \norm B_1=O_M(1),\qquad
 \norm{(1-u)B(u)}_1=\frac{2}{j_0\log M}=O_{M,\sigma}(N^{-1}).
\]
In multiplying by $z-y$, use $z(1-y/z)$ for $B_+$ and
$-y(1-z/y)$ for $B_-$. This applies the second estimate to one
factor of $B_\pm^{2m}$ and leaves both exponents at least $\sigma N/M$.
Since $S'_z,S'_w$ are uniformly bounded by Proposition~\ref{bd:damp},
\[
 (1+N|z-y|)|T_{E,N}^*|
 \le C_{p,M}|zy|^{\sigma N/M}
 \le C_{p,M}|zw|^{\delta_M N},\qquad \delta_M=c_-\sigma/M,
\]
by \eqref{bd:e49}. Here and below the constants may also depend on the
fixed coefficient approximations and $\sigma$. By \eqref{bd:e56},
\begin{equation}\label{bd:e57}
 \begin{aligned}
 F_N&=\sum\limits_{E\in\mathcal E}T_{E,N}^*
       \prod\limits_{\nu\in E}(1-S'_\nu)K_\nu,\\
 |F_N|&\le\frac{C_{p,M}|zw|^{\delta_M N}}{1+N|z-y_i(w)|}.
 \end{aligned}
\end{equation}
Take $U_{i,N,s}$ to be the nonnegative Laurent part in $w$, preserving
continuity in $s$ and vanishing for $sz=0$. For $r_0<r_1\le|w|\le1$,
$r_1<1$, Cauchy's formula gives
\[
 |U_{i,N,s}-F_N|=
 \left|\frac{1}{2\pi\ii}\int\limits_{|\zeta|=r_0}
      \frac{F_N(z,\zeta)}{\zeta-w}\dd\zeta\right|
 \le \frac{C_{p,M}r_0^{1+\delta_M N}}{r_1-r_0}.
\]
By \eqref{bd:e57} on $|w|=r_1$ and the maximum principle,
\[
 \sup\limits_{|w|\le r_1,\,|z|\le1}|U_{i,N,s}|
 \le C_{p,M,r_1}\bigl(r_1^{\delta_M N}+r_0^{\delta_M N}\bigr)\to0.
\]
For $r_1\le|w|\le1$ combine \eqref{bd:e57} with the projection bound.

Fix $\epsilon$. On the scale \eqref{bd:e46}, $w$ tends to a point
of $\T$, so the Laurent coefficients converge to their boundary
values. For fixed $M$, $B_\pm\to H_M(\pm\sigma V)$ along the chosen
subsequence. With $x_\pm=\max(0,\mp\Rea V)$, the choice of sign above
gives $|Z_*^jW_*^l|\le\e^{-4x_\pm}$. Thus \eqref{bd:e58} yields
\[
 |Z_*^jW_*^l|\,
 \big|H_M(\pm\sigma V)^{2m}-r_*^m\big|
 \le\frac{C_{h',\sigma}}{\log M}\e^{(2h'\sigma-4)x_\pm}
 \le\frac{C_{h',\sigma}}{\log M}.
\]
Summing over the finitely many terms and using \eqref{bd:e56},
we may replace $T_{E,N}^*$ in \eqref{bd:e57} by
$\widehat T_E$ at $(r_*,Z_*,W_*)$ and the limiting coefficients
with limiting error at most $C_p/\log M$, uniformly in $A,V$.
As $M$ and then $p$ increase, $\widehat T_E$ stays bounded since
$|b_p|\le1+1/p$ and $h,J$ are fixed. If any $S'_\nu\to1$ for
$\nu\in E$, the term vanishes by \eqref{bd:e56}. Otherwise,
by \eqref{bd:e53}, for all $\nu\in E$,
\[
 |X_\nu|\to1,\qquad K_\nu X_\nu^{h+1}=(1-Y_\nu)^J\to1.
\]
Thus the term has the same limit as
$\beta T_E\prod_{\nu\in E}(1-S'_\nu)$. Since $u,v,\beta\in[0,1]$
and the degrees in \eqref{bd:e24} are fixed, the total error is
$O(\epsilon)$. Letting $\epsilon\downarrow0$ gives \eqref{bd:e52}.
\end{proof}

\begin{proof}[Proof of Theorem~\ref{bd:t3} at positive orders]
Fix the family \eqref{bd:e24} throughout \eqref{bd:limits}.
On the original path write $R_\upsilon=c_k+t_\upsilon\widetilde R_\upsilon$,
$\upsilon\in[0,1]$. By Lemma~\ref{bd:l4.1}\textup{(\ref{bd:l4.1:ii})}
and \eqref{bd:cross}, approximate the three corrections by Laurent
polynomials in $z,w$ with degrees in $u,v$ fixed. Denote their sum by
$C^0(\upsilon,z,w,u,v)$ and the maximum coefficient error by $\epsilon_0$.
For small $\epsilon_0$, \eqref{bd:e7} and \eqref{bd:e8} retain a fixed
margin. At $\upsilon=1$ the exact corrections vanish on $\Gamma$, so
for $(z,w)\in\Gamma$,
\begin{equation}\label{bd:e60}
 |C^0(1,z,w,u,v)|\le C_0\epsilon_0
\end{equation}
for $|u|,|v|\le K_0$, where $K_0$ bounds $S_z,S_w$.

In \eqref{bd:e28} take $(A,B)=(S_z,S_w)$ with $h$ bounding the pole
orders of $C^0$. For $0<\rho<1$ set
$c_\rho=\max_{|w|\le\rho,\,1\le i\le b}|y_i(w)|<1$.
By \eqref{bd:e41} and \eqref{bd:e59}, uniformly in $d'$,
\[
 \begin{aligned}
 \sup\limits_{|z|\le\rho,\,|w|\le1}|1-S_z|&\le C_p\rho^{N-\deg a_p},\\
 \sup\limits_{|w|\le\rho,\,|z|\le1}|1-S_w|&\le C_p c_\rho^{N-\deg a_p}.
 \end{aligned}
\]
Hence Lemma~\ref{bd:laurent} with $E_z=E_w=\T$ and parameters
$(\upsilon,d')$ gives
\[
 C_N^0(\upsilon,z,w)=C^0(\upsilon,z,w,S_z^\flat,S_w^\flat)
 \in\mathcal A^2,\qquad C_N^0(\upsilon,0,0)=0.
\]
For large $N$, $|S_z^\flat|,|S_w^\flat|\le K_0+1$. By the maximum
principle and fixed degrees,
$\norm{C_N^0}_{\overline\D^2}=\norm{C_N^0}_{\T^2}=O(1)$.
Lemma~\ref{bd:laurent} gives $C_N^0\to0$ locally uniformly and
the corresponding face limits.

Fix $\upsilon=1$, $d'=0$. For $s\in[0,1]$, $\ell=sr$, apply
Proposition~\ref{bd:lift} with error $\le1/p$ to the pair
\[
 \beta_p^0(\ell)\bigl(H_{a,\ell}(Z,W),\widetilde R_{a,\ell}(Z,W)-c_k\bigr)
\]
from \eqref{bd:insertion-parameters}, preserving vanishing at $s=0$.
Denote the traces by $J_{N,s}^0,V_{N,s}^0$ and set
$U_{N,s}=\sum_{i=1}^b U_{i,N,s}$ as in Lemma~\ref{bd:l12.3}.
Choose a common $\sigma$ in \eqref{bd:e36} for all these sums.

With superscript $(i)$ denoting evaluation at $y_i(w)$, use $E_0$
from \eqref{bd:e47} and $E_Q$ from Lemma~\ref{bd:l12.1} to define
\begin{equation}\label{bd:e61}
\begin{aligned}
 t^*_{N,s}&=q(z,w)\exp(J_{N,s}^0)
 \prod\limits_{i=1}^b \big(E_0^{(i)} E_Q^{(i)}\big),\\
 R^*_{N,s}&=R+C_N^0(1,z,w)+V_{N,s}^0+U_{N,s}.
\end{aligned}
\end{equation}
By \eqref{bd:e47},
\[
 t=q\prod_{i=1}^b(z-y_i(w))\mid t^*_{N,s},\qquad R^*_{N,s}(0,0)=c_k.
\]
Lemmas~\ref{bd:l11.1}, \ref{bd:l12.1} and \ref{bd:l12.2} factor
the remaining product continuously in $s$ into a polynomial satisfying
\eqref{bd:weak} and a zero-free factor. Put
$(t_N,R_N)=(t^*_{N,1},R^*_{N,1})$. On compact subsets of $\D^2$,
\[
 E_0^{(i)}-(z-y_i(w))\to0,\quad E_Q^{(i)}\to1,\quad
 (J_{N,s}^0,V_{N,s}^0,U_{N,s},C_N^0)\to0.
\]
This gives the local limit $(t,R)$.

Let $z,w,s$ vary in \eqref{bd:limits}. On interior compacta local
convergence preserves the margin. At a boundary limit, first suppose
$\min_{1\le i\le b}N|z-y_i(w)|\to\infty$. By Lemmas~\ref{bd:l12.1},
\ref{bd:l12.2}, \ref{bd:l12.3} and Proposition~\ref{bd:lift},
\[
 \begin{aligned}
 E_0^{(i)}E_Q^{(i)}
   &=(z-y_i(w))S_{z,i}S_{w,i}+O(\frac{1}{p})+o_{p,M}(1),\\
 (J_{N,s}^0,V_{N,s}^0,U_{N,s})&\to0.
 \end{aligned}
\]
Indeed the first error follows from the $2/p$ bound in
Lemma~\ref{bd:l12.1}\textup{(\ref{bd:l12.1:ii})} and boundedness
in \eqref{bd:e59}. Thus \eqref{bd:e61} gives
\begin{equation}\label{bd:away}
 t^*_{N,s}=tS_zS_w+o(1),\qquad
 R^*_{N,s}=R+C_N^0(1,z,w)+o(1).
\end{equation}
For a limit in $\Gamma$, $t\to0$ and $R^*_{N,s}=O(1)$, so the row
tends to $x$. Otherwise Lemma~\ref{bd:l1.2} gives
$\min_{1\le j\le b}|z-y_j(w)|\ge c>0$. By \eqref{bd:damp-limit}
and the bounds after \eqref{bd:e60}, the limits satisfy
\[
 (S_z,S_w)\to(u,v)\in[0,1]^2,\qquad
 \lim |z|<1\Rightarrow u=1,\quad
 \lim |w|<1\Rightarrow v=1.
\]
Hence \eqref{bd:e7} and \eqref{bd:e8} give the margin.

Now let $N|z-y_i(w)|$ stay bounded along a subsequence. Separation
makes $i$ unique. Use \eqref{bd:e46} with limit $a\in\Gamma$
and $u,v,\ell,\beta$ as in Lemma~\ref{bd:l12.3}. By
Lemma~\ref{bd:l12.2}, \eqref{bd:monic} and the other branch estimates,
\[
 \begin{aligned}
 E_0^{(i)}&\to\ell\frac{\lambda_{a,\ell}}{b_{\partial}(a)}(Z_*-W_*),\\
 q(z,w)\prod\limits_{\substack{1\le j\le b\\j\ne i}} E_0^{(j)}E_Q^{(j)}
 &\to uv\,\partial_z t(a)=uv\alpha(a)b_{\partial}(a).
 \end{aligned}
\]
By Proposition~\ref{bd:lift} and \eqref{bd:e52}, \eqref{bd:e60},
using $R(a)=c_k$ and $\epsilon_0\to0$,
\[
 \begin{aligned}
 J_{N,s}^0&\to\beta H_{a,\ell}(Z_*,W_*),\\
 R^*_{N,s}&\to c_k+\beta\bigl(
 \widetilde{\mathcal R}_{a,\ell}(u,v;Z_*,W_*)-c_k\bigr).
 \end{aligned}
\]
If $\ell=0$, boundedness of $E_Q^{(i)}$ gives $t^*_{N,s}\to0$, so
the row tends to $x$. If $\ell>0$, then $sr_*\ge1/p$ eventually and
$\beta=1$. Thus Lemma~\ref{bd:l12.1}\textup{(\ref{bd:l12.1:iii})}
gives $E_Q^{(i)}\to Q_{a,\ell}(Z_*,W_*)$. Multiplying yields
\begin{equation}\label{bd:e62}
 (t^*_{N,s},R^*_{N,s})\to
 (uv\widetilde t_{a,\ell},\widetilde{\mathcal R}_{a,\ell}(u,v))
 (Z_*,W_*).
\end{equation}
Since \eqref{bd:e22} holds, Proposition~\ref{bd:p9.1}\textup{(\ref{bd:p9.1:ii})}
gives the margin.

Decrease $s$ from one to zero in \eqref{bd:e61}. Then
$J_{N,0}^0=V_{N,0}^0=U_{N,0}=0$ and each $H_{\pm,0},H_{Q,0}$ has
the form $P_{e',m}$. Decrease $e_N,e$ simultaneously to zero,
keeping $D_m$ and the remainder fixed. By \eqref{bd:pe-error},
\[
 \left|P_{e',m}(z,y)D_m(z,y)D_m(y,z)-B_m(z,y)B_m(y,z)\right|
 \le 2(D_p^*)^2\max\{e_N,e\}
\]
for $0\le e'\le\max(e_N,e)$. The bound tends to zero in
\eqref{bd:limits}, and Lemma~\ref{bd:l11.1} applies even at $e'=0$.
There, increase $d'$ from zero to one in \eqref{bd:e41} along
\[
 \big(tS_zS_w,\ R+C_N^0(1,z,w)\big).
\]
Both segments satisfy \eqref{bd:away} throughout $\overline\D^2$,
so uniformity in $d'$ in \eqref{bd:damp-limit} gives the same margin.

At $d'=1$ fix the multipliers in \eqref{bd:e59} and decrease
$\upsilon$ from one to zero along
\[
 \big(t_\upsilon S_zS_w,\ R_\upsilon+C_N^0(\upsilon,z,w)\big).
\]
By Proposition~\ref{bd:damp}, \eqref{bd:damp-limit} holds on the
closed bidisc. From \eqref{bd:e59},
\[
 S_z\to u\ne1\ \Longrightarrow\ |z|\to1,\qquad
 S_w\to v\ne1\ \Longrightarrow\ |w|\to1.
\]
Thus \eqref{bd:e7} and \eqref{bd:e8} give a uniform margin.
The fixed circle factors and \eqref{bd:strict} for $Q_\upsilon$
give \eqref{bd:weak} for the product. The remainder stays equal
to $c_k$ at the origin.

Reverse the four segments, each parametrized linearly on a quarter
of $[0,1]$. Write $a(v)$ for the scalar multiplying $\Delta$, the normalized units and
the polynomial factors. If $h_*\ne0$ is the value at zero of the
fixed additional unit, then $a(v)=4v\tau_{4v}h_*$ on $[0,1/4]$. Hence
\[
 \widehat\tau_v=
 \begin{cases}
  4\tau_{4v}h_*,&0\le v\le\frac{1}{4},\\
  \frac{a(v)}{v},&\frac{1}{4}<v\le1
 \end{cases}
\]
is continuous and nonzero. This gives \eqref{bd:e4} and
\eqref{bd:e5}, hence $(t_N,R_N)\in\Y_k$.

On compact subsets of $\mathcal W\cap\{A\ne0\}$ in \eqref{bd:e13},
the branch parametrized by $a$ satisfies
\[
 y_i(w)=\zeta\e^{-\frac{V}{N}},\qquad \xi=\zeta,\qquad
 N|z-y_i(w)|=2N|\zeta\sinh(\frac{V}{N})|=O(1).
\]
Since the other branches stay separated, \eqref{bd:e46} applies with
$A=\zeta^L$. Uniformly $r_*\to1$, and $|Z_*|,|W_*|<1$ imply
$u=v=1$ by \eqref{bd:e22}. Thus \eqref{bd:e62} at $s=1$ gives
\begin{equation}\label{bd:fixed-limit}
 (t_N,R_N)(Z_\zeta(V))=
 (\widetilde t_{a,1},\widetilde R_{a,1})(A\e^{2V},A\e^{-2V})+o(1),
 \qquad a=a(\eta),
\end{equation}
uniformly over all roots, including transition arcs, by compactness
and continuity in $a$.

For the given partition, Proposition~\ref{bd:p9.1} gives
$0<\lambda_*\le\lambda\le\lambda^*$ and $\norm G_\infty\le K$
for $G=Q\exp H$ throughout the sequence. By Schwarz's lemma,
\[
 G(0,0)=1\quad\Longrightarrow\quad
 |G(A,A)-1|\le(K+1)|A|.
\]
Fix $0<c<\e^{-3}$ with $(K+1)c\le1/2$.

Take increasing compact exhaustions $K_j$ of $\D^2$ and $L_j$ of
$\mathcal W\cap\{A\ne0\}$ with $\{|A|=c,\,|V|\le1\}\subset L_1$.
For family $j$ let $E_N$ denote the difference in \eqref{bd:fixed-limit}.
Choose the coefficient errors small, then $p,M,N=N_j$
successively large, with $N_j>N_{j-1}$, $N_0=0$, so that all four
segments have a strict margin and
\[
 \norm{(t_N-t,R_N-R)}_{K_j}<1/j,\qquad
 \sup_{\substack{(A,V)\in L_j\\ \zeta^L=A}} |E_N|<1/j.
\]
Otherwise, along successive subsequences in \eqref{bd:limits},
compactness of the points and bounded parameters would give a
limiting row outside $U$ or a limiting error at least $1/j$, contrary
to the preceding estimates. Proposition~\ref{bd:p9.1}\textup{(\ref{bd:p9.1:iii})}
and \eqref{bd:e20} now give \eqref{bd:e14} on compact subarcs.

On $|A|=c$, \eqref{bd:fixed-limit} and Cauchy's coefficient formula
in $V$ give, uniformly in the roots,
\[
 \begin{aligned}
 \sup\limits_{|V|\le1}|t_N(Z_\zeta(V))|
 &\le 2c\e^2\lambda^*K+o(1),\\
 \left.\partial_V t_N(Z_\zeta(V))\right|_{V=0}
 &=4A\alpha(a)\lambda_{a,1}G_{a,1}(A,A)+o(1).
 \end{aligned}
\]
The derivative has modulus at least $2c\lambda_*-o(1)$.
Thus \eqref{bd:e15} holds for large $N=N_j$ with
$B=\max\limits(1+2c\e^2\lambda^*K,\frac{1}{c\lambda_*})$.
\end{proof}

\section{Unbounded division constants on the bidisc}\label{bd:common}

\subsection{Boundary values of the quotient}\label{bd:s5}

For a nonempty compact convex set $K\subset\C$, put
$h_K(a)=\max_{w\in K}\Rea(aw)$, $a\in\C$. A function $J\in H^\infty(\D)$
satisfies the constraint $K$ on an open arc $I\subset\T$ if
\begin{equation}\label{bd:e9}
 J^*(\eta)\triangleq\lim\limits_{r\uparrow1}J(r\eta)\in K
 \quad\text{for almost every }\eta\in I.
\end{equation}

\begin{prop}\label{bd:p5.1}
Let $\{K_\nu\}_{\nu\in A}$ be a nonempty family of nonempty compact convex
subsets of $\C$. Divide $\T$ into three equal open arcs $I_1,I_2,I_3$
in counterclockwise order, omitting their endpoints. Suppose that for
every $(\nu_1,\nu_2,\nu_3)\in A^3$ some $J\in H^\infty(\D)$ satisfies
the constraint $K_{\nu_j}$ on $I_j$ for $1\le j\le3$. Then
$\bigcap_{\nu\in A}K_\nu\ne\varnothing$.
\end{prop}

\begin{proof}
If the intersection is empty, Helly's theorem
\cite[Theorems~1.3.2 and~1.3.3]{Matousek} gives three members,
possibly repeated, with
\[
 K_1\cap K_2\cap K_3=\varnothing
 \quad\Longrightarrow\quad
 0\notin (K_1\times K_2)-\{(w,w):w\in K_3\}.
\]
Strict separation gives $a_1,a_2\in\C$, $a_3=-a_1-a_2$, with
\begin{equation}\label{bd:e10}
 \sum\limits_{j=1}^3 h_{K_j}(a_j)
 =\sup\limits_{\substack{w_j\in K_j\\1\le j\le3}}
 \Rea\bigl(a_1(w_1-w_3)+a_2(w_2-w_3)\bigr)<0.
\end{equation}
By continuity of the support functions, perturb $a_1,a_2$ to be $\R$-linearly independent,
keeping $a_3=-a_1-a_2$ and \eqref{bd:e10}. Order the pairs
$(a_j,K_j)$ counterclockwise by $\arg a_j$. Since the centroid is $0$,
\[
 \pi\alpha_j=\arg(a_j/a_{j-1})\in(0,\pi),\qquad
 a_0=a_3,\qquad \sum\limits_{j=1}^3\alpha_j=2.
\]
For the initial points $\e^{\ii\theta_j}$ of $I_j$ put
\[
 f(z)=cz\prod\limits_{j=1}^3
 (1-\e^{-\ii\theta_j}z)^{-\alpha_j}
\]
with principal powers. By $\arg(1-\e^{\ii t})=(t-\pi)/2$ for
$0<t<2\pi$, $\arg f^*$ has slope $1-\tfrac12\sum_{j=1}^3\alpha_j=0$
on each arc and jump $\pi\alpha_j$ at $\theta_j$. Choose $\arg c$
so that $f^*(I_j)\subset(0,\infty)a_j$. Since $\alpha_j<1$,
\[
 |1-r\e^{\ii t}|^2\ge r|1-\e^{\ii t}|^2
 \quad\Longrightarrow\quad |f(r\eta)|\le |f^*(\eta)|,\qquad f^*\in L^1(\T).
\]
Write $\int_{I_j}f^*\dd m_\T=b_ja_j$, $b_j>0$. By dominated convergence
and the mean value formula,
\[
 0=f(0)=\sum\limits_{j=1}^3 b_j a_j
 =(b_1-b_3)a_1+(b_2-b_3)a_2,
\]
so $b_1=b_2=b_3$. Rescale $c$ to make $b_j=1$. Homogeneity gives
\begin{equation}\label{bd:e11}
 \sum\limits_{j=1}^3\int\limits_{I_j}h_{K_j}(f^*)\dd m_\T
 =\sum\limits_{j=1}^3 h_{K_j}\left(\int\limits_{I_j}f^*\dd m_\T\right)
 =\sum\limits_{j=1}^3 h_{K_j}(a_j).
\end{equation}
For the corresponding $J$, $|f(r\eta)J(r\eta)|\le
\norm J_\infty |f^*(\eta)|$. Hence \eqref{bd:e9}, \eqref{bd:e10}
and \eqref{bd:e11} imply
\[
 0=\Rea((fJ)(0))=\Rea\int\limits_\T f^*J^*\dd m_\T
 \le\sum\limits_{j=1}^3\int\limits_{I_j}h_{K_j}(f^*)\dd m_\T<0.
 \qedhere
\]
\end{proof}

\begin{lemma}\label{bd:l7.1}
For test data $Y$ in Theorem~\ref{bd:t3}, let $X'$ be the
corresponding row. On $\mathcal W$ in \eqref{bd:e13} put $Z=A\e^{2V}$,
$W=A\e^{-2V}$ and $s=t'(Z,W)$ if $Y=(t',R')$, or $s=0$ if $k=0$.
Suppose a holomorphic column $H$ on $\mathcal W$ satisfies
\[
 \norm H_\infty\le C,\qquad X'(Z,W)H=1,\qquad
 s^k\mid E\triangleq H_2-\Ps(s)\quad\text{on }\{A\ne0\}.
\]
Then $E/s^k$ extends holomorphically to $\mathcal W$ and is constant
on $A=0$ with value $D'\in K(Y)$.
\end{lemma}

\begin{proof}
For $k\ge1$ write
\[
 \begin{aligned}
 t'(Z,W)&=\tau'(Z-W)U(Z,W), & U(0,0)&=1,\\
 B(V)&=2\tau'\sinh(2V), & s&=AB(V)U(Z,W).
 \end{aligned}
\]
The simple zeros $V=\ii\pi l/2$, $l\in\Z$, of $B$ give constant
graphs satisfying \eqref{eq:roots} by divisibility off $A=0$.
For $n\ge1$ take the radius in \eqref{bd:e13} and the rectangles
\[
 \varrho(V)=\e^{-2|\Rea V|},\qquad
 D_n=\left\{|\Rea V|<n,\ |\Ima V|<\frac{\pi}{4}+\frac{n\pi}{2}\right\}.
\]
On $\partial D_n$,
\[
 \begin{aligned}
 |B(V)|^2&=4|\tau'|^2\bigl(\sinh^2(2\Rea V)+\sin^2(2\Ima V)\bigr),\\
 \varrho(V)|B(V)|&\ge|\tau'|
 \begin{cases}
 1-\e^{-4n}&\text{on the vertical sides},\\
 1+\e^{-4|\Rea V|}&\text{on the horizontal sides}.
 \end{cases}
 \end{aligned}
\]
Thus \eqref{eq:rigidity-bound} holds. Lemma~\ref{lem:rigid} applied
to the bounded $E$ gives $E/s^k\in\mathcal O(\mathcal W)$ with
$(E/s^k)(0,V)=D'$. For $k=0$ use Liouville's theorem on $H_2(0,\cdot)$.

Consider right inverses $L$ of $X'(Z,W)$ satisfying
\[
 \norm L_\infty\le C,\qquad
 L_2-\Ps(s)=s^k Q,\qquad Q\in\mathcal O(\mathcal W),\quad Q(0,V)=D'.
\]
This convex family contains $H$ and is compact by Montel's theorem and
Lemma~\ref{lem:quotient}. Since $T(A,V)=(-A,V+\ii\pi/2)$ preserves
$(Z,W)$, $L\mapsto L\circ T$ is a continuous affine self-map.
The Markov--Kakutani theorem \cite[Theorem~1]{Kakutani} gives
$L=L\circ T$. For $ZW\ne0$,
\[
 V=\frac14\log\frac{Z}{W},\qquad A=Z\e^{-2V},\qquad
 |A|\e^{2|\Rea V|}=\max\{|Z|,|W|\}<1.
\]
Changing the logarithm by $2\pi\ii$ gives $T$. Hence $L$ descends
to $(\D\setminus\{0\})^2$ and extends by \cite[Theorem~1.6.1]{Lebl}
to $G'$ on $\D^2$ with $X'G'=1$ and $\norm{G'}_\infty\le C$.

For $k\ge1$, $\partial_Zt'(0,0)=-\partial_Wt'(0,0)=\tau'\ne0$, so
$\{ZW=0\}\cap\{t'=0\}$ is discrete. Hartogs' theorem
\cite[Corollary~2.1.5]{Lebl} extends $J'=(G'_2-\Ps(t'))/(t')^k$
across this set. For $k=0$ take $J'=G'_2$. In either case
$J'(Z,W)=Q(A,V)$, so $D'=J'(0,0)\in K(Y)$.
\end{proof}

\begin{prop}\label{bd:p7.2}
Let $G_N,J_N$ solve \eqref{bd:e6} for the data of Theorem~\ref{bd:t3}.
A subsequence converges locally uniformly to a solution $G,J$ for the
original data with $\norm J_M<\infty$. For each assigned open arc $I_i$
with parametrization $a$ and test data $Y_i=(t_i',R_i')$ or
$Y_i=R_i'$ at order zero, set $K_i=K(Y_i)$. Then
\begin{equation}\label{bd:e17}
 \lim_{\zeta\to\eta,\ |\zeta|<1}\dist(J(a(\zeta)),K_i)=0
 \qquad\text{for every }\eta\in I_i.
\end{equation}
\end{prop}

\begin{proof}
By Proposition~\ref{bd:l3.1}, $(G_N,J_N)\to(G,J)$ locally uniformly
along a subsequence. Put $\rho_N=c^{1/L}$ with $L$ from \eqref{bd:e13}
and $c$ from Theorem~\ref{bd:t3}\textup{(\ref{bd:t3:iii})}, taking
$c=\e^{-4}$ if $k=0$. For $k\ge1$, $|\zeta|=\rho_N$,
Theorem~\ref{bd:t3}\textup{(\ref{bd:t3:i})} gives
$t_N(a(\zeta))=0$. Thus, with $a_{N,\zeta}=\partial_V(t_N\circ Z_\zeta)(0)$,
\begin{equation}\label{bd:e16}
 [V^k]\bigl((G_{N,2}-\Ps(t_N))\circ Z_\zeta\bigr)
 =a_{N,\zeta}^kJ_N(a(\zeta)).
\end{equation}
Cauchy's estimate on $|V|=1$ and \eqref{bd:e15}, \eqref{bd:e16} give
\[
 \sup\limits_{|\zeta|=\rho_N}|J_N(a(\zeta))|
 \le C_1\triangleq B^k\left(C+\sum\limits_{j=0}^{k-1}|D_j|B^j\right).
\]
Take $C_1=C$ if $k=0$. By Remark~\ref{bd:geometry}, for large $N$
the boundary of $\{|z|\le\rho_N\}$ in $\Sigma$ consists of the
circles $a(\rho_N\T)$. Hence the maximum principle gives
\[
 \norm{J_N}_{M\cap\{|z|\le\rho_N\}}\le C_1
 \quad\Longrightarrow\quad \norm J_M\le C_1.
\]

Fix a compact subarc $E\subset I_i$. Put $j_N=J_N\circ a$,
$j=J\circ a$, $q=\lfloor\sqrt L\rfloor$, $\theta_N=2\pi q/L$ and
\begin{equation}\label{bd:weights}
 \mathcal J_N(\eta)=\frac{1}{\theta_N}\int\limits_0^{\theta_N}
 j_N(\rho_N\eta\e^{\ii\theta})\dd\theta,\qquad \eta\in\T.
\end{equation}
For any $\eta_N\in E$, pass to a subsequence with
$\beta_i(a(\eta_N))\eta_N^L\to\omega\in\T$. In \eqref{eq:rootsum}
take $n=L$, $(U,W)=(A,V)$, so $A=\omega\e^\sigma$ and
$\xi_l=\eta_N\e^{(\sigma+2\pi\ii l)/L}$. Uniformly for
$0\le l\le q$ and $\sigma$ in compact sets,
\[
 \eta_l'=\frac{\xi_l}{|\xi_l|},\qquad
 |\eta_l'-\eta_N|\le\frac{|\Ima\sigma|+2\pi q}{L}\to0,\qquad
 \beta_i(a(\eta_l'))\xi_l^L\to A.
\]
Thus $\eta_l'$ stay in a compact subarc of $I_i$. Since $|\xi_l^L|=|A|$,
by \eqref{bd:e14} we obtain, uniformly in $l$ on compact sets,
\[
 (t_N,R_N)\circ Z_{\xi_l}\to (t_i',R_i')(Z,W),
 \qquad Z=A\e^{2V},\quad W=A\e^{-2V},
\]
retaining only $R_N$ for $k=0$.

Set $s=t_i'(Z,W)$ for $k\ge1$, $s=0$ for $k=0$.
For any $l=l(N)$, Montel's theorem on the cover gives subsequential
convergence of $G_N\circ Z_{\xi_l}$. In \eqref{bd:e6} the divisors
converge to $s^k\not\equiv0$, so Lemma~\ref{lem:quotient} gives
convergence of $J_N\circ Z_{\xi_l}$ along the same subsequence.
Hence both families are locally uniformly bounded in $N,l$.
By Lemma~\ref{lem:arcs}, the averages of $(G_N,J_N)\circ Z_{\xi_l}$
converge along a subsequence to $(H,\mathcal Q)$ on
$\mathcal W\cap\{A\ne0\}$. For $k\ge1$ the error in factoring
$s^k$ out of the average is bounded by
\[
 \max\limits_{0\le l<q}|(t_N\circ Z_{\xi_l})^k-s^k|
 \max\limits_{0\le l<q}|J_N\circ Z_{\xi_l}|=o(1).
\]
Using the same estimate for $X_N,G_N$ gives, at every order,
\[
 \norm H_\infty\le C,\qquad X_i'(Z,W)H=1,\qquad
 H_2-\Ps(s)=s^k\mathcal Q,
\]
where $X_i'$ is the test row. By \cite[Theorem~1.6.1]{Lebl} and
Lemma~\ref{bd:l7.1}, $H,\mathcal Q$ extend across $A=0$ with
$\mathcal Q(0,0)\in K_i$.

Since $Z_{\xi_l}(0)=a(\xi_l)$, \eqref{eq:contour}, \eqref{bd:weights}
and Cauchy's formula give along this subsequence
\[
 \lim\limits_{N\to\infty}\mathcal J_N(\eta_N)
 =\frac{1}{2\pi\ii}\int\limits_{|A|=c}\mathcal Q(A,0)\frac{\dd A}{A}
 =\mathcal Q(0,0)\in K_i.
\]
Consequently $\sup_{\eta\in E}\dist(\mathcal J_N(\eta),K_i)\to0$.
By Proposition~\ref{bd:l3.1}, $K_i$ is compact and convex. Since
$j_N\to j$ locally uniformly and $\norm{j_N}_{\rho_N\T}\le C_1$,
Lemma~\ref{lem:short-arcs} applied to \eqref{bd:weights} gives \eqref{bd:e17} on
$\operatorname{int}_{\T} E$, hence on $I_i$.
\end{proof}

\subsection{Common Taylor coefficients on all branches}\label{bd:s8}

\begin{theorem}\label{bd:t4}
Assume Hypothesis~\ref{hyp:bd}. Given any sequence of rows
$c_0=x,c_1,c_2,\ldots$, there is a sequence of scalars $D_0,D_1,\ldots$
such that for every
$k\ge0$ and all data in $\X_k$, \eqref{bd:e6} is solvable with
$\Ps(t)=\sum\limits_{j=0}^{k-1}D_jt^j$.
\end{theorem}

\begin{proof}
Hypothesis~\ref{hyp:bd} gives the case $k=0$. Assume the result at
order $k$. For small $\tau>0$ the regular path
$t_s=s\tau\Delta$, $\widetilde R_s=0$ of order $k+1$ has a uniform
margin, since
\[
 \norm{\Phi_{<k+1}(t_s)-x}_\infty
 \le\sum\limits_{j=1}^k |c_j|(2\tau)^j\to0.
\]
Thus $\Y_k^\circ\ne\varnothing$ by Proposition~\ref{bd:l3.1}.
For each $Y\in\Y_k^\circ$, $K(Y)$ is compact and convex by
Proposition~\ref{bd:l3.1} and nonempty by induction.

Assign any $Y_1,Y_2,Y_3\in\Y_k^\circ$ to the three equal arcs of
the diagonal circle. Apply Theorem~\ref{bd:t3} to the path above
and solve \eqref{bd:e6} for the resulting data in $\Y_k$ by induction.
Proposition~\ref{bd:p7.2}, \eqref{bd:e17} and Fatou's theorem
\cite[Theorem~11.32]{Rud} give \eqref{bd:e9} for
\[
 j=J|_{\mathrm{diag}}\in H^\infty(\D),\qquad
 j^*(\eta)\in K(Y_i)\quad\text{a.e. on }I_i,\quad 1\le i\le3.
\]
Therefore, by Proposition~\ref{bd:p5.1},
\[
 K_*=\bigcap\limits_{Y\in\Y_k^\circ}K(Y)\ne\varnothing.
\]
Since $K_*$ is compact, choose $D=D_k\in\partial K_*\subset K_*$. For $k\ge1$,
Theorem~\ref{bd:t2} and Proposition~\ref{bd:l3.1} give
\[
 Y_j\in\Y_k^\circ,\quad Y_j\to Y\in\Y_k,\quad D\in K(Y_j)
 \quad\Longrightarrow\quad D\in K(Y)
\]
for every $Y\in\Y_k$. For $k=0$, $\Y_0^\circ=\Y_0$.

Fix data in $\X_{k+1}^\circ$. For every assignment,
Theorem~\ref{bd:t3} gives data in $\Y_k$, so we can solve
\eqref{bd:e6} with
\begin{equation}\label{bd:e18}
 J_N(0,0)=D.
\end{equation}
For $n\ge1$ choose $w_n\notin K_*$ with $|w_n-D|<1/n$ and
$Y_n\in\Y_k^\circ$ with $w_n\notin K_n=K(Y_n)$. Strict separation
gives $\ell_n\in\T$ with
\begin{equation}\label{bd:support}
 \max\limits_{w\in K_n}\Rea\bigl(\ell_n(w-D)\bigr)
 <\Rea\bigl(\ell_n(w_n-D)\bigr)\le|w_n-D|<1/n.
\end{equation}
Assign $Y_n$ to both semicircles cut out by $z=\pm1$ on each
boundary circle. For fixed $n$, let $N\to\infty$. By \eqref{bd:e18}
and Proposition~\ref{bd:p7.2} we obtain a solution
$G^{(n)},J^{(n)}$ for the original data with
\[
 J^{(n)}(0,0)=D,\qquad \norm{J^{(n)}}_M<\infty.
\]
For $\lambda>0$ the function
\[
 u_\lambda=\Rea\bigl(\ell_n(J^{(n)}-D)\bigr)-1/n
              -\lambda\log\frac{4}{|1-z^2|}
\]
is harmonic in the interior of $\Sigma$. By \eqref{bd:e17},
\eqref{bd:support} and boundedness of $J^{(n)}$,
\[
 \limsup\limits_{p\to a}u_\lambda(p)\le
 \begin{cases}
 0&\text{if }z(a)\ne\pm1,\\
 -\infty&\text{if }z(a)=\pm1,
 \end{cases}
 \qquad a\in\partial\Sigma.
\]
The maximum principle gives $u_\lambda\le0$ on every component.
Letting $\lambda\downarrow0$ yields
\begin{equation}\label{bd:arc-bound}
 \Rea\bigl(\ell_n(J^{(n)}-D)\bigr)\le1/n\qquad\text{on }M.
\end{equation}

By Proposition~\ref{bd:l3.1}, pass to a subsequence with
$\ell_n\to\ell\in\T$ and $(G^{(n)},J^{(n)})\to(G,J)$ locally uniformly.
The limit solves \eqref{bd:e6}, and \eqref{bd:arc-bound} gives
\[
 \Rea(\ell J)\le\Rea(\ell D)\quad\text{on }M,\qquad J(0,0)=D.
\]
Thus $J=D$ on the diagonal by the harmonic maximum principle and
the open mapping theorem. By Lemma~\ref{bd:l1.2}, every component
of the normalization of $\{Q_1=0\}\cap\D^2$ maps to a curve meeting
the diagonal. At a preimage of the intersection $\Rea(\ell J)$
again attains its maximum. Hence $J=D$ on $M$.

Write $t=qP$ as in \eqref{bd:monic}. By Remark~\ref{bd:geometry},
$\{P=\partial_zP=0\}$ lies over finitely many discriminant zeros
and is finite. Elsewhere on $M$ use local coordinates $(\xi,w)=(P,w)$.
Since $(J-D)|_{\xi=0}=0$, $(J-D)/P$ is holomorphic there and
extends over the exceptional set by Hartogs' theorem
\cite[Corollary~2.1.5]{Lebl}. As $q$ is zero-free,
\[
 t\mid J-D,\qquad G_2-\Psi_{<k+1}(t)=t^k(J-D)\in t^{k+1}\mathcal O(\D^2).
\]
Theorem~\ref{bd:t2} and Proposition~\ref{bd:l3.1} now give the
conclusion for all data in $\X_{k+1}$.
\end{proof}

\subsection{Two-point interpolation and failure of uniform division}\label{bd:s14}

Fix $k\ge1$ and $\Ph$ as in \eqref{eq:jets}. Let $F$ be a holomorphic
row near $\overline\D$ with $F(\overline\D)\subset U$.
For $b_1=0<b_2<1$ suppose that in local coordinates $s_j$ vanishing
at $b_j$, $j=1,2$,
\begin{equation}\label{bd:fixed-condition}
 F(\xi)=\Ph(s_j(\xi))+O((\xi-b_j)^k).
\end{equation}

\begin{lemma}\label{bd:both}
Suppose that $F$ also satisfies \eqref{bd:fixed-condition} at $-1,1$ in
coordinates $s_-,s_+$. Write $\mathcal B=\{-1,0,b_2,1\}$.
There exist a polynomial $L_0$, a row $R_0$ holomorphic near
$\overline\D$, and polynomial rows $U_0(y,\lambda)$ and
$S^\#(y,\lambda,p,\omega)$ with $\lambda\mid S^\#$ such that, for
$\sigma_{b_j}=s_j$, $\sigma_{\pm1}=s_\pm$ and $b\in\mathcal B$,
\begin{equation}\label{bd:base}
 \begin{aligned}
 t_{\mathrm{disc}}(y)&=\e^{L_0(y)}\prod\limits_{\beta\in\mathcal B}(y-\beta)
 =\sigma_b(y)+O((y-b)^{k+1}),\\
 V(y,\lambda)&=\Ph((1-\lambda)t_{\mathrm{disc}}(y))
             +((1-\lambda)t_{\mathrm{disc}}(y))^k R_0(y),\qquad V(y,0)=F(y).
 \end{aligned}
\end{equation}
Choose $\eta>0$ so that $F,R_0$ are holomorphic on $|y|\le1+2\eta$
and $F$ takes values in $U$ there. Put $u=(1-\lambda)(1-\omega)$
and $B_d=\{y:\dist(y,[-1,1])\le d\}$. For some $0<d<\eta$
the following rows have a uniform margin for $\lambda,\omega\in[0,1]$.
\begin{equation}\label{bd:e63}
 V(y,\lambda)+((1-\lambda)t_{\mathrm{disc}}(y))^k\lambda U_0(y,\lambda)
 \qquad(y\in B_d),
\end{equation}
\begin{equation}\label{bd:e64}
 V(y,\lambda)+(1-\lambda)^k S^\#(y,\lambda,1,0)
 \qquad(|y|\le1),
\end{equation}
\begin{equation}\label{bd:e66}
 \begin{aligned}
 W(y,\lambda,p,\omega)&=V(y,1-u)+(ut_{\mathrm{disc}}(y))^k\omega U_0(y,\omega)\\
    &\quad+u^kpS^\#(y,\lambda,p,\omega),\\
 (y,p)&\in(B_d\times\{1\})\cup(\mathcal B\times[0,1]).
 \end{aligned}
\end{equation}
\end{lemma}

\begin{proof}
Lemma~\ref{lem:deformation} gives \eqref{bd:base} and \eqref{bd:e63}.
For $h(y,\lambda)=F((1-\lambda)y)-V(y,\lambda)$,
$h(y,0)=h(y,1)=0$ since $F(0)=x$. By \eqref{eq:bernstein},
\[
 A_n=\frac{\mathcal P_n^{1,k}h}{(1-\lambda)^k},\quad
 \lambda\mid A_n,\quad
 V+(1-\lambda)^kA_n\to F((1-\lambda)y)
\]
uniformly on $\overline\D\times[0,1]$. Each $A_n$ is a polynomial in $\lambda$
with coefficients holomorphic near $\overline\D$. For large $n$,
truncating their Taylor series in $y$ gives a polynomial $S_0$
with $\lambda\mid S_0$ satisfying \eqref{bd:e64} in place of $S^\#(y,\lambda,1,0)$.

Let $W_0$ denote \eqref{bd:e66} with $S^\#$ replaced by $S_0$.
On the three-dimensional polyhedron
\[
 (([-1,1]\times\{1\})\cup(\mathcal B\times[0,1]))\times[0,1]^2
 \quad\text{in }(y,p,\lambda,\omega),
\]
put $D=\lambda u^kp(1-p+\omega)$. On $\{D=0\}$ we have
\[
 W_0=
 \begin{cases}
 V(y,\omega)+((1-\omega)t_{\mathrm{disc}}(y))^k\omega U_0(y,\omega)
       &\lambda=0,\\
 x &up=0,\\
 V(y,\lambda)+(1-\lambda)^kS_0(y,\lambda)&p=1,\ \omega=0.
 \end{cases}
\]
Hence $W_0\in U$ there by \eqref{bd:e63}, \eqref{bd:e64}.
Lemma~\ref{lem:shell} gives a polynomial $S_1$ with $W_0+DS_1\in U$
throughout the polyhedron. Thus
$S^\#=S_0+\lambda(1-p+\omega)S_1$ gives \eqref{bd:e64} and, by
compactness after decreasing $d$, \eqref{bd:e66}.
\end{proof}

\begin{lemma}\label{bd:paths}
Under the hypotheses of Lemma~\ref{bd:both}, put $d_N=2N+1$ and
$m_N=2d_N-2$. There exists $H>1$ such that, for all sufficiently
large $N$, there are paths $\widetilde\mu_N\in\mathcal A$,
$\widetilde R_N\in\mathcal A^2$ and finite Blaschke products $f_1,f_2$
of degree $d_N$, all depending continuously on
\[
 (\ell,\omega)\in\mathcal P=([1,H]\times\{0\})\cup(\{H\}\times[0,1]).
\]
The multiplier $\widetilde\mu_N$ is zero-free in $\D^2$ and
$f_j(0)\ne0$ for $j=1,2$. The rows $\widetilde X_N$ defined by
\begin{equation}\label{bd:e79}
 \begin{aligned}
\widetilde t_N
 &=(1-\omega)\widetilde\mu_N(z,w)(z-w)(1-z)^{m_N}
     \prod\limits_{j=1}^2(z-f_j(w)),\\
 \widetilde X_N&=\Ph(\widetilde t_N)+\widetilde t_N^k\widetilde R_N
 \end{aligned}
\end{equation}
have a uniform margin. There are holomorphic
maps $\iota_N\colon\D\to\D^2$ such that at $(\ell,\omega)=(1,0)$
\begin{equation}\label{bd:trace}
 \widetilde t_N\circ\iota_N\longrightarrow t_{\mathrm{disc}},\qquad
 \widetilde X_N\circ\iota_N\longrightarrow F
 \quad\text{locally uniformly on }\D.
\end{equation}
\end{lemma}

\begin{proof}
Take $t_{\mathrm{disc}},\eta,d$ from Lemma~\ref{bd:both}. For
$(z_0,w)\in\D^2$ set, with principal logarithms,
\begin{equation}\label{bd:log}
 P=\frac{1+z_0}{1-z_0},\quad Q=\frac{1+w}{1-w},\quad
 \tau=\log P-\log Q,\quad a_j=4\operatorname{arctanh} b_j.
\end{equation}
Then $\Rea P,\Rea Q>0$, $|\Ima\tau|<\pi$. Put
\[
 Y(\tau;\gamma,\nu)=\tanh\frac{\tau-\nu}{4\gamma},\qquad
 A_j(\gamma,\nu)=\exp(\nu+a_j\gamma).
\]
For $(z_0,w)=(\xi,-\xi)$,
$Y(\tau;1,0)=(\sqrt P-\sqrt Q)/(\sqrt P+\sqrt Q)=\xi$.
Write $a_*=a_2>0$, $a_1=0$. Choose $B>1+a_*$, $H>\max(1,\pi/d)$
and put $K=[1,5H]\times[-5BH,5BH]$. For $a,b\in\R$, $|b|\le\pi/4$,
\[
 |\tanh(a+\ii b)|^2=\frac{\sinh^2a+\sin^2b}{\sinh^2a+\cos^2b}
 \le1,\qquad |\tanh'(a+\ii b)|\le2.
\]
Hence $|Y|\le1$ on $\{|\Ima\tau|\le\pi\}\times K$, and for $\gamma\ge H$,
\begin{equation}\label{bd:e67}
 \dist(Y,[-1,1])\le\frac{|\Ima\tau|}{2\gamma}
 \le\frac{\pi}{2H}<\frac{d}{2}.
\end{equation}
In a complex neighborhood of
$\{|\Ima\tau|\le\pi\}\times K$, both $Y$ and
\[
 \mathcal J(\tau;\gamma,\nu)=
 \frac{t_{\mathrm{disc}}(Y(\tau;\gamma,\nu))}{\prod\limits_{j=1}^2(\e^\tau-A_j(\gamma,\nu))}
\]
are holomorphic. Moreover, $\mathcal J$ is zero-free and
\begin{equation}\label{bd:e68}
 |Y|\le 1+\eta,\qquad
 |\mathcal J|(1+\e^{\Rea\tau})^2\le C_1.
\end{equation}
Indeed, near $K$ take $\Rea\gamma>3/4$ and
$|\Ima\nu|+a_*|\Ima\gamma|<\pi/4$. The poles and zeros are given by
\[
 \begin{aligned}
 Y\text{ has a pole}&\iff\tau=\nu+(2h+1)2\pi\ii\gamma,\\
 Y=b_j&\iff\tau=\nu+a_j\gamma+4\pi\ii h\gamma,\\
 \e^\tau=A_j&\iff\tau=\nu+a_j\gamma+2\pi\ii h
 \end{aligned}
\]
for some $h\in\Z$. In the strip only the last two lines occur, with $h=0$.
Their simple zeros cancel, and $Y$ omits $\pm1$. Since $\Rea(1/\gamma)$
is bounded below by a positive constant,
\[
 \Rea\tau\to+\infty\ \Longrightarrow\ (Y,\mathcal J\e^{2\tau})\to(1,0),
 \qquad
 \Rea\tau\to-\infty\ \Longrightarrow\ (Y,\mathcal J)\to(-1,0)
\]
uniformly. Compactness on the remaining strip gives \eqref{bd:e68}
after shrinking the neighborhood.

For $(\gamma,\nu)\in K$ and $\varsigma\in\{-1,1\}$ put
\[
 y_*(Z)=Y\left(\log\frac{1+Z}{1-Z}-\varsigma\ii\frac{\pi}{2};\gamma,\nu\right),
 \qquad T_*(Z)=t_{\mathrm{disc}}(y_*(Z)).
\]
The function $y_*$ is jointly continuous in $Z\in\overline\D$ and
the parameters, with $|y_*|\le1$. The zeros of $T_*$ are
\[
 E=\{-1,1\}\cup
 \left\{\frac{\ii\varsigma A_j-1}{\ii\varsigma A_j+1}:1\le j\le 2\right\}.
\]
The zeros in $E\setminus\{\pm1\}$ are simple. At the endpoints
the exponential formula for $\tanh$ gives
$|T_*(Z)|\asymp|Z\mp1|^{1/(2\gamma)}$ uniformly. For
$\sigma_n=1-\exp(-n^2)$ set
\begin{equation}\label{bd:boundary}
 p(Z)=\prod\limits_{\zeta\in E}\left[(1-\bar\zeta Z)^{\frac{1}{n}}
 \left(\frac{1-\bar\zeta Z}{1-\sigma_n\bar\zeta Z}\right)^k\right],\quad
 B_*(Z)=\frac{p(Z)}{T_*(Z)^k}.
\end{equation}
Use principal powers, with $0^\alpha=0$ for $\alpha>0$. For fixed $n$,
both functions extend jointly continuously by zero at $E$, since
$k+1/n>\max\{k,k/(2\gamma)\}$.

By \eqref{bd:cutfactor} with $a=k$, $\theta=1$, uniformly,
\[
 p(Z)=\prod\limits_{\zeta\in E}|1-\bar\zeta Z|^{\frac{1}{n}}+o(1),
 \qquad \dist(p(Z),[0,1])=o(1).
\]
For $|Z|\le1$, $\lambda,\omega\in[0,1]$ with $\omega=0$ or
$\gamma\ge H$, take convergent subsequences of all parameters as
$n\to\infty$. In the limit,
\[
 \begin{array}{lll}
 Z\in E&\Longrightarrow y_*\in\mathcal B,\ p\in[0,1]
       &\text{by }\eqref{bd:boundary},\\
 Z\notin E,\ \omega=0&\Longrightarrow |y_*|\le1,\ p=1
       &\text{by }\eqref{bd:boundary},\\
 Z\notin E,\ \gamma\ge H&\Longrightarrow y_*\in B_d,\ p=1
       &\text{by }\eqref{bd:e67},\eqref{bd:boundary}.
 \end{array}
\]
Thus every limit of $W(y_*(Z),\lambda,p(Z),\omega)$ lies in $U$
by \eqref{bd:e64} and \eqref{bd:e66}. Fix such a large $n$ with a uniform margin.

For integers $N\ge2$ set $S_\pm=\{\e^{\pm jN}:1\le j\le N\}$,
$\mathcal S=S_-\cup S_+$ and
\[
 p_-(Q)=\frac{1}{N}\sum\limits_{v\in S_-}\frac{v}{Q+v},\qquad
 p_+(Q)=\frac{1}{N}\sum\limits_{v\in S_+}\frac{Q}{Q+v}.
\]
For $1\le\ell\le H$ set
\[
 d_\ell=\exp\bigl(-a_*(2H-\ell)\bigr),\qquad
 \mathcal S_1'=S_+,\qquad \mathcal S_2'=S_-,
\]
and define
\[
 \begin{array}{c|cc}
 j&\kappa_j&e_j\\ \hline
 1&d_\ell&1-d_\ell\\
 2&\e^{a_*\ell}&\e^{2Ha_*}-\e^{a_*\ell}.
 \end{array}
\]
These positive coefficients are continuous in $\ell$. Set
\begin{equation}\label{bd:split-targets}
 \begin{gathered}
 A_j=\kappa_j+\frac{e_j}{N}\sum_{v\in\mathcal S_j'}\frac{v}{Q+v},
 \qquad j\in\{1,2\},\\
 A_1=1-(1-d_\ell)p_+,\qquad
 A_2=\e^{a_*\ell}+(\e^{2Ha_*}-\e^{a_*\ell})p_-,\\
 \nu=\log A_1,\qquad
 \gamma=\frac{\log A_2-\log A_1}{a_*}.
 \end{gathered}
\end{equation}
For $\Rea Q\ge0$ we have $\Rea A_j\ge\kappa_j>0$, so
$A_j=\exp(\nu+a_j\gamma)$ with principal logarithms in
\eqref{bd:split-targets}. Since $|v/(Q+v)|\le1$,
\[
 \begin{gathered}
 d_\ell\le|A_1|\le1,\qquad
 \e^{a_*\ell}\le|A_2|\le\e^{2Ha_*},\\
 \ell\le\Rea\gamma\le4H-\ell,\qquad
 -a_*(2H-\ell)\le\Rea\nu\le0.
 \end{gathered}
\]
Thus $(\Rea\gamma,\Rea\nu)\in K$. For $Q\ne0$ put
$\rho_v(Q)=\min\{|Q|/v,v/|Q|\}$. Geometric summation on either
side of $|Q|$ and $|Q+v|\ge\max\{|Q|,v\}$ give
\begin{equation}\label{bd:e69}
 \sum_{v\in\mathcal S}\rho_v(Q)\le\frac{2}{1-\e^{-N}},\qquad
 \left|\frac{v}{Q+v}-\mathbf1_{\{|Q|<v\}}\right|\le\rho_v(Q).
\end{equation}
Consequently
\[
 |\Ima A_j|=O(N^{-1}),\qquad
 |\Ima\gamma|+|\Ima\nu|=O(N^{-1}).
\]
Write $Y_N=Y(\tau;\gamma,\nu)$ and $\mathcal J_N=\mathcal J(\tau;\gamma,\nu)$.
Locally uniformly for $0<|Q|<\infty$ and uniformly in $\ell$,
$p_\pm\to0$, hence $(\gamma,\nu)-(\ell,0)\to0$.

For each $j\in\{1,2\}$ put
\[
 \widehat A_j(Q)=\kappa_j+\frac{e_j}{N}
       \sum_{v\in\mathcal S_j'}\frac{v^2}{Q^2+v^2},
 \qquad P_j(Q)=Q\widehat A_j(Q).
\]
Since
\[
 \frac{Qv^2}{Q^2+v^2}=\frac{v^2}{2}
 \left(\frac{1}{Q-\ii v}+\frac{1}{Q+\ii v}\right),
\]
$P_j$ preserves the right half-plane and is imaginary on its boundary
off the poles. Its $2N$ simple finite poles and linear part $\kappa_j Q$
give $\deg P_j=2N+1$. Hence
\[
 g_j^0(w)=\frac{P_j(Q)-1}{P_j(Q)+1},\qquad
 |g_j^0(w)|=1\quad(w\in\T),\qquad \deg g_j^0=\deg P_j=d_N,
\]
where $g_j^0=1$ at the poles, including infinity. Thus $g_j^0$ is a
finite Blaschke product by \cite[Corollary~4.2]{GMR}, with Blaschke
degree equal to its rational degree by \cite[Eq.~(3.1)]{GMR}.

For $v\in\mathcal S$ and $0<\epsilon\le1$ put
\begin{equation}\label{eq:contractions}
 B_{v,\epsilon}=\frac{Q^2+v^2}{Q^2+2\epsilon vQ+v^2},\quad
 W_N=\prod\limits_{v\in\mathcal S} B_{v,\frac{1}{N}},\quad
 T_N=\mathcal J_N\prod\limits_{j=1}^2\big[W_N(\e^\tau-\widehat A_j)\big].
\end{equation}
By the partial fractions above,
\[
 U_v=\frac{2vQ}{Q^2+v^2},\quad
 \Rea U_v\ge0,\quad
 |B_{v,\epsilon}|^{-1}=|1+\epsilon U_v|\ge\max\{1,\epsilon|U_v|\}.
\]
Put $L_N=\{\pm v:v\in\mathcal S\}$ and
$\Delta_h(Q)=|Q-\ii h|/|h|$ for $h\in L_N$.
If $|Q|/v\notin[1/2,2]$, then
$|Q^2+v^2|\ge\tfrac34\max\{|Q|^2,v^2\}$. Hence
\begin{equation}\label{eq:far-scales}
 \left|\frac{v^2}{Q^2+v^2}-\mathbf1_{\{|Q|<v\}}\right|
 +\frac{|1-B_{v,\epsilon}|}{\epsilon}+|\log B_{v,1}|
 \le C\rho_v(Q).
\end{equation}
Here $|\log(1+U_v)|\le|U_v|$ by integration along $[0,U_v]$.
Since $\e^N>4$, at most one $v$ satisfies $1/2\le |Q|/v\le2$.
If such a $v$ exists, put $D=\min\{\Delta_v,\Delta_{-v}\}$. Then
\[
 \begin{gathered}
 |Q^2+v^2|\asymp v^2D,\quad |U_v|\asymp D^{-1},\quad
 |1-B_{v,\epsilon}|\le C\epsilon/D,\quad
 |B_{v,\epsilon}|\le CD/\epsilon,\\
 \left|B_{v,1/N}\frac{v^2}{Q^2+v^2}\right|\le CN.
 \end{gathered}
\]
Thus $W_N\widehat A_j=O(1)$. For
$\min_{h\in L_N}\Delta_h\ge N^{-1/2}$, the exceptional scale contributes
$O(N^{-1/2})$ to both sums below. By \eqref{eq:far-scales} and
\eqref{bd:e69} the other scales contribute $O(N^{-1})$. Hence
\[
 \begin{aligned}
 |1-W_N|&\le\sum_{v\in\mathcal S}|1-B_{v,1/N}|=O(N^{-1/2}),\\
 |\widehat A_j-A_j|&\le\frac{e_j}{N}\sum_{v\in\mathcal S_j'}
 \left|\frac{v^2}{Q^2+v^2}-\frac{v}{Q+v}\right|=O(N^{-1/2}).
 \end{aligned}
\]
By \eqref{bd:e68} and \eqref{eq:contractions}, $T_N$ is uniformly bounded and
\begin{equation}\label{bd:e70}
 T_N=t_{\mathrm{disc}}(Y_N)+o(1)
 \quad\text{if }\min\limits_{h\in L_N}\Delta_h\ge N^{-\frac{1}{2}}.
\end{equation}

The identity $P-P_j=(1+P_j)(z_0-g_j^0)/(1-z_0)$ gives
\begin{equation}\label{bd:e71}
\begin{gathered}
 T_N=V_N(z_0,w)\prod\limits_{j=1}^2(z_0-g_j^0(w)),\\
 V_N=\frac{\mathcal J_N\prod\limits_{j=1}^2[W_N(1+P_j)]}{(1-z_0)^2 Q^2}.
\end{gathered}
\end{equation}
Thus $V_N$ is holomorphic and zero-free on $\D^2$.
Since $W_N$ cancels the finite poles and $\mathcal J,\mathcal J\e^{2\tau}$
vanish at the respective ends, $V_N$ is continuous up to the boundary
off $Q=0,\infty$. From $W_N(1+P_j)=O_N(1+|Q|)$ and \eqref{bd:e68},
\begin{equation}\label{bd:e72}
 |V_N|\le C_N\frac{(1+|P|)^2(1+|Q|)^2}{(|Q|+|P|)^2}
 \le 4 C_N\max\limits(|Q|^2,|Q|^{-2}).
\end{equation}

For $h\in L_N$ take
\[
 \gamma_h=\Rea\gamma(\ii h),\quad \nu_h=\Rea\nu(\ii h),\quad
 \varsigma_h=\operatorname{sgn}h,\quad Z_h=\frac{P-|h|}{P+|h|}.
\]
Let $y_h,T_h,p_h,B_h^*$ be the functions $y_*,T_*,p,B_*$
of \eqref{bd:boundary} with parameters $(\gamma_h,\nu_h,\varsigma_h)$.
Then $T_h^kB_h^*=p_h$ as functions of $Z$. For varying $h$,
\begin{equation}\label{bd:e73}
 \Delta_h(Q)\to0\quad\Longrightarrow\quad Y_N-y_h(Z_h)\to0.
\end{equation}
Indeed $\log Q-\log|h|-\varsigma_h\frac{\ii\pi}{2}\to0$.
Differentiating \eqref{bd:split-targets} and using
$|A_j|\ge\kappa_j$ and \eqref{bd:e69} gives
\[
 |Q\gamma'(Q)|+|Q\nu'(Q)|\le\frac{C}{N}
 \sum\limits_{v\in\mathcal S}\frac{|Q|v}{|Q+v|^2}
 \le\frac{C}{N}\sum\limits_{v\in\mathcal S}\rho_v(Q)=O(N^{-1}).
\]
Thus integration on $[\ii h,Q]$ and the imaginary part bounds give
$|\gamma(Q)-\gamma_h|+|\nu(Q)-\nu_h|=O(N^{-1})$.
Uniform continuity, including the limits $Y\to\pm1$, gives \eqref{bd:e73}.

With $\alpha_N=(\log N)^{-\frac{1}{2}}$, take principal powers in
\begin{equation}\label{eq:common-lambda}
 E_N=\prod\limits_{v\in\mathcal S}B_{v,1}^{\alpha_N},\qquad
 \lambda=1-E_N.
\end{equation}
The powers extend by zero at their boundary zeros. By
\eqref{eq:contractions}, \eqref{bd:e69} and \eqref{eq:far-scales},
\[
 0<|E_N|\le1,\qquad
 |\arg E_N|\le\alpha_N\sum_{v\in\mathcal S}|\arg B_{v,1}|
 \le\alpha_N(C+\pi/2)=o(1)
\]
in the open half-plane, where $\pi/2$ bounds the exceptional argument.
Thus $\dist(\lambda,[0,1])=o(1)$. Writing
$\delta_N=\min_{h\in L_N}\Delta_h$, we have for each $\epsilon>0$
\[
 \begin{aligned}
 \delta_N\ge\epsilon&\ \Longrightarrow\
 \sum_{v\in\mathcal S}|\log B_{v,1}|=O_\epsilon(1)
 \ \Longrightarrow\ \lambda=o(1),\\
 \delta_N\le N^{-1/2}&\ \Longrightarrow\
 |E_N|\le(CN^{-1/2})^{\alpha_N}\to0.
 \end{aligned}
\]

For $h\in L_N$ write $v=|h|$ and set
\[
 \begin{aligned}
 d_h(Q)&=\frac{2vQ}{(Q+v)^2}\frac{(Q+\ii h)(v+\ii h)}{2\ii h(Q+v)},\\
 \mathcal L_N&=\sum\limits_{h\in L_N}d_h(Q)B_h^*(Z_h)
 S^\#(Y_N,\lambda,p_h(Z_h),\omega).
 \end{aligned}
\]
Since $|d_h|\le C\rho_v(Q)$ and $\lambda\mid S^\#$,
\eqref{bd:e69} gives $|\mathcal L_N|\le C|\lambda|$.
As $\Delta_h\to0$, scaling by $v$ gives
\[
 d_h\to1,\qquad d_{-h}\to0,\qquad
 \sum_{\substack{h'\in L_N\\|h'|\ne v}}|d_{h'}|
 \le C\sum_{j=1}^{2N}\e^{-jN}=o(1).
\]
Hence
\begin{equation}\label{bd:e74}
 \mathcal L_N=B_h^*(Z_h)S^\#(Y_N,\lambda,p_h(Z_h),\omega)+o(1).
\end{equation}

Set $K_N=\exp(N^2+N)$ and for $R>1$ put
\[
 g_R(Q)=\frac{Q}{Q+R^{-1}}\frac{R}{Q+R},\quad
 D_N=g_{K_N^2}^3,\qquad J_N=g_{K_N}^{\alpha_N}D_N.
\]
Use a principal logarithm for each fraction separately. These
functions are zero-free in the open half-plane and bounded by one.
With $\lambda_e=1-(1-\omega)J_N$ define
\begin{equation}\label{bd:e75}
\begin{aligned}
 t^\flat&=(1-\omega)J_NE_NT_N,\\
 R^\flat&=D_N\big(R_0(Y_N)+\mathcal L_N+\lambda_e U_0(Y_N,\lambda_e)\big),\\
 X^\flat&=\Ph(t^\flat)+(t^\flat)^kR^\flat.
\end{aligned}
\end{equation}
Both $t^\flat$ and $R^\flat$ are uniformly bounded. For fixed $N$,
$R^\flat$ extends jointly continuously in the variables and parameters
to the closed bidisc, with value zero at $Q=0,\infty$.
By \eqref{bd:e71},
\[
 t^\flat=(1-\omega)\mu_N(z_0,w)\prod\limits_{j=1}^2(z_0-g_j^0(w)),\quad
 \mu_N=J_NE_NV_N.
\]
The multiplier $\mu_N$ is zero-free in $\D^2$ and jointly continuous
up to the boundary, since $D_N=O_N(|Q|^3)$ at zero and
$D_N=O_N(|Q|^{-3})$ at infinity compensate for \eqref{bd:e72}.

For each $\epsilon>0$,
\[
 \begin{aligned}
 |D_N-1|\ge\epsilon
 &\ \Longrightarrow\ \min\{|Q|,|Q|^{-1}\}=O_\epsilon(K_N^{-2})\\
 &\ \Longrightarrow\ |g_{K_N}|=O_\epsilon(K_N^{-1})
 \ \Longrightarrow\ J_N\to0.
 \end{aligned}
\]
Since $|\arg(g_{K_N}^{\alpha_N})|\le\pi\alpha_N$, it follows that
$\dist(J_N,[0,1])\to0$ uniformly. Moreover, $J_N\to J\ne0$
implies $D_N\to1$. For $M_N=\e^{N^2+N/2}$ we have
\[
 \begin{aligned}
 M_N^{-1}\le |Q|\le M_N&\quad\Longrightarrow\quad (J_N,D_N)\to(1,1),\\
 |Q|<M_N^{-1}&\quad\Longrightarrow\quad (p_-,p_+)=(1,0)+O(\e^{-N/2}),\\
 |Q|>M_N&\quad\Longrightarrow\quad (p_-,p_+)=(0,1)+O(\e^{-N/2}).
 \end{aligned}
\]
In the last two cases $\delta_N$ stays away from zero and
\eqref{bd:split-targets} gives $\gamma\to2H$. Thus by \eqref{bd:e67}
and uniform continuity, $Y_N\in B_d$ in both cases for large $N$,
and everywhere if $\ell=H$.

Consider any convergent subsequence of $X^\flat$ in \eqref{bd:e75}
with varying points and parameters. Pass to further subsequences with
\[
 (J_N,\lambda,\omega,Y_N)\to(J,\lambda_0,\omega_0,y)
 \in[0,1]^3\times\overline\D.
\]
Here $|y|\le1$ follows from the imaginary part bounds on $\gamma,\nu$
and the uniform limits of $Y$ at infinity.

If $\delta_N$ stays away from zero, \eqref{eq:common-lambda} and
\eqref{bd:e70} give
$E_N\to1$, $\mathcal L_N\to0$, $T_N\to t_{\mathrm{disc}}(y)$.
For $J=0$ we have $X^\flat\to x$. Otherwise $D_N\to1$. Put
$r=1-(1-\omega_0)J\in[0,1]$. Then
\[
 X^\flat\to V(y,r)+((1-r)t_{\mathrm{disc}}(y))^k rU_0(y,r).
\]
For $y\in B_d$ this belongs to $U$ by \eqref{bd:e63}. If $y\notin B_d$,
then $\ell\ne H$ eventually and $M_N^{-1}\le|Q|\le M_N$.
Thus $\omega_0=0$, $J=1$ and the limit is $V(y,0)=F(y)\in U$.

Otherwise pass to $\delta_N=\Delta_h\to0$ with $h=h(N)$, so
$J_N,D_N\to1$. Along $\delta_N\le N^{-1/2}$, $E_N\to0$ and
$X^\flat\to x$. Along $\delta_N>N^{-1/2}$ put
$u=(1-\lambda)(1-\omega)$. By \eqref{bd:e70}, \eqref{bd:e73}
and \eqref{bd:e74}, evaluating at $Z_h$ gives
\[
 \begin{aligned}
 t^\flat&=uT_h+o(1),\\
 R^\flat&=R_0(y_h)+\omega U_0(y_h,\omega)
      +B_h^* S^\#(y_h,\lambda,p_h,\omega)+o(1),\\
 X^\flat&=W(y_h,\lambda,p_h,\omega)+o(1)
 \end{aligned}
\]
since $T_h^kB_h^*=p_h$. As $\dist(\lambda,[0,1])\to0$ and either
$\omega=0$ or $\gamma_h\ge H$, the choice of $n$ after \eqref{bd:boundary} gives a limit in $U$
by \eqref{bd:e64} and \eqref{bd:e66}. Hence the bounded rows $X^\flat$
have a uniform margin.

At $(\ell,\omega)=(1,0)$ and $(z_0,w)=(\xi,-\xi)$,
\eqref{bd:log}, \eqref{bd:split-targets} and \eqref{bd:e70} give,
locally uniformly on $\D$,
\[
 (\gamma,\nu)\to(1,0),\qquad Y_N\to\xi,\qquad
 T_N\to t_{\mathrm{disc}}(\xi).
\]
As $J_N,D_N,E_N\to1$ and $\mathcal L_N\to0$, \eqref{bd:e75} yields
\begin{equation}\label{bd:e76}
 t^\flat(\xi,-\xi)\to t_{\mathrm{disc}}(\xi),\qquad
 X^\flat(\xi,-\xi)\to F(\xi).
\end{equation}

Fix $N$. The function $t^\flat$ vanishes on $w=-1$ by the factor
$D_N$ and on $z_0=1$ by $\mathcal J_N\e^{2\tau}\to0$ as
$\Rea\tau\to+\infty$ and continuity.
For $0<a,b<1$ set
$z=\beta_a(z_0)$ and $f_j=\beta_a\circ g_j^0$, where
\[
 \beta_a(\zeta)=\frac{\zeta-a}{1-a\zeta},\qquad
M_{a,b}=\frac{w-z}{1+bw}\left(\frac{1-z}{2}\right)^{m_N}.
\]
By \cite[Theorem~3.12]{GMR}, $\deg f_j=\deg g_j^0=d_N$.
Put $M_b=(1+w)/(1+bw)$. Since $g_j^0(0)$ ranges over a compact
subset of $\D$, $f_j(0)\to-1$ uniformly as $a\uparrow1$. Moreover,
\[
 \begin{aligned}
 |M_{a,b}|&\le 2/(1-b),&
 M_{a,b}&\to M_b &&(a\uparrow1,\ z_0\ne1),\\
 |M_b|&\le2/(1+b),&
 M_b&\to1 &&(b\uparrow1,\ w\ne-1)
 \end{aligned}
\]
uniformly away from the indicated faces. Since $t^\flat$ vanishes
on them, uniformly on $\overline\D^2\times\mathcal P$,
\[
 \lim\limits_{b\uparrow1}\norm{t^\flat(M_b-1)}_\infty=0,\qquad
 \lim\limits_{a\uparrow1}\norm{t^\flat(M_{a,b}-M_b)}_\infty=0
\]
with $b$ fixed in the second limit. Choose $b$, then $a$, so that
$\norm{t^\flat(M_{a,b}-1)}_\infty<1/N$ and $f_j(0)\ne0$ along the path.
The identity
\[
 z_0-g_j^0(w)=\frac{(1-az_0)(1-ag_j^0(w))}{1-a^2}(z-f_j(w))
\]
gives \eqref{bd:e79} with $z_0=\beta_a^{-1}(z)$ and
\[
 \begin{aligned}
 \widetilde t_N&=t^\flat M_{a,b},\qquad \widetilde R_N=R^\flat,\\
\widetilde\mu_N&=-\frac{\mu_N(z_0,w)}{2^{m_N}(1+bw)}
 \prod\limits_{j=1}^2\frac{(1-az_0)(1-ag_j^0(w))}{1-a^2}.
 \end{aligned}
\]
Thus $\widetilde\mu_N$ is zero-free on $\D^2$. Since $t^\flat$ and
$R^\flat$ are uniformly bounded, the change in $X^\flat$ is $O(N^{-1})$.
The margin persists, and \eqref{bd:e76} gives \eqref{bd:trace} with
$\iota_N(\xi)=(\beta_a(\xi),-\xi)$.
\end{proof}

\begin{lemma}\label{bd:disc-data}
Under the assumptions of Lemma~\ref{bd:both} there are data
$(t^{(N)},R^{(N)})\in\X_k$ and holomorphic maps
$\iota_N:\D\to\D^2$ for which, locally uniformly on $\D$,
\[
 T_N=t^{(N)}\circ\iota_N\longrightarrow t_{\mathrm{disc}},\qquad
 Y_N=\bigl(\Ph(t^{(N)})+(t^{(N)})^k R^{(N)}\bigr)\circ\iota_N
      \longrightarrow F.
\]
\end{lemma}
\begin{proof}
Along the path \eqref{bd:e79} of Lemma~\ref{bd:paths}, write
$f=f_j=p/q$ in Blaschke form with zeros $a_1,\ldots,a_{d_N}$ counted with multiplicity,
\[
 q(z)=\prod_{l=1}^{d_N}(1-\bar a_l z),\qquad
 p(z)=\lambda z^{d_N}\overline{q(1/\bar z)},\qquad |\lambda|=1.
\]
Thus $q(0)=1$ and $q$ is zero-free on $\overline\D$. By Rouch\'e's theorem on disjoint circles about the distinct zeros,
the unordered zeros vary continuously. Hence so do $q$ and $p=fq$.
For the resulting $p_j,q_j,\lambda_j$ set
\[
 B_j(z,w)=zq_j(w)-p_j(w),\qquad
 B(z,w)=(1-z)^{m_N}B_1(z,w)B_2(z,w).
\]
Since $m_N=2d_N-2$,
\[
 \operatorname{bideg} B=(2d_N,2d_N),\quad
 B(0,0)=p_1(0)p_2(0)\ne0,\quad [z^{2d_N}w^0]B=1.
\]
On $\T^2$,
\[
 zw^{d_N}\overline{B_j}=-\bar\lambda_j B_j
 \quad\Longrightarrow\quad
 B=\lambda_1\lambda_2(zw)^{2d_N}\overline B.
\]
Thus $B/B(0,0)$ satisfies \eqref{bd:phase} with phase
$\lambda_1\lambda_2\overline{B(0,0)}/B(0,0)$.

On $z=f(w)$ write $w=\e^{\ii\varphi}$,
$f(w)=\e^{\ii\theta(\varphi)}$. The angular derivative formula
\cite[Eq.~(7.3)]{GMR} gives
\[
 \theta'(\varphi)=\frac{wf'(w)}{f(w)}
 =\sum_{l=1}^{d_N}\frac{1-|a_l|^2}{|w-a_l|^2}>0.
\]
Since $\deg(wf(w))=d_N+1$, \cite[Corollary~7.6]{GMR} gives
$d_N+1$ distinct roots of $wf(w)=\e^{2\ii u}$ on $\T$.
Each is simple since $1+\theta'(\varphi)>0$. On each branch
\[
 v=u-\varphi,\qquad
 \frac{\dd v}{\dd u}=1-\frac{2}{1+\theta'(\varphi)}
 =\frac{\theta'(\varphi)-1}{\theta'(\varphi)+1}\in(-1,1).
\]
The factor $(1-z)^{m_N}$ gives $m_N$ copies of $v=-u\bmod 2\pi$.
The trigonometric polynomial in $v$ has degree $2d_N$ by
\eqref{bd:phase}, with both extreme coefficients nonzero. Multiplying
by $\e^{2d_N\ii v}$ gives degree $4d_N=2(d_N+1)+m_N$ in $\e^{\ii v}$.
Thus the labels exhaust all roots with multiplicity and have slopes
of modulus at most one even at crossings, proving \eqref{bd:weak}.

Parametrize $\mathcal P$ in reverse order by
\[
 (\ell,\omega)=
 \begin{cases}
 (H,1-2s),&0\le s\le\frac{1}{2},\\
 (1+2(H-1)(1-s),0),&\frac{1}{2}\le s\le1.
 \end{cases}
\]
Put
\[
 Q_s=\frac{B}{B(0,0)},\qquad
 A_s=\frac{\widetilde\mu_N B(0,0)}{q_1(w)q_2(w)}.
\]
Then $\widetilde t_N=(1-\omega)A_s\Delta Q_s$. For $0<\rho<1$ put
\[
 A_s^\rho(z,w)=A_s(\rho z,\rho w),\quad
 \kappa_s=A_s(0,0),\quad h_s=A_s^\rho/\kappa_s,\quad
 \tau_s=\frac{\kappa_s}{\max\{s,1/2\}}.
\]
Since $A_s$ is zero-free on $\D^2$,
$\inf_{[0,1]\times\overline\D^2}|h_s|>0$. Also $h_s(0,0)=1$ and
$s\tau_s=(1-\omega)\kappa_s$. Hence take
\[
 t_s=s\tau_s\Delta Q_sh_s=(1-\omega)A_s^\rho\Delta Q_s,\qquad
 R_s=\widetilde R_N,\qquad X_s=\Ph(t_s)+t_s^kR_s.
\]
For fixed $N$, $A_s^\rho\to A_s$ uniformly by joint continuity as
$\rho\uparrow1$. Choose $\rho=\rho_N$ with
\[
 \sup\limits_{0\le s\le1}
 \bigl(\norm{t_s-\widetilde t_N}_\infty+
       \norm{X_s-\widetilde X_N}_\infty\bigr)<1/N.
\]
For large $N$ the margin persists. Thus \eqref{bd:e4} gives
$(t^{(N)},R^{(N)})=(t_1,R_1)\in\X_k$ and \eqref{bd:trace} gives
the stated limits.
\end{proof}

\begin{prop}\label{bd:two-implication}
Hypothesis~\ref{hyp:bd} implies Hypothesis~\ref{hyp:IC} with the
same bound $C$.
\end{prop}
\begin{proof}
For $\Phi$ in Hypothesis~\ref{hyp:IC}, fix $(D_j)_{j\ge0}$ given
by Theorem~\ref{bd:t4} for its Taylor coefficients.
For $k\ge1$ and $F$ as in Lemma~\ref{bd:both}, restrict \eqref{bd:e6}
to the maps $\iota_N$ of Lemma~\ref{bd:disc-data}. By Theorem~\ref{bd:t4},
\[
 Y_N g_N=1,\quad \norm{g_N}_\D\le C,\quad
 g_{N,2}-\Ps(T_N)=T_N^k j_N.
\]
By Montel's theorem, $g_N\to g$ locally uniformly along a subsequence.
Since $T_N\to t_{\mathrm{disc}}\not\equiv0$, Lemma~\ref{lem:quotient}
gives $t_{\mathrm{disc}}^k\mid g_2-\Ps(t_{\mathrm{disc}})$. Thus
by \eqref{bd:base},
\begin{equation}\label{bd:two-result}
 \begin{gathered}
 Fg=1,\qquad \norm g_\D\le C,\\
 g_2(\xi)=\Ps(s_i(\xi))+O((\xi-b_i)^k)\quad (i=1,2).
 \end{gathered}
\end{equation}

Now take $F,a,z_0,z_a$ as in Hypothesis~\ref{hyp:IC}.
For $0<d<1$ write
\begin{equation}\label{eq:psi}
 \psi_d(\xi)\triangleq\frac{(1+d)(1-\xi^2)}{2(1-d\xi^2)},\qquad
 \varphi_d(\xi)\triangleq\xi\psi_d(\xi).
\end{equation}
For $|\xi|=1$,
\[
 4|1-d\xi^2|^2-(1+d)^2|1-\xi^2|^2
 =(1-d)^2|1+\xi^2|^2\ge0.
\]
Thus by the maximum modulus principle and \eqref{eq:psi},
\[
 \norm{\psi_d}_{\overline\D}\le1,\qquad
 \varphi_d(\overline\D)\subset\overline\D,\qquad
 \varphi_d\to\mathrm{id}\quad\text{locally uniformly on }\D.
\]
As $d\uparrow1$, Rouch\'e's theorem on a small circle about $a$
and conjugation symmetry give a simple real root $a_d\in(0,1)$
with $\varphi_d(a_d)=a$, $a_d\to a$. Also
\[
 \varphi_d(0)=\varphi_d(\pm1)=0,\quad
 \varphi_d'(0)=\frac{1+d}{2},\qquad
 \varphi_d'(\pm1)=-\frac{1+d}{1-d}.
\]
Hence $F\circ\varphi_d$ is holomorphic near $\overline\D$ and
by Hypothesis~\ref{hyp:IC} satisfies \eqref{bd:fixed-condition} in the coordinates
$z_0\circ\varphi_d$ at $0,\pm1$ and $z_a\circ\varphi_d$ at $a_d$.
Apply \eqref{bd:two-result} to $F\circ\varphi_d$ at $0,a_d$.
By Montel's theorem, along a sequence $d\uparrow1$,
\[
 g_d\to g\quad\text{locally uniformly},\qquad Fg=1,\qquad \norm g_\D\le C.
\]
For $(b,b_d)=(0,0),(a,a_d)$ and $0\le l<k$, convergence of the
derivatives near $b$ and $b_d\to b$ give \eqref{eq:twojets}, since
\[
 g_2^{(l)}(b)
 =\lim\limits_{d\uparrow1}g_{d,2}^{(l)}(b_d)
 =\lim\limits_{d\uparrow1}(\Ps\circ z_b\circ\varphi_d)^{(l)}(b_d)
 =(\Ps\circ z_b)^{(l)}(b).
 \qedhere
\]
\end{proof}

\begin{corollary}\label{bd:two}
The division constants $b_{\D^2}(X)$ for the rows in
Hypothesis~\ref{hyp:bd} are unbounded for each $0<\delta<r<1$.
\end{corollary}
\begin{proof}
A uniform bound implies Hypothesis~\ref{hyp:bd} by
Lemma~\ref{lem:quotient}, hence Hypothesis~\ref{hyp:IC} by
Proposition~\ref{bd:two-implication}. This contradicts
Proposition~\ref{prop:obstruction}.
\end{proof}

\section{Two-generator counterexamples on product domains}\label{sec:ball}

\subsection{Failure of bounded division on the two model domains}\label{sec:infinite}
\begin{prop}\label{prop:glue}
For each $V\in\{\Hart,\D^2\}$ and $0<\delta_0<1$ there is a row
$A_V\in H^\infty(V)^2$ such that
\[
 \delta_0<\inf\limits_{q\in V}|A_V(q)|\le\norm{A_V}_V<1,\qquad
 b_V(A_V)=+\infty.
\]
\end{prop}
\begin{proof}
Fix $\delta_0<d_0<r_0<b<1$ and put
\begin{equation}\label{eq:margin-parameters}
 x_0\triangleq(r_0,0),\qquad
 \ep\triangleq\frac{1}{2}\min\limits\{d_0-\delta_0,1-b\}.
\end{equation}
By Corollaries~\ref{cor:hartogs} and~\ref{bd:two} with
$(\delta,r)=(d_0/b,r_0/b)$, choose $A$ with $b_V(A)>bj$ for each
$j\ge1$. Since $b_V(bA)=b_V(A)/b$ by \eqref{eq:division-constant},
$P_j=bA$ satisfies
\begin{equation}\label{eq:building-rows}
 P_j(0,0)=x_0,\qquad
 d_0<\inf\limits_{q\in V}|P_j(q)|\le\norm{P_j}_V<b,\qquad b_V(P_j)>j.
\end{equation}

For real $a$ define $h$ and $T_a$ by
\begin{equation}\label{eq:heights}
 \renewcommand{\arraystretch}{1.32}
 \begin{array}{c|c|c}
 V & h(q) & T_a(q)\\ \hline
 \Hart,\ q=(u,v)&\Rea v&
      \left(u\e^{av-a^2/2},v-a\right)\\[3pt]
 \D^2,\ q=(z,w)&\Rea\operatorname{arctanh}z&
      \left(\dfrac{z-\tanh a}{1-z\tanh a},w\right).
 \end{array}
\end{equation}
On $\Hart$, $T_a=S_a$ by \eqref{eq:shift}. On $\D^2$,
$s=\operatorname{arctanh}z=\tfrac12\log\frac{1+z}{1-z}$ maps the
first disc onto $|\Ima s|<\pi/4$ and $T_a$ acts by $s\mapsto s-a$.
Thus $T_a\in\operatorname{Aut}(V)$ and
\[
 T_c\circ T_a=T_{a+c},\qquad h(T_a q)=h(q)-a.
\]

On $\Hart$ put $X_j=P_j$. By \eqref{eq:gap},
$P_j-x_0\in u\C[u,v]^2$. For $l\ge1$, $k\ge0$,
\[
 |u^lv^k|\le |v|^k\e^{-l|v|^2/2}\to0
 \qquad(|\Rea v|\to\infty).
\]
On $\D^2$ use \eqref{eq:psi}. By the proof of
Proposition~\ref{bd:two-implication}, $\norm{\psi_d}_{\overline\D}\le1$
and $\psi_d\to1$ locally uniformly as $d\uparrow1$. Hence
\[
 X_{j,d}(z,w)\triangleq P_j\bigl(\varphi_d(z),w\psi_d(z)\bigr)
       \longrightarrow P_j(z,w)
 \quad\text{locally uniformly}.
\]
By Lemma~\ref{lem:quotient},
$\liminf_{d\uparrow1}b_{\D^2}(X_{j,d})\ge b_{\D^2}(P_j)>j$.
Choose $\eta_j\in(0,1)$ so that $X_j=X_{j,\eta_j}$ has
$b_{\D^2}(X_j)>j$. Then $X_j(\D^2)\subset P_j(\D^2)$. Since
$\psi_{\eta_j}(\pm1)=0$, uniformly for $w\in\D$ we have
\[
 \Rea s\to\pm\infty\ \Longrightarrow\ z=\tanh s\to\pm1
 \ \Longrightarrow\ (\varphi_{\eta_j}(z),w\psi_{\eta_j}(z))\to(0,0).
\]
Thus on both domains
\begin{equation}\label{eq:bad}
 \begin{gathered}
 d_0<\inf\limits_{p\in V}|X_j(p)|\le\norm{X_j}_V<b,\qquad b_V(X_j)>j,\\
 \lim\limits_{R\to\infty}\ \sup\limits_{\substack{p\in V\\|h(p)|\ge R}}
 |X_j(p)-x_0|=0.
 \end{gathered}
\end{equation}

For $j\ge1$ and $\ell\ge0$ set $Y_{2^{j-1}(2\ell+1)}=X_j$.
By \eqref{eq:bad}, choose $R_i\ge i$ for $i\ge1$ such that
\begin{equation}\label{eq:spacing}
 \sup\limits_{\substack{q\in V\\|h(q)|\ge R_i}}
 |Y_i(q)-x_0|\le2^{-i}\ep.
\end{equation}
Set $a_0=R_0=0$ and $a_i=a_{i-1}+R_{i-1}+R_i+1$ for $i\ge1$.
The intervals $J_i=(a_i-R_i,a_i+R_i)$ are disjoint with $\inf J_i\ge i$.
Define
\begin{equation}\label{eq:series}
 A_V(q)\triangleq x_0+\sum\limits_{i=1}^\infty
           \bigl(Y_i(T_{a_i}q)-x_0\bigr).
\end{equation}
By \eqref{eq:spacing},
\[
 h(q)\notin J_i\quad\Longrightarrow\quad
 |Y_i(T_{a_i}q)-x_0|\le2^{-i}\ep.
\]
This holds for $i>m$ on $\{|h|\le m\}$, giving local uniform
convergence. At most one index is exceptional. By \eqref{eq:bad}
and $\sum_{i=1}^\infty2^{-i}\ep=\ep$, we obtain
\[
 \delta_0<d_0-\ep\le|A_V(q)|\le b+\ep<1.
\]

Fix $j\ge1$, $K\Subset V$ and $i=i_k=2^{j-1}(2k+1)$, $k\ge0$.
For large $k$, $R_i>\norm h_K$, so $h(T_{-a_i}K)\subset J_i$.
By disjointness, \eqref{eq:spacing} and \eqref{eq:bad}, for $\ell\ne i$,
\[
 \norm{Y_\ell\circ T_{a_\ell-a_i}-x_0}_K\le2^{-\ell}\ep,\qquad
 \inf_K(h+a_i-a_\ell)\to+\infty\quad(\ell\ \text{fixed}).
\]
Thus each fixed term tends to zero and dominated convergence gives
\[
 \norm{A_V\circ T_{-a_i}-X_j}_K
 \le\sum\limits_{\substack{\ell\ge1\\\ell\ne i}}
 \norm{Y_\ell\circ T_{a_\ell-a_i}-x_0}_K\longrightarrow0.
\]
By Lemma~\ref{lem:quotient} and invariance under automorphisms,
\[
 j<b_V(X_j)\le\liminf\limits_{k\to\infty}
 b_V(A_V\circ T_{-a_{i_k}})=b_V(A_V).
\]
Since $j$ is arbitrary, $b_V(A_V)=+\infty$. For the bidisc this
gives the two-generator implication from unbounded division constants
to corona failure \cite{Brudnyi}.
\end{proof}

\subsection{Approximation of the identity on Siegel domains}\label{sec:boundary}
For $r=1,2$ put
\begin{equation}\label{eq:models}
 \mathcal S_r\triangleq
 \{(s,v)\in\C\times\C^{r-1}:2\Rea s>|v|^2\},\qquad
 \tau_r(s,v)\triangleq(s+2\pi\ii,v).
\end{equation}
For $r=1$ we omit $v$, so $\mathcal S_1$ is the right half-plane.

\begin{lemma}\label{lem:boundary-map}
Let $D\subset\C^d$ be a bounded domain with $C^2$ boundary and
let $r\in\{1,2\}$ with $r\le d$. There is a holomorphic map
$F:D\to\mathcal S_r$ depending on $r$ independent complex affine
coordinates and a sequence of holomorphic maps
$\sigma_N:\mathcal S_r\to\C^d$ such that, on each compact
$K\subset\mathcal S_r$,
\begin{equation}\label{eq:recovery}
 \sigma_N(K)\subset D\quad\text{for all sufficiently large }N,\qquad
 \norm{\tau_r^{-N}\circ F\circ\sigma_N-\mathrm{id}}_K\longrightarrow0.
\end{equation}
\end{lemma}

\begin{proof}
Choose $p_0\in D$ and $p_*\in\partial D$ with
$R=|p_*-p_0|=\max_{p\in\overline D}|p-p_0|$. In unitary affine
coordinates $(w,\zeta)$ let $p_*=0$, $p_0=(R,0)$ and $w=x+\ii y$.
Then
\[
 |w-R|^2+|\zeta|^2<R^2
 \quad\Longleftrightarrow\quad 2Rx>|w|^2+|\zeta|^2\qquad(p\in D).
\]
Thus $x=0$ is tangent at zero. Locally $D=\{2x>\phi(\zeta,y)\}$
with $\phi\in C^2$ and $\phi(0)=\dd\phi(0)=0$.
For its quadratic term $P$ the boundary inequality gives
\[
 RP(\zeta,y)=\lim_{t\downarrow0}R\,t^{-2}\phi(t\zeta,ty)
 \ge|\zeta|^2+y^2.
\]

Write $P=P_0(\zeta)+2y\ell(\zeta)+b y^2$, with $\ell$ real linear.
For the real symmetric bilinear form $B$ of $P_0$, choose $c$ with
$B(c,\cdot)=\ell$. Then
\[
 P(\zeta,y)=P_0(\zeta+cy)+a y^2,\qquad
 a=b-P_0(c)=P(-c,1)>0.
\]
For $d>1$ write
\[
 P_0(\zeta)=\zeta^*H\zeta+2\Rea(\zeta^{\mathsf T}B_0\zeta),
 \qquad H=H^*,\quad B_0=B_0^{\mathsf T}.
\]
Then $\zeta^*H\zeta=(P_0(\zeta)+P_0(\ii\zeta))/2\ge|\zeta|^2/R$,
so $H>0$. Set $J=H^{-1/2}$. By Takagi factorization \cite[Lemma~1.1]{DPP},
take $U$ unitary with
$U^{\mathsf T}J^{\mathsf T}B_0JU=\operatorname{diag}(\mu_1,\ldots,\mu_{d-1})$,
$\mu_j\ge0$. Hence for $A^{-1}=JU$,
\begin{equation}\label{eq:real-diagonal}
 P_0(A^{-1}z)=\sum\limits_{j=1}^{d-1}
 \bigl(|z_j|^2+2\mu_j\Rea(z_j^2)\bigr).
\end{equation}
For $d=1$ take $A=\mathrm{id}$ on the zero space.

Use complex linear coordinates $z=A(\zeta-\ii cw)$, so that
$\zeta+cy=A^{-1}z+\ii cx$. Write $z=(\xi,\eta)$ with
$\xi\in\C^{r-1}$ and $\eta\in\C^{d-r}$. Set
\[
 Q(w,\xi)=\sum\limits_{j=1}^{r-1}\mu_j\xi_j^2-\frac{a}{2}w^2,\qquad
 P_*(\eta)=P_0\bigl(A^{-1}(0,\eta)\bigr)\ge0.
\]
For $p=(w,z)$ set $\rho_D(p)=2x-\phi(\zeta,y)$ near zero.
By \eqref{eq:real-diagonal},
$P_0(A^{-1}z+\ii cx)=P_0(A^{-1}z)+O(|x||p|)$.
Since $y^2=x^2-\Rea(w^2)$, Taylor's formula yields
\begin{equation}\label{eq:local-support}
 \begin{aligned}
 \rho_D(p)&=2\Rea(w-Q(w,\xi))-|\xi|^2-P_*(\eta)+E(p),\\
 E(p)&=O(|x||p|)+o(|p|^2)\qquad\text{as }p\to0.
 \end{aligned}
\end{equation}
The ball inequality and equivalence of norms give a constant $C\ge1$
such that $|p|^2\le Cx$ and $|Q(w,\xi)|\le Cx$ throughout $D$.
For $t>0$ put
\begin{equation}\label{eq:defect}
 \omega(t)=\sup\limits_{\substack{p\in D\\|w|\le t}}
 \frac{[|\xi|^2-2\Rea(w-Q(w,\xi))]_+}{x},
 \qquad [u]_+=\max\limits\{u,0\}.
\end{equation}
Thus $\omega$ is bounded. As $|w|\to0$ in $D$, $|p|^2\le Cx\to0$.
By \eqref{eq:local-support} and $P_*\ge0$,
\[
 0\le\omega(t)\le\sup_{\substack{p\in D\\ |w|\le t}}\frac{|E(p)|}{x}
 \le O(\sqrt t)+o(1)\longrightarrow0\qquad(t\downarrow0).
\]

Choose $0<\kappa\le1/(2C)$, $t_0>\sup_D|w|$ and $M>4\omega(t_0)$.
Take $t_j\downarrow0$ strictly and $0<\alpha_j\le1/2$ such that,
for $j\ge0$,
\[
 \omega(t_j)<M2^{-j}/4,\qquad
 \tan(\pi\alpha_j/2)\le\kappa,\qquad t_{j+1}^{\alpha_j}\ge1/2.
\]
With principal powers on $\mathcal S_1$ put
\begin{equation}\label{eq:sector-series}
 h(w)=M\sum\limits_{j=0}^\infty 2^{-j}w^{\alpha_j},\qquad
 g(w)=\frac{1}{1+h(w)}.
\end{equation}
Since $|w^{\alpha_j}|\le1+|w|$, the series converges uniformly on
bounded subsets of $\mathcal S_1\cup\{0\}$, so $h$ is holomorphic
on $\mathcal S_1$ and continuous at $0$ with $h(0)=0$.
The bound $|\arg w^{\alpha_j}|\le\pi\alpha_j/2$ yields
$|\Ima h|\le\kappa\Rea h$. For $t_{j+1}\le|w|\le t_j$,
\[
 \Rea h(w)\ge M2^{-j}|w|^{\alpha_j}
 \cos\left(\frac{\pi\alpha_j}{2}\right)
 \ge\frac{M}{4}2^{-j}>\omega(t_j)\ge\omega(|w|).
\]
Writing $g=\lambda+\ii\nu$ gives
\[
 \begin{aligned}
 \lambda&=\frac{1+\Rea h}{|1+h|^2}\ge|g|^2,\qquad
 1-\lambda=\frac{\Rea h+|h|^2}{|1+h|^2}\ge\lambda\Rea h,\\
 |\nu|&=\frac{|\Ima h|}{|1+h|^2}
 \le\frac{\kappa\Rea h}{|1+h|^2}\le\kappa(1-\lambda).
 \end{aligned}
\]
Set $u=w-g(w)Q(w,\xi)$. By \eqref{eq:defect},
\[
 \begin{aligned}
 2\Rea u-|g\xi|^2
 &=2(1-\lambda)x+\lambda\bigl(2\Rea(w-Q)-|\xi|^2\bigr)\\
 &\quad+(\lambda-|g|^2)|\xi|^2+2\nu\Ima Q\\
 &\ge x\bigl((2-2C\kappa)(1-\lambda)-\lambda\omega(|w|)\bigr)\\
 &\ge x\lambda\bigl(\Rea h-\omega(|w|)\bigr)>0.
 \end{aligned}
\]
Thus $F:D\to\mathcal S_r$ is well defined by
\begin{equation}\label{eq:global-support}
 F(p)=\left(\frac{1}{u},\frac{g(w)\xi}{u}\right),\qquad
 2\Rea\frac{1}{u}-\left|\frac{g\xi}{u}\right|^2
 =\frac{2\Rea u-|g\xi|^2}{|u|^2}>0.
\end{equation}

For $(s,v)\in\mathcal S_r$ and $N\ge1$ put
\begin{equation}\label{eq:return-chart}
 t=\frac{1}{s+2\pi\ii N},\qquad
 \sigma_N(s,v)=(w_N,\xi_N,\eta_N)
 =\bigl(t+Q(t,tv),tv,0\bigr)
\end{equation}
in these coordinates. Uniformly on compact $K\subset\mathcal S_r$,
$t\to0$ and
\[
 \begin{gathered}
 \Rea t=|t|^2\Rea s,\quad
 w_N=t+O_K(|t|^2),\quad \Rea w_N=O_K(|t|^2),\\
 Q(w_N,tv)-Q(t,tv)=-\frac{a}{2}(w_N-t)(w_N+t)=O_K(|t|^3).
 \end{gathered}
\]
Since $|\sigma_N|=O_K(|t|)$, \eqref{eq:local-support} gives
$E(\sigma_N)=o_K(|t|^2)$ and
\[
 \rho_D(\sigma_N)=|t|^2\bigl(2\Rea s-|v|^2+o_K(1)\bigr)>0
\]
for large $N$, as $\inf_K(2\Rea s-|v|^2)>0$.
Thus $\sigma_N(K)\subset D$. By \eqref{eq:sector-series},
$g(w_N)\to1$ uniformly on $K$. For $u_N=u\circ\sigma_N$ this gives
\[
 \begin{aligned}
 u_N-t
 &=Q(t,tv)-Q(w_N,tv)+(1-g(w_N))Q(w_N,tv)=o_K(|t|^2),\\
 \frac{1}{u_N}-(s+2\pi\ii N)&=\frac{t-u_N}{tu_N}=o_K(1),\\
 \frac{g(w_N)\xi_N}{u_N}&=g(w_N)\frac{t}{u_N}v=v+o_K(1).
 \end{aligned}
\]
\end{proof}

\subsection{Counterexamples depending on two linear coordinates}\label{sec:mainproof}

\begin{proof}[Proof of Theorem~\ref{th:main}]
For $\Omega$ in \eqref{eq:domains} put $\D^*=\D\setminus\{0\}$ and take
\begin{equation}\label{eq:cover-table}
 \begin{array}{c|c|c|c|c}
 & V & V^* & W & E:W\longrightarrow V^* \\ \hline
 m=1 & \Hart & \Hart\setminus I & \mathcal S_2
     & (s,v)\mapsto(\e^{-s},v)\\[2pt]
 m\ge2 & \D^2 & (\D^*)^2 & \mathcal S_1^2
     & (s_1,s_2)\mapsto(\e^{-s_1},\e^{-s_2}).
 \end{array}
\end{equation}
Let $A=A_V$ be given by \eqref{eq:series}. For $C>0$ suppose
\[
 \mathcal K_C=\{H\in\mathcal O(W)^2:(A\circ E)H=1,\ \norm H_W\le C\}
 \ne\varnothing.
\]
This convex set is compact in the compact-open topology by Montel's
theorem. Let $\Gamma$ be generated by $\tau_2$ if $m=1$, and by
$\tau_1\times\mathrm{id},\mathrm{id}\times\tau_1$ if $m\ge2$.
Since $E\circ\gamma=E$ for $\gamma\in\Gamma$, the commuting continuous
linear maps $H\mapsto H\circ\gamma$ preserve $\mathcal K_C$.
By Markov--Kakutani \cite[Theorem~1]{Kakutani} some $H\in\mathcal K_C$
satisfies $H\circ\gamma=H$ for every $\gamma\in\Gamma$.

Since $E^{-1}(E(q))=\Gamma q$ and local logarithms invert $E$ on $V^*$,
\[
 H=J\circ E,\qquad J\in H^\infty(V^*)^2,\qquad AJ=1.
\]
By the Riemann extension theorem \cite[Theorem~1.6.1]{Lebl}, $J$
extends across $V\setminus V^*$ and $AJ=1$ on $V$, contradicting
Proposition~\ref{prop:glue}. Thus
\begin{equation}\label{eq:descent}
 b_W(A\circ E)=+\infty.
\end{equation}

Apply Lemma~\ref{lem:boundary-map}. For $m=1$ take $r=2$ and
$(\Pi,\Sigma_N,\tau)=(F,\sigma_N,\tau_2)$. For $m\ge2$ take $r=1$
on the first two factors, set $\tau=\tau_1\times\tau_1$, fix
$q_j\in\Omega_j$ for $3\le j\le m$ and, for
$p=(p^{(1)},\ldots,p^{(m)})$, put
\[
 \begin{aligned}
 \Pi(p)&=(F_1(p^{(1)}),F_2(p^{(2)})),\qquad p\in\Omega,\\
 \Sigma_N(s_1,s_2)&=(\sigma_{1,N}(s_1),\sigma_{2,N}(s_2),
                           q_3,\ldots,q_m).
 \end{aligned}
\]
Define $X=A\circ E\circ\Pi$. By Proposition~\ref{prop:glue},
\[
 \delta_0<\inf\limits_V |A|\le\inf\limits_\Omega|X|
 \le\norm X_\Omega\le\norm A_V<1.
\]
Put $W_N=\Sigma_N^{-1}(\Omega)$. By \eqref{eq:recovery}, every
$K\Subset W$ lies in $W_N$ eventually and
$\tau^{-N}\circ\Pi\circ\Sigma_N\to\mathrm{id}$ uniformly on $K$.
Since $E\circ\tau^{-N}=E$,
\[
 X\circ\Sigma_N=A\circ E\circ\tau^{-N}\circ\Pi\circ\Sigma_N
 \longrightarrow A\circ E
 \quad\text{locally uniformly on }W.
\]
Hence Lemma~\ref{lem:quotient} and \eqref{eq:descent} yield
\[
 +\infty=b_W(A\circ E)
 \le\liminf\limits_{N\to\infty}b_{W_N}(X\circ\Sigma_N)
 \le b_\Omega(X),
\]
where the last inequality follows by composing right inverses with
$\Sigma_N$. This proves \eqref{eq:main-bounds}.

By \eqref{eq:global-support}, $\Pi(p)=P(Lp+c)$, where
\[
 Lp+c=\begin{cases}(w,\xi),&m=1,\\(w_1,w_2),&m\ge2,\end{cases}
 \qquad \operatorname{rank}L=2,\qquad P:L(\Omega)+c\to W
\]
with $P$ holomorphic. Hence $Y(q)=A(E(P(q+c)))$ belongs to
$H^\infty(L(\Omega))^2$ and $X=Y\circ L$.

For $B_n$ and $\D^n$ take $L(p)=(p_1,p_2)$. The Cayley transform
\cite[\S2.3.1, (2)--(4)]{RudinBall} in the normalization of
\eqref{eq:models} is the biholomorphism
\[
 \mathcal C:B_2\longrightarrow\mathcal S_2,\qquad
 (z,w)\longmapsto
 \left(\frac{1+z}{1-z},\frac{\sqrt{2}\,w}{1-z}\right).
\]
Set
\begin{equation}\label{eq:ball-polydisc}
 X_{B_n}=A_{\Hart}\circ E\circ\mathcal C\circ L,\qquad
 X_{\D^n}=A_{\D^2}\circ L,
\end{equation}
using $E(s,v)=(\e^{-s},v)$ for the ball.
The bounds follow from Proposition~\ref{prop:glue}.
Since $L\circ\iota=\mathrm{id}$ for $\iota(z,w)=(z,w,0,\ldots,0)$,
restriction of right inverses gives, by \eqref{eq:descent} and
Proposition~\ref{prop:glue},
\[
 \begin{aligned}
 b_{B_n}(X_{B_n})&\ge b_{B_2}(A_{\Hart}\circ E\circ\mathcal C)
     =b_{\mathcal S_2}(A_{\Hart}\circ E)=+\infty,\\
 b_{\D^n}(X_{\D^n})&\ge b_{\D^2}(A_{\D^2})=+\infty.
 \end{aligned}\qedhere
\]
\end{proof}

\Needspace{6\baselineskip}
\section*{AI use declaration}
The present manuscript is a preliminary version of this paper. The final version is currently in preparation, in which we will present the proofs in our own words, with a more detailed exposition of the underlying mathematical ideas.

The proofs presented here were developed through extensive collaboration between the authors and AI tools over a period of two months, involving what may have been more than a thousand exchanges.

We take full responsibility for all the results and proofs presented in this paper.

\raggedbottom

\end{document}